\documentclass[11pt,letterpaper]{amsart}
\usepackage{amsfonts, amssymb, amscd, latexsym, graphicx, psfrag, color, float, enumitem}
\usepackage[all]{xy}
\usepackage{mathrsfs}
\usepackage[mathscr]{euscript}
\usepackage{tikz-cd}
\usepackage{booktabs}
\usepackage{tabularx}
\usepackage{tikz}

\usepackage[hyphens]{url}

\usepackage{todonotes}
\usepackage{hyperref}
\usepackage{mathtools}

\usepackage[hyphenbreaks]{breakurl}

\usepackage{tkz-euclide}
\usepackage{caption}

\newtheorem{dummy}{dummy}[section]
\newtheorem{lemma}[dummy]{Lemma}
\newtheorem{theorem}[dummy]{Theorem}
\newtheorem{innercustomthm}{Theorem}
\newenvironment{customthm}[1]
{\renewcommand\theinnercustomthm{#1}\innercustomthm}
  {\endinnercustomthm}

\newtheorem{corollary}[dummy]{Corollary}
\newtheorem{proposition}[dummy]{Proposition}
\newtheorem*{theorem*}{Theorem}
\newtheorem{definition}[dummy]{Definition}
\newtheorem*{definition*}{Definition}
\newtheorem{example}[dummy]{Example}

\newtheorem{remark}[dummy]{Remark}
\newtheorem{warning}[dummy]{Warning}

\newcommand{\mHH}{\mathrm{HH}}
\newcommand{\mHP}{\mathrm{HP}}

\newcommand{\bA}{\mathbb{A}}
\newcommand{\bC}{\mathbb{C}}
\newcommand{\bG}{\mathbb{G}}

\newcommand{\bP}{\mathbb{P}}

\newcommand{\bZ}{\mathbb{Z}}

\newcommand{\cC}{\mathcal{C}}
\newcommand{\cN}{\mathcal{N}}
\newcommand{\cS}{\mathcal{S}}
\newcommand{\cE}{\mathcal{E}}
\newcommand{\cF}{\mathcal{F}}
\newcommand{\cG}{\mathcal{G}}
\newcommand{\cO}{\mathcal{O}}
\newcommand{\cA}{\mathcal{A}}
\newcommand{\cB}{\mathcal{B}}
\newcommand{\cD}{\mathcal{D}}
\newcommand{\cL}{\mathcal{L}}

\newcommand{\cK}{\mathcal{K}}
\newcommand{\cX}{\mathcal{X}}
\newcommand{\cP}{\mathcal{P}}
\newcommand{\cHH}{\mathcal{HH}}
\newcommand{\cH}{\mathcal{H}}
\newcommand{\cM}{\mathcal{M}}

\newcommand{\cHP}{\mathcal{HP}}

\newcommand{\ft}{\mathfrak{t}}
\newcommand{\fP}{\mathfrak{P}}

\newcommand{\Map}[2]{\underline{\mathrm{Map}}\left (#1,#2\right )}
\newcommand{\Mapo}[2]{\underline{\mathrm{Map}}^{0}\left (#1,#2\right )}

\newcommand{\Maprel}[3]{\underline{\mathrm{Map}}_{/#1}\left(#2, #3 \right)}
\newcommand{\Maporel}[3]{\underline{\mathrm{Map}}^{0}_{/#1} \left(#2, #3 \right)}

\newcommand{\End}{\mathrm{End}}
\newcommand{\cEnd}{\mathcal{E}\mathit{nd}}

\newcommand{\tr}{\operatorname{tr}}
\newcommand{\rk}{\operatorname{rk}}
\newcommand{\fib}{\mathrm{fib}}
\newcommand{\cofib}{\mathrm{cofib}}

\newcommand{\Cech}{\check{C}}

\newcommand{\uHom}{\underline{\mathrm{Hom}}}
\newcommand{\Barc}{\mathrm{Bar}}
\newcommand{\Bpre}{B^{\mathrm{pre}}}

\newcommand{\PSt}{\mathrm{PSt}}

\newcommand{\Shv}{\mathrm{Shv}}
\newcommand{\hGa}{\widehat{\mathbb{G}}_a}
\newcommand{\GaD}{\mathbb{G}_a^\cd}
\newcommand{\Gav}{\mathbb{G}_a^{\mathrm{D}}}

\newcommand{\op}{\mathrm{op}}
\newcommand{\dSt}{\mathrm{dSt}}

\newcommand{\dAff}{\mathrm{dAff}}
\newcommand{\dStk}{\mathrm{dSt}_{k}}
\newcommand{\dAffk}{\mathrm{dAff}_{k}}

\newcommand{\Aff}[1]{\mathrm{Aff}\left(#1\right)}
\newcommand{\Spec}{\mathrm{S}\mathrm{pec}\,}
\newcommand{\Pic}{\underline{\mathrm{Pic}}}

\newcommand{\Pico}{\underline{\mathrm{Pic}}^{0}}

\newcommand{\El}{\mathcal{E}ll}
\newcommand{\an}{\mathrm{an}}
\newcommand{\cd}{\vee}

\newcommand{\Gm}{\mathbb{G}_{m}}
\newcommand{\Ga}{\mathbb{G}_{a}}

\newcommand{\CAlgcn}{\mathrm{CAlg}^{\mathrm{cn}}}
\newcommand{\CAlg}{\mathrm{CAlg}}

\newcommand{\Fun}{\mathrm{Fun}}

\newcommand{\Mod}{\mathrm{Mod}}
\newcommand{\Tot}{\mathrm{Tot}}

\newcommand{\colim}{\mathrm{colim}}

\newcommand{\relPic}[1]{\underline{\mathrm{Pic}}_{/#1}}
\newcommand{\relBun}[2]{\underline{\mathrm{Bun}_{#1}}_{/#2}}
\newcommand{\relPico}[1]{\underline{\mathrm{Pic}}_{#1}^{0}}
\newcommand{\relBuno}[2]{\underline{\mathrm{Bun}_{#1}}_{/#2}^{0, ss}}

\newcommand{\Perf}{\mathrm{Perf}}
\newcommand{\APerf}{\mathrm{APerf}}

\newcommand{\Sp}{\mathrm{Sp}}

 \newcommand{\twocell}[1]{\ar@{}[#1]^(.30){}="a"^(.70){}="b" \ar@{=>} "a";"b"}
 \newcommand{\ocell}[1]{\ar@{}[#1]^(.30){}="a"^(.70){}="b" \ar@{=} "a";"b"}

\newcommand{\id}{\mathrm{id}}

\newcommand{\QCoh}{\mathrm{QCoh}}
\newcommand{\Sym}{\mathrm{Sym}}

\newcommand{\Aperf}{\mathrm{APerf}}

\begin{document}

\author[Forero-Pulido]{Christian Forero-Pulido}
\address{Christian Forero Pulido, SISSA\\
Via Bonomea 265\\ 34136 Trieste TS\\
Italy}
\email{\href{mailto:cforerop@sissa.it}{cforerop@sissa.it}}

\author[Tomasini]{Paolo Tomasini}
\address{Paolo Tomasini, University of Luxembourg\\
2, place de l’Université\\ L-4365 Esch-sur-Alzette\\
Luxembourg}
\email{\href{mailto:paolo.tomasin@uni.lu}{paolo.tomasini@uni.lu}}

\title[Equivariant TMF-Hochschild Homology]{Equivariant TMF-Hochschild Homology}

\begin{abstract}
We develop a theory of Hochschild homology and periodic cyclic homology depending on a family of Weierstrass cubics. Over the complex numbers for the moduli stack of elliptic curves and for a quotient stack, this recovers complexified equivariant elliptic cohomology and TMF of the analytification. Over the moduli stack of Weierstrass curves, it degenerates equivariant elliptic cohomology to equivariant K-theory at the nodal cubic and to $2$-periodic equivariant cohomology at the cuspidal cubic. We also reinterpret the filtered Hochschild homology of Moulinos--Robalo--Toën and Raksit as the Hochschild homology associated to a family degenerating the nodal curve to the cusp. This yields a model of the filtered circle with a commutative group structure. To handle singular cubics and their families, we define strongly cohesive stacks, which may be of independent interest, and we give a classification of families of singular Weierstrass cubics.  

\end{abstract}

\maketitle

\tableofcontents
\setcounter{tocdepth}{3}

\section{Introduction}

Elliptic cohomology has been an active area of research in algebraic topology since the 80's. Its depth and connections with multiple areas of research, from representation theory to geometry and mathematical physics, contributed to creating a large community around the topic.
The origin of elliptic cohomology are tied to an influential discovery of Quillen, who observed the existence of a dictionary between the theory of formal groups and complex oriented, even periodic cohomology theories. This dictionary is extremely powerful, and allowed for the construction of many new examples of cohomology theories beyond singular cohomology and topological K-theory, and ended up developing into a whole area of mathematics called chromatic homotopy theory. 

One of the most fruitful examples stemmed from the perspective of chromatic homotopy theory is, in fact, elliptic cohomology. Elliptic cohomology is associated, via the dictionary with formal groups, to the formal group of an elliptic curve over a base ring $R$.
One fundamental aspect that distinguishes elliptic cohomology from other cohomology theories such as singular cohomology and complex K-theory is that, being associated to an elliptic curve, it comes in a family: it naturally lives over the moduli stack of elliptic curves.
The culmination of this observation is the construction, due to Goerss--Hopkins--Miller--Lurie, of a sheaf of spectra on the moduli of elliptic curves refining its structure sheaf \cite{ELL2}, and realizing an incarnation of this moduli stack in spectral algebraic geometry \cite{SAG}. From a certain point of view, spectral algebraic geometry has its motivating example in this construction, and was developed in order to give full mathematical meaning to the moduli stack of elliptic curves equipped with this ``topological" structure sheaf.

Taking global sections, one obtains a new cohomology theory called \emph{topological modular forms}, or TMF. This cohomology theory has many interesting features, spanning from homotopy-theory (it has information of the stable homotopy of spheres \cite{TMF_Book}) to mathematical physics (for example, it is the natural recipient of the Witten genus \cite{WitQuant}\cite{WitDir}).

Of great importance is also the study of an equivariant incarnation of elliptic cohomology. This theory was originally pioneered by the work of Kapranov--Ginzburg--Vasserot \cite{GKV}, that gave an axiomatic definition of it, and Grojnowski \cite{groj}, who gave a complex-analytic contruction of the theory based on the Atiyah--Segal completion theorem and equivariant localization. After these works started circulating, many mathematicians participated in the effort of refining the construction of equivariant elliptic cohomology, with Roşu \cite{Ros1} completing Grojnowski's picture and filling in the missing details in his construction. See also Ganter's \cite{Gan14} for a modern account of the construction, and \cite{Tomasini2023} for an algebraic construction based on adelic descent, and \cite{spong2024equivariantellipticcohomology2loop} for a construction that works without fixing a specific elliptic curve.
All these constructions are restricted to the characteristic zero setting: Grojnowski's original paper uses complex-analytic methods.
Achieving a construction that does not depend on the characteristic of the base field, and works completely at the level of spectral algebraic geometry, is the result of work of Gepner--Meier \cite{GepnerMeier2023} and announced work of Lurie \cite{ELL4}. More recent constructions include \cite{Gepner_Linskens_Pol_2026} and \cite{Linskens_Meier_pals}.

On the other hand, the algebraic geometry community has been interested in Hochschild homology. The Hochschild homology $\mHH(A)$ of a ring $A$ is the derived tensor product of $A$ with itself as a $A$-bimodule. Geometrically, for commutative rings, it can be interpreted as the derived self-intersection of the diagonal morphism of $\Spec A$. This can be equivalently viewed as the \emph{loop space} of $\Spec A$, the derived scheme of maps from a topological circle $S^1$ to $\Spec A$
\[
\cL\,\Spec A\coloneqq \underline{\mathrm{Map}}(S^1,\Spec A)\simeq\Spec \mHH(A)
\]
More generally, for any sufficiently nice stack $X$, its Hochschild homology can be obtained as the derived global functions on its loop space $\cL X$.
There are several invariants related to Hochschild homology, most notably cyclic and periodic cyclic homology, obtained from Hochschild homology using the additional input of a circle action, that Hochschild homology naturally carries via the multiplication action of $S^1$ on itself. 

Hochschild homology and, even more so, periodic cyclic homology are related to topology. One of the first instances of this phenomenon is the Hochschild--Kostant--Rosenberg theorem, that implies that periodic cyclic homology of a smooth scheme $X$ over the complex numbers computes, up to even-periodization, the singular cohomology of the analytification of $X$. 
A more refined version of the HKR theorem in ``equivariant context" (i.e. for quotient stacks) was proved by Halpern-Leistner--Pomerleano \cite[Theorem 2.10]{HalpernLeistnerPomerleano} in 2014: they show that for a quotient $X/G$ of a smooth quasi-projective scheme over $\bC$ the periodic cyclic homology computes equivariant topological K-theory of the analytification (with respect to the action of a maximal compact subgroup $M$ of $G$)
\[
\mHP(X/G)\simeq K_M(X^\an).
\]
Later, an alternative proof of a very similar statement (with minor differences in the set of hypotheses) statement has appeared as \cite[Theorem 5.5]{Tomasini2023}. A similar result holds by replacing the loop space $\cL X$ with the shifted tangent bundle $T_X[-1]$, a linearized version of the loop space. It was obtained under general assumptions by Pantev--Toën--Vaquié--Vezzosi \cite{PTVV} and Calaque--Pantev--Toën--Vaquié--Vezzosi \cite{CPTVV} and re-proved for quotient stacks in \cite[Theorem 5.16]{Tomasini2023}. In this case, one gets singular cohomology rather than topological K-theory.
Two more recent developments complete the picture: first, the beautiful paper \cite{MoulinosRobaloToen2022}, that imports the picture of chromatic homotopy theory to algebraic geometry. For an affine scheme $X$, Moulinos--Robalo--Toën construct a loop space $\cL_\bG X$ for every formal group $\bG$, and thus give a notion of $\bG$-Hochschild homology for any affine scheme, by taking global functions of the structure sheaf of the $\bG$-twisted loop space. Secondly, the paper \cite{SibillaTomasini2023}, that constructs an equivariant refinement of Moulinos--Robalo--Toën's $\bG$-Hochschild homology in the elliptic case, adapting it to quotient stacks. Moreover, it introduces a Tate construction with respect to the action of an elliptic curve in characteristic 0, giving an elliptic analogue of periodic cyclic homology, which is showed to recover Grojnowski's equivariant elliptic cohomology of the analytification.

{\bf What is done in this paper:}
The goal of this paper is to extend this circle of ideas to the universal case, to obtain a Hochschild homology and a periodic cyclic homology analogue of TMF and its variants. The main goal is to obtain a theory that allows to ``degenerate" elliptic cohomology to K-theory and singular cohomology, even in the equivariant context. This requires re-interpreting singular cohomology and K-theory in terms of singular cubics, which is done in Section \ref{section:HHnodal-cusp}. The next step is to assign a Hochschild homology and a periodic cyclic homology to Weierstrass cubics over a sufficiently general base stack $S$, which is done in Section \ref{section:families}. Finally, in Section \ref{section:universalfamilies}, we explicitly study three fundamental cases: the moduli of elliptic curves $S=\cM_{ell}$, the compactified moduli of elliptic curves $S=\overline{\cM}_{ell}$, and the moduli of Weierstrass cubics $S=\cM_{cub}$. This last case has the best properties, as it allows the desired degeneration to both K-theory, which is associated to the nodal curve, and singular cohomology, that is associated to the cuspidal curve. 

We now introduce in greater detail the structure of the paper, section by section.

\subsection*{Singular cubics}
The first step that we take is to consider the construction of quasi-constant maps that was introduced in \cite{SibillaTomasini2023} in the case of singular cubic curves over fields of characteristic 0. This amounts to extracting a collection of connected components of the mapping stack from a cubic curve to a target stack, usually a quotient of a smooth variety by the action of a reductive group.
We consider three different types of source for the quasi-constant maps: the projective line $\bP^1$, a cuspidal cubic curve $C$ and a nodal cubic curve $N$. 
\begin{customthm}{A}[Proposition \ref{proposition:quasiconstantP1}, Theorem \ref{thm:Map0nodeloop}]\label{introthm:Singularmap0}
        Let $X$ be a normal variety acted on by an algebraic torus $T$. We have the following equivalences:
\begin{align*}
        & \Mapo{\bP^1}{X/T}\simeq X/T \\
        & \Mapo{C}{X/T}\simeq T_{X/T}[-1]\\
        & \Mapo{N}{X/T}\simeq \cL X/T 
\end{align*}

\end{customthm}
In particular, the periodic cyclic homology theories associated to the singular cubics $C$ and $N$ recover $\bZ/2$-periodic equivariant cohomology and equivariant K-theory respectively:
\begin{customthm}{B}[Corollary \ref{cor:HKcubics}]\label{introthm:cuspnodeHP}
    The equivalences of Theorem \ref{introthm:Singularmap0} induce equivalences
\begin{align*}
    & \cO(\Mapo{C}{X/T})^{\mathrm{Tate}}\simeq H_T^{\bZ/2}(X^\an)    \\
    & \cO(\Mapo{N}{X/T})^{\mathrm{Tate}}\simeq K_T(X^\an)
\end{align*}
where the (derived) global sections are naturally modules over $\cO(\ft)=\cO(\mathrm{Lie}(T))$ and $\cO(T)$ respectively.
\end{customthm}
This is a direct consequence of work of \cite{CPTVV} in the shifted tangent bundle case, and is \cite[Theorem 2.17]{HalpernLeistnerPomerleano} in the loop space case; equivalently, it is \cite[Theorem 5.8, Theorem 5.18]{Tomasini2023}.
Whenever $X$ is acted on by a reductive group $G$, we obtain an analogous result by reducing to the maximal torus and passing to Weyl invariants:
\begin{customthm}{C}[Corollary \ref{cor:HKcubicsG}]
    The equivalences of Theorem \ref{introthm:Singularmap0} induce equivalences
\begin{align*}
    & \cO(\Mapo{C}{X/T})^{\mathrm{Tate},W}\simeq H_G^{\bZ/2}(X^\an)    \\
    & \cO(\Mapo{N}{X/T})^{\mathrm{Tate},W}\simeq K_G(X^\an)
\end{align*}
where the (derived) global sections are naturally modules over $\cO(\mathfrak{g})^G=\cO(\mathrm{Lie}(G))^G$ and $\cO(G)^G$ respectively.
\end{customthm}
To obtain Theorem \ref{introthm:Singularmap0}, we develop a formalism that allows us to recognize the cupidal curve and the nodal curve as pushouts in a category of stacks that we call \emph{strongly cohesive} (Definition \ref{def:stronglycohesive}), which may be of independent interest. This category of stacks is designed to treat all Milnor squares of stacks, i.e. commutative squares of stacks that globalize the notion of Milnor squares of rings, as pushouts. Similar notions appear under the name of ``geometric pushouts" in \cite{AlperHalpernLeistnerHallRydh2024} in the context of non-derived geometry.

This completes the picture initiated in \cite{SibillaTomasini2023}, giving a tripartite theory depending on Weierstrass cubics. A similar tripartite theory was introduced in \cite{BouazizKhan2025}, without references to Weierstrass cubics and using completely different techniques. The recent paper \cite{BouazizKhan2026} completes the theory originated in \cite{BouazizKhan2025}, developing a Tate construction.

\subsection*{Filtered Hochschild homology from cubics}

Our methods also allow us to recover the filtered Hochschild homology of Moulinos--Robalo--Toën \cite{MoulinosRobaloToen2022} and Raksit \cite{RaksitFiltered}, and to give a ``genuine equivariant" lift. Filtered Hochschild homology and the filtered circle has been considered in many other works \cite{Moulinos_Formal}\cite{Mondal_Reinecke}\cite{FPSS}\cite{FPSS_2} apart from the foundational ones. The problem of the filtered circle being a group also is of relevance, as the group structure would allow one to form a filtered enhancement of periodic cyclic homology. Moulinos--Robalo--Toën prove that the affinization of the filtered circle is a group, but a group structure on the filtered circle without affinizing has not appeared yet, and is of great importance in upgrading the constructions of \cite{MoulinosRobaloToen2022} from schemes to stacks. We produce this group structure by considerations based on the geometry of singular Weierstrass cubics.
This is done by considering the equation
\[
y^2z=x^3+ \lambda^2 x^2z
\]
for $\lambda \in k$, giving a family of curves over $\bA^1/\bG_m$ degenerating a nodal curve to a cusp. The curve described by the equation $y^2z=x^3+ \lambda x^2z$ can be viewed as a filtered stack (i.e. a stack over $\bA^1/\bG_m$), that we call the \emph{filtered nodal curve}.
A similar idea appears in \cite{Mondal_Reinecke}, where the authors construct the affinized filtered circle as the classifying stack of the unipotent homotopy group of the curve over $\bA^1/\bG_m$ described by the equation above. 
We obtain an alternative model of the filtered circle in terms of the geometry of the filtered nodal curve, as the relative classifying stack of the Cartier dual of its relative Jacobian over $\bA^1/\bG_m$:
\[
B_{\bA^1/\bG_m}\mathrm{Pic}^0(\cN_{fil}/\bA^1/\bG_m)^\mathrm{D}
\]
This presentation is automatically a group by construction. Moreover, mapping stacks out of this model into stacks with good properties (for example locally noetherian) are the same as mapping stacks from the usual filtered circle.

We consider quasi-constant maps relative to $\bA^1/\bG_m$, using as source the filtered nodal curve $\cN_{fil}$.
The stack of quasi-constant maps from the filtered nodal curve is then equivalent to the filtered loop space for all strongly cohesive stacks, in particular in equivariant contexts:
\begin{customthm}{D}[Theorem \ref{theorem:filteredloops}]
    For a smooth variety $X$ with an action of a torus $T$, there is an equivalence
       \[
        \cL_{fil}X/T\coloneqq\underline{\mathrm{Map}}_{/[\bA^1/\bG_m]}(S^1_{fil},X/T\times \bA^1/\bG_m)\simeq\underline{\mathrm{Map}}^0_{/[\bA^1/\bG_m]}(\cN_{fil},X/T\times\bA^1/\bG_m)
    \]
In particular, filtered Hochschild homology is given by
\[
\mHH_{fil}(X/T)\simeq \cO_{fil}(\underline{\mathrm{Map}}^0_{/[\bA^1/\bG_m]}(\cN_{fil},X/T\times\bA^1/\bG_m))
\]
where $\cO_{fil}$ denotes global sections regarded as a filtered complex.
Similarly, one has filtered periodic cyclic homology:
\[
\mHP_{fil}(X/T)\simeq \cO_{fil}(\underline{\mathrm{Map}}^0_{/[\bA^1/\bG_m]}(\cN_{fil},X/T\times\bA^1/\bG_m))^{\mathrm{Tate}}
\]
\end{customthm}
This gives us an alternative construction of filtered Hochschild homology in equivariant setups, built directly out of the geometry of singular cubic curves.

In order to achieve this, we build a general theory of pushouts in the relative setting, which is of independent interest. This theory allows generally to collapse the image of a degree two map to a single point, for stacks over a general base. This theory rests on our definition of strongly cohesive stacks \ref{def:stronglycohesive}. Our main application is the construction of general families of Weierstrass cubics with only cuspidal and nodal fibers.

In the subsequent sections of the paper, we enlarge the picture presented in this section. Instead of working over the moduli of the degeneration of the nodal curve to a cusp, we work more generally with curves over a base stack $S$ with good properties, and finally we move to the universal curves.

\subsection*{Curves over \texorpdfstring{$S$}{S}}
We associate a Hochschild homology theory and a periodic cyclic homology theory to any curve over a base stack $S$ with sufficiently good properties. This requires a relative notion of quasi-constant maps over the base $S$ (Definition \ref{definition:relativeMap0}). 
For a curve $C$ over $S$, the associated Hochschild homology of a variety $X$ is given by global functions on the quasi-constant maps relative to $S$
\[
\cHH_C(X)\coloneqq\cO_S(\underline{\mathrm{Map}}^0_{/S}(C,X\times S))
\]
thus yielding a quasi-coherent sheaf on $S$.
Defining periodic cyclic homology requires identifying an action on $C$-Hochschild homology generalizing the $S^1$-action on Hochschild homology in the standard situation. The group generalizing $S^1$ in this case is identified with the 1-shifted Cartier dual of the relative Jacobian of $C$, computed in the h-topology. This group naturally acts on $C$-Hochschild homology, and we define:
\[
\cHP_C(X)\coloneqq\cO_S(\underline{\mathrm{Map}}^0_{/S}(C,X\times S))^{\mathrm{Tate}}
\]
as a $\bZ/2$-periodic sheaf on $S$.

Extending the theory to the equivariant setting requires one to change the base relative to which one is working, in complete analogy to Grojnowski's approach to the definition of equivariant elliptic cohomology. In his work, given an algebraic torus $T$, $T$-equivariant elliptic cohomology is a coherent sheaf on the coarse moduli space of principal $T$-bundles of degree 0 on $E$, that he denotes by $E_T$. We mimic his approach by replacing the base $S$ of the non-equivariant setting with the coarse moduli space of degree 0 principal $T$-bundles on the curve $C$ \emph{relative} to $S$, that is (up to a choice of isomorphism $T\simeq\bG_m^n$) isomorphic to a fiber product $C_T\coloneqq C^\mathrm{sm}\times_{S}\dots\times_{S} C^{\mathrm{sm}}$ of $\mathrm{rk}(T)$-copies of the smooth locus $C^{\mathrm{sm}}$ of $C$ over $S$. Then the equivariant theory is obtained similarly to the non-equivariant one, except that $C_T$ replaces $S$ as a base (Definition \ref{definition:cHP}):
\begin{align*}
    & \cHH_C(X/T)\coloneqq\cO_{C_T}(\underline{\mathrm{Map}}^0_{/C_T}(C,X/T\times C_T)) \\
    & \cHP_C(X/T)\coloneqq\cO_{C_T}(\underline{\mathrm{Map}}^0_{/C_T}(C,X/T\times C_T))^{\mathrm{Tate}}
\end{align*}
Moreover, we can upgrade our definitions to actions of reductive groups by passing to invariants under the action of the Weyl group.
Taking fibers over geometric points in $S$, periodic cyclic homology associated to $C$ computes equivariant cohomology, K-theory or elliptic cohomology depending on whether the geometric fiber of $C$ is a cuspidal, nodal or elliptic curve respectively. This depends specifically on a base-change property of the stack of quasi-constant maps relative to $S$. 
Next, we focus on the universal cases.


\subsection*{The universal cases}
We now focus on applying the construction of $C$-Hochschild homology to universal curves. There are three cases of interest: the universal elliptic curve over the moduli stack of elliptic curves $\cM_{ell}$, the universal elliptic curve with nodal degeneration over the Deligne--Mumford compactification of the moduli stack of elliptic curves $\overline{\cM}_{ell}$, and the universal Weierstrass cubic curve over the moduli of cubics $\cM_{cub}$.

Working over the moduli of elliptic curves $\cM_{ell}$ yields a universal elliptic Hochschild homology (Definition \ref{definition:TMFHH}) and periodic cyclic homology (Definition \ref{definition:TMFHP}). Taking fibers over geometric points of this universal theory produces, via base-change, elliptic Hochschild homology and elliptic periodic cyclic homology associated to the corresponding elliptic curve. Then, thanks to \cite[Theorem 6.10]{SibillaTomasini2023} (a comparison isomorphism between elliptic periodic cyclic homology and equivariant elliptic cohomology) this implies that universal elliptic periodic cyclic homology acts as a model for universal equivariant elliptic cohomology. In analogy with the homotopy theory literature, we take global sections of the universal sheaf to obtain a $\mathrm{TMF}$ version of Hochschild homology and periodic cyclic homology. Contrary to what the name may suggest, $\mathrm{TMF}$-periodic cyclic homology is not a 2-periodic theory, in analogy with $\mathrm{TMF}$. Moreover, its value on the point computes the complexification of $\mathrm{TMF}$, i.e. the ring of weakly holomorphic modular forms with complex coefficients:
\begin{customthm}{E}[Proposition \ref{prop:modularforms}]
\[
\mHP_{\mathrm{TMF}}(\ast)\simeq \mathrm{MF}^\ast\otimes_{\bZ}\bC
\]  
where modular forms are viewed as a graded ring with modular forms of weight $k$ sitting in degree $2k$.
\end{customthm}


More generally, when working with quotients of quasi-projective complex smooth varieties $X$ by a torus group $T$, periodic cyclic homology associated to the universal elliptic curve $\cE^{un}$ produces a universal elliptic cohomology theory, in the sense that all fibers over elliptic curves recover Grojnowski's equivariant elliptic cohomology:
\begin{customthm}{F}[Theorem \ref{prop:basechangeTMF}]
Let $X$ be a quasi-projective smooth variety acted on by $T$. For any elliptic curve $E:\Spec k\to\cM_{ell}$, the natural pullback diagram
$$
\xymatrix{
\Mapo{E}{X/T}\ar[r]_-{p_E}\ar[d]^-{\phi_E} & E_T \ar[r]\ar[d]_{\phi}& \Spec k\ar[d]_{E} \\
\underline{\mathrm{Map}}^0_{/\cM_{ell}}(\cE^{un},X/T\times\cM_{ell}) \ar[r]^-{p} & \cE^{un}_T\ar[r] & \cM_{ell}
}
$$
induces equivalences
$$\phi^\ast\cHH_{\cE^{un}}(X/T)\simeq\cHH_E(X/T)$$
$$\phi^\ast\cHP_{\cE^{un}_T}(X/T)\simeq\cHP_E(X/T)\simeq\El_T(X^\an)$$
\end{customthm}
This theory thus has the same properties of the equivariant elliptic cohomology constructed by Spong \cite{spong2024equivariantellipticcohomology2loop}. The analogous construction in homotopy theory is \cite{GepnerMeier2023} due to Gepner--Meier. Over the complex numbers, we believe our theory coincides with theirs.

Similarly, one can
work relative to the Deligne--Mumford compactification $\overline{\cM}_{ell}$ of the moduli of elliptic curves. 
This has all the features of the previous situation, but computing the fiber over the geometric point  corresponding to the nodal curve in the compactified moduli yields a degeneration to the Hochschild homology or periodic cyclic homology associated to the nodal curve. Thanks to Theorem \ref{introthm:cuspnodeHP}, this computes equivariant K-theory. Thus, the periodic cyclic homology associated to the universal elliptic curve with nodal singular fiber has an extra degeneration to equivariant K-theory.
As in the previous case, one can take global sections, producing an analogue of $\mathrm{Tmf}$ theory, but at the equivariant level.
In the spectral world, a theory with these properties in currently under construction, with Davies--Linskens \cite{DavisLinskens} producing a spectral lift of $\overline{\cM}_{ell}$ through a construction of the Tate curve over $\mathrm{KU}[[q]]$ and the work of Smits \cite{smits2026toricconstructionspectraltate}, who develops a spectal enhancement of toric geometry and uses it to construct the Tate curve as a scheme over $\mathbb{S}[[q]]$.

The richest theory of all is obtained by working relative to the moduli of cubics $\cM_{cub}$: the associated periodic cyclic homology interpolates between all three equivariant cohomology theories.
The main inspiration for this part of this paper comes from the work Hill--Lawson \cite{HillLawson} on the construction of $\mathrm{tmf}$, the connective cover of $\mathrm{Tmf}$, through an analogue of Goerss--Hopkins--Miller over the moduli of cubic curves, in the non-equivariant case. 

{\bf Notation and Convention:}

\begin{itemize}
\item Throughout, $k$ is a field of characteristic $0$. In Section \ref{section:HHnodal-cusp} we assume moreover that $k$ is algebraically closed, and from Section \ref{section:universalfamilies} on, whenever analytifications or modular forms appear, $k=\bC$.
\item We refer to $(\infty,1)$-categories as \emph{categories}, to $\infty$-topoi as \emph{topoi} and to $\infty$-groupoids as \emph{spaces}, and $\cS$ denotes the category of spaces. A $0$-truncated space is called \emph{discrete} and the $0$-truncation of a space $X$ is written as $\pi_0(X)$. We will use $\pi$ groups only for spaces.

\item Everything is derived: tensor products, pullbacks, pushouts, limits and colimits are taken in the appropriate $\infty$-category. We say \emph{classical} for the underived counterpart.


\item We use \emph{cohomological} indexing throughout. For a module $M$ we write $H^i(M)$; $M$ is \emph{connective} if $H^i(M)=0$ for $i>0$, and \emph{coconnective} if $H^i(M)=0$ for $i<0$. The truncations $\tau^{\le n}$ and $\tau^{\ge n}$ satisfy $H^i(\tau^{\le n}M) = 0$ for $i>n$ and $H^i(\tau^{\ge n}M)=0$ for $i<n$, and the shift satisfies $H^i(M[1]) = H^{i+1}(M)$.


\item A morphism $Y\to S$ is \emph{$(-1)$-representable} if its base change along every map $\Spec \,R\to S$ is (representable by) a derived affine scheme; classically, an affine morphism. We reserve the word \emph{affine} for objects.

\item The Mapping spaces of stack are denoted by $\operatorname{Map}(X,Y)$, while $\Map{X}{Y}$ is the internal mapping stack. Similarly, the relative mapping spaces are doneted by $\operatorname{Map}_{/S}(X,Y)$, while $\Maprel{S}{X}{Y}$ is the relative mapping stack. $\mathrm{Map}^0$ and $\mathrm{Map}^0_{/S}$ denote their quasi-constant parts (Definitions \ref{def:mapo} and \ref{def:spaceRelMapo}).
\end{itemize}

{\bf Acknowledgments:} We are highly indebted to Nicolò Sibilla for numerous discussions on the topics of this paper, for his constant guidance and encouragement, and for suggesting us to consider this project in the first place. We also thank him for providing comments on early drafts of this paper, and (correctly) guassing that the Tate construction should involve inverting the dualizing line bundle.
Intellectual debt is owed to Gabriel Ribeiro as well. We thank him for his interest in our work, for the many interesting discussions on Cartier duality and other topics related to this work, and for his kindness in providing very useful comments on a draft of this paper. Most of all, we are really grateful to both Gabriel Ribeiro and Andy Jiang for coming up with the idea of considering the derived h-topology when dealing with shifted Cartier duals of additive groups, and then suggesting it to us. This suggestion really helped us shape this paper into what it is now. 
The second author would like to thank Laurent Smits, for his interest and a nice discussion. Moreover, we thank Joshua Mundinger for sharing with us that he independently considered the dual of the Jacobian for similar applications.

{\bf AI use:} All ideas in this paper have been developed without AI assistance. 

\section{Preliminaries}

\subsection{Weierstrass Cubics}\label{ssec:weierstrassCubics}
Throughout this section, $k$ is a field of characteristic $0$. In this section we asume that $k$ is algebraically closed. In section \ref{section:families} relative case (which includes different bases such as general ring) is treated. All schemes and stacks are considered over $\Spec k$. We study projective, reduced, irreducible cubic curves together with a distinguished smooth rational point (the “point at infinity”). Over $k$ such a curve belongs to one of three types:
\begin{itemize}
\item \textbf{smooth} (an elliptic curve),
\item \textbf{nodal} (a rational curve with one node),
\item \textbf{cuspidal} (a rational curve with one cusp).
\end{itemize}
The three types will be denoted $E$, $N$, $C$ respectively. In this section we will recall the most basic results that are standard and can be found in \cite[III.3]{Silverman09}, to fix the notation, and some other results that we will use about their line bundles and their $G$-principal bundles that can be found in \cite{Friedman01}.
\subsubsection{The Weierstrass equation}
Because $\operatorname{char}(k)\neq 2,3$, every such curve can be written globally (after a projective change of coordinates that sends the distinguished point to $[0:1:0]$) in the short Weierstrass form
$$
y^2 = x^3 + a x + b,\qquad a,b\in k,
$$
viewed inside $\bP^2$ with homogeneous coordinates $[x:y:z]$ and affine equation $y^2 = x^3 + a x + b$ (the point at infinity is $z=0$). 
The \textbf{discriminant} is defined as $\Delta = -16\,(4a^3+27b^2)$, and the three types of curves are classified by it as follows:
$$
E \text{ (smooth) elliptic curve iff } \Delta \neq 0;
$$
$$
N \text{ nodal curve iff } \Delta = 0 \text{ and } (a,b)\neq(0,0);
$$
$$
C \text{ cuspidal iff } (a,b)=(0,0).
$$

\subsubsection{Normalization and pushout descriptions}
All three curves have normalization, which is an isomorphism for the smooth elliptic curve, and for the singular ones it identifies two distinct points (node) or a point with a tangent direction (cusp). It will be useful to have different descriptions of the normalization of these curves. In Theorem \ref{thm:recognition} we will reconstruct the normalization for families of singular cubics and the following description will be ideal.

\begin{lemma}\label{lem:propertiesSingularCurves}
Let $Y$ be a projective nodal or cuspidal cubic over an algebraically closed field $k$,
let $y$ be its singular point, $\mathfrak m\subset\cO_Y$ the ideal of $y$, and
$\widetilde{\cO}_Y$ the normalization of $Y$. Then
\[
\cEnd(\mathfrak m)\ \simeq\ \widetilde{\cO}_Y ,
\]
the normalization is $\bP^1_k$, and the preimage of $y$ in it has length two.
\end{lemma}

\begin{proof}
Both sides agree with $\cO_Y$ away from $y$, where $\mathfrak m\simeq\cO_Y$ and the
normalization is an equivalence. Since $\cEnd(\mathfrak m)$ is an internal hom, hence computed affine-locally, and since $\mathrm{End}$ of a finitely presented module commutes with
localisation, the assertion is one about the local ring $R:=\cO_{Y,y}$ and its normalization
$\widetilde R$.

For a reduced noetherian ring $R$ and an ideal $I$ containing a nonzerodivisor one has
\[
R\ \subseteq\ \mathrm{End}_R(I)\ \subseteq\ \widetilde R
\]
inside the total ring of fractions: an endomorphism of $I$ is multiplication by an element of that ring, and that element is integral over $R$ because $I$ is a faithful finite $R$-module. Here $R$ is reduced, being the local ring of an integral curve, and every nonzero element of $\mathfrak m$ is a nonzerodivisor. It therefore suffices to prove $\widetilde R\subseteq\mathrm{End}_R(\mathfrak m)$, for which it suffices that $\mathfrak m$ be a module over $\widetilde R$.

That is a computation in the two complete local rings. In the cuspidal case $\widetilde R = k[[t]]$ and $R=k+t^2k[[t]]$, so $\mathfrak m = t^2k[[t]]$; in the nodal case $\widetilde R=k[[t]]\times k[[t']]$ and $R=\{(f,g)\ :\ f(0)=g(0)\}$, so $\mathfrak m=(t)\times(t')$. In both cases $\mathfrak m$ is an ideal of $\widetilde R$ --- indeed it is the conductor --- which is what was required.

For the last two assertions, $\widetilde R$ is regular, so the normalization of $Y$ is a smooth projective curve mapping birationally onto $Y$; its genus is $p_a(Y)-\delta_y=1-1=0$, the $\delta$-invariant being $\dim_k\widetilde R/R=1$ in both displays above, so it is $\bP^1_k$. The preimage of $y$ is $\Spec(\widetilde R/\mathfrak m\widetilde R)
=\Spec(\widetilde R/\mathfrak m)$, which is $k[t]/t^2$ in the cuspidal case and
$k\times k$ in the nodal case, of length two.
\end{proof}

In fact, the normalization of each singular cubic fits into a pushout square. This description will be the key insight for our main results about nodal and cuspidal curves, namely Theorem \ref{thm:Map0nodeloop}.

\begin{proposition}\label{prop:schemesPushoutnodal}
    The nodal cubic $N$ is obtained from $\bP^1$ by identifying two distinct points $x,y$. More precisely, there is a pushout in the category of algebraic spaces
    $$
    \xymatrix{
    \Spec k \sqcup \Spec k \ar[r] \ar[d]_{x\sqcup y} & \Spec k \ar[d] \\
    \bP^1 \ar[r]^{\nu} & N
    }
    $$
    where the top horizontal map is the identity on each component, the left vertical map sends the two copies of $\Spec k$ to the points $0$ and $\infty$, the bottom horizontal map is the normalization, and the right vertical map is the singularity. 
\end{proposition}
\begin{proposition}\label{prop:schemesPushoutcuspidal}
    The cuspidal cubic $C$ is obtained from $\bP^1$ by identifying a double point $z: \Spec k[\varepsilon]/(\varepsilon^2) \to \bP^1$ identify with its reduction $z^{\mathrm{red}}:\Spec k \to \bP^1$. More precisely, there is a pushout in the category of algebraic spaces
    $$
    \xymatrix{
    \Spec k[\varepsilon]/(\varepsilon)^2 \ar[r] \ar[d]_{z} & \Spec k \ar[d] \\
    \bP^1 \ar[r]^{\nu} & C
    }
    $$
    where the top horizontal map is the inclusion of the double point, the left vertical is the point $z$, the bottom horizontal map is the normalization, and the right vertical map is the singularity. 
\end{proposition}
\begin{proof}[Proof of Propositions \ref{prop:schemesPushoutnodal} and \ref{prop:schemesPushoutcuspidal}]
    It is a standard fact, but both cases can be seen as a particular case of a Ferrand pushout \cite{Ferrand2003} in the category of schemes, algebraic spaces \cite{TemkinTyomkin2016} or even algebraic (quasicompact quasisepareted) stacks \cite{AlperHalpernLeistnerHallRydh2024}.
\end{proof}

\subsubsection{The connected component of their Picard stacks}\label{subsec:connComponentPic}
For any curve $X$ the stack $\Pic X$ is the group stack that classifies line bundles on $X$, and $\mathrm{Pic} X$ its coarse moduli. When $X$ is proper the degree of any line bundle $\cL$ is given by $\deg \cL = \chi(X;\cL)-\chi(X;\cO_X)$. Recall that the group stack that classifies line bundles of degree $0$, $\Pico X$, is the connected component of $\Pic X$ and $\mathrm{Pic}^0 X$ its coarse moduli space.
\begin{proposition}\label{prop:picoSingularCurve}
    Let $X$ be a singular (proper) curve with normalization $\nu: X^{\nu}\to X$. For any line bundle $\cL$ on $X$, its degree can be defined via the normalization, namely:
    $$
    \deg \cL = \deg \nu^{*}\cL.
    $$
\end{proposition}

\begin{proof}
    It is a classical fact that the normalization of a such a curve is a birational map \cite[Lemma 29.55.7, TAG035E]{StacksProject}. Then the proposition follows from \cite[Lemma 33.44.4, TAG0AYQ]{StacksProject}.
\end{proof}


\begin{example}\label{example:picoCubics}
We list a few cases that are important for our purposes.
    \begin{itemize}
    \item For the projective line $\bP^1$ the Picard stack is $\Pic \bP^1 \simeq \bZ\times B\Gm$, its coarse moduli is $\mathrm{Pic}\bP^1 \simeq \bZ$. For the projective line the connected component of the Picard stack is $\Pico \bP^1 \simeq B\Gm$ and its coarse moduli $\mathrm{Pic}^0 \bP^1$ is trivial, so the only degree zero line bundle is the trivial.
    \item For an elliptic curve $E$ the connected component of the (coarse moduli) of the Picard stack is isomorphic to itself, $\mathrm{Pic}^0 E \simeq E$ as a group scheme (more generally, for any abelian variety $A$, it is known to be its dual abelian variety $\mathrm{Pic}^0 A \simeq A^{\vee}$).
    \item For a nodal curve $N$ by proposition \ref{prop:picoSingularCurve} a line bundle $\cL$ is of degree $0$ iff $\nu^*\cL$ is of degree $0$, since the normalization of $N$ is $\bP^1$ then $\cL$ is degree zero iff $\nu^* \cL$ is trivial. Intuitively, a line bundle on $N$ is a line bundle on the normalization $\bP^1$ together with a gluing datum at the identified points, and this gluing condition yields an element of $\Gm$, therefore, $\mathrm{Pic}^0 N \simeq \Gm$ and $\Pico N \simeq \Gm\times B\Gm$
    \item For a cuspidal curve $C$ similarly to a nodal, a line bundle $\cL$ is degree zero iff $\nu^* \cL$ is trivial. Contrary to the nodal curve, for the cusp the gluing datum involves a tangent vector and yields an additive parameter, therefore $\mathrm{Pic}^0 C\simeq \Ga$ and $\Pico C \simeq \Ga \times B\Gm$.
\end{itemize}
\end{example}

\subsubsection{Semistable principal \texorpdfstring{$G$}{G}-bundles of degree \texorpdfstring{$0$}{0}}
The following is a summary of useful facts proved in chapter 3 of \cite{Friedman01} that we will use later, the only differences is that \cite{Friedman01} works over $k= \bC$, the arguments apply verbatim over any field of characteristic $0$. Let $G$ be a reductive algebraic group over $k$ (in later applications $G$ will often be a torus) and $X$ a (proper) curve. A principal $G$-bundle $\cP\to X$ is said to have \textbf{degree $0$} if for every representation $\rho:G\to \operatorname{GL}(V)$, the associated vector bundle $\cP\times^\rho V$ has degree $0$. Equivalently, using the adjoint representation, one requires $\deg(\cP(\mathfrak{g}))=0$ where $\mathfrak{g} = \mathrm{Lie}(G)$.

For a (smooth) elliptic curve, the usual notion of semistability (in the sense of Ramanathan) coincides with slope‑semistability of the associated vector bundles. For the singular curves, a natural notion is to demand that the pullback of $\cP$ to the normalization $\bP^1$ be trivial (or more generally that it be semistable of degree $0$ on each component). Following \cite[Theorem 3.4.1]{Friedman01}, the moduli stack of semistable degree‑$0$ principal $G$-bundles on $X$ is as follows:
\begin{itemize}
\item For an elliptic curve $E$, the stack is a smooth Artin stack of dimension $\dim(G)$; for $G$ a torus $T$ of rank $r$, it is isomorphic to the $r$-fold product $E^r$ (with the natural group structure).
\item $N$ nodal: the stack is $[G/G]$, i.e., the quotient stack of $G$ by the adjoint action of $G$ on itself. Its coarse moduli space is the affine GIT quotient $G/\!/G$.
\item $C$ cuspidal: the stack is $[\mathrm{Lie}(G)/G]$, where $G$ acts on its Lie algebra via the adjoint representation. Its coarse moduli space is $\mathrm{Lie}(G)/\!/G$.
\end{itemize}

For $G=\Gm$, these reproduce the Picard stacks above:
\begin{align*}
[\Gm/\Gm] &\simeq \Gm\times B\Gm,\\
[\Ga/\Gm] &\simeq \Ga\times B\Gm.
\end{align*}
For $G$ a torus $T$, $[T/T]$ is a product of copies of $B\Gm$ and $\Gm$; this will be used later.

In the next section we will recall some known facts about families of these curves. We summarize the data of the normalization, and the Jacobian of integral projective curves of arithmetic genus one. In each row $y$ denotes the singular point, $\nu\colon\widetilde Y\to Y$ the normalization and $Z:=\nu^{-1}(y)$.
\begin{table}[ht]
\centering
\renewcommand{\arraystretch}{1.35}
\newcommand{\rowrule}{\addlinespace[3pt]\cmidrule{1-3}\addlinespace[3pt]}
\label{tab:three-fibers}
\begin{tabular}{@{}lp{0.44\textwidth}p{0.30\textwidth}@{}}
\toprule
fiber $Y$ & Data of the normalization & Jacobian
$\mathrm{Pic}^0_{Y/k}\simeq Y^{\mathrm{sm}}$\\
\midrule
Smooth
& $\nu=\id$ and $\widetilde Y=Y$; $Z=\emptyset$ and nothing is identified.
& $E$, an elliptic curve.\\
\rowrule
nodal
& $\widetilde Y\simeq\bP^1_k$ and $Z\simeq\Spec(k\times k)$, two distinct
$k$-points collapsed to $y$.
& $\bG_m$, a split torus of rank one: affine, with
$\pi_1^{\mathrm{\acute et}}\neq0$.\\
\rowrule
cuspidal
& $\widetilde Y\simeq\bP^1_k$ and $Z\simeq\Spec k[\epsilon]/(\epsilon^{2})$, a
doubled $k$-point collapsed to $y$.
& $\bG_a$, unipotent of dimension one: affine and simply connected.\\
\bottomrule
\end{tabular}
\end{table}

\subsection{Families of Weierstrass Cubics}
We now consider flat families $\cC\to S$ of the above curves. Here $S$ can be any $k$-scheme, and each geometric fiber of $\cC\to S$ is a reduced, irreducible cubic curve of arithmetic genus $1$ (smooth, nodal or cuspidal) together with a relative smooth rational section $\sigma:S\to\cC$ (the “point at infinity”). Such families are sometimes called \textit{Weierstrass families} \cite{Friedman01}.\\


\subsubsection{The relative Picard Stack}\label{sssec:relativePicardStacks}
For a family $f:\cC\to S$, define the relative Picard stack $\relPic{S}\cC$ as the stack whose $T$-points (for $T\to S$) are line bundles on $\cC\times_S T$. The degree of a line bundle on each fiber is defined via the normalization of the fiber (as in §\ref{subsec:connComponentPic}); this yields an open substack $\relPico{S}\cC$ consisting of line bundles whose restriction to every fiber has degree $0$.  
Because the fibers are integral and $f$ has a section, $\relPico{S}\cC$ is a smooth group scheme over $S$ when $\cC\to S$ is a family of smooth elliptic curves. For families that include singular fibers it remains an algebraic stack, smooth over $S$ of relative dimension $1$.


\begin{proposition}\label{prop:picoFamily}
    Let $\cC\to S$ be a family of Weierstrass curves, then there is an isomorphisms $\relPico{S}\cC \simeq \cC^{sm} \times B\Gm$.
\end{proposition}
\begin{proof}
    It is a simple generalization of \cite[section 3.14]{Friedman01}.
\end{proof}

\subsubsection{Relative semistable degree \texorpdfstring{$0$}{0} principal bundles}
For a reductive group $G$, a family of principal $G$-bundles of relative degree $0$ on $\cC\to S$ is a $G$-torsor $\cP\to \cC$ such that on each fiber $C_s$, the restriction $\cP|_{C_s}$ has degree $0$ (as defined via the adjoint representation). The moduli stack $\relBun{G}{S} \cC$ of such objects is an algebraic stack locally of finite type over $S$.  
When $\cC\to S$ is a family of smooth elliptic curves, $\relBuno{G}{S}\cC$ is a smooth Artin stack; for the nodal/cuspidal families, it can be described locally on $S$ as a quotient stack by $G$ acting on itself or on its Lie algebra, as in the fiber case. The following proposition is a simple generalization of Proposition \ref{prop:picoFamily} and gives a very concrete description of $\relBuno{G}{S}\cC$ when $G$ is a torus.
\begin{proposition}
    Let $\cC \to S$ be a family of Weierstrass curves and $T\to S$ a torus of rank $n$, then there is an isomorphism $\relBuno{T}{S}(\cC) \simeq \left(\cC^{sm}\right)^{\times n} \times (B \Gm)^{\times n}$.
\end{proposition}

\subsubsection{Moduli stacks}\label{sssec:moduliStacks}
We now describe the moduli stacks that organise all families of the three types of curves. They are all obtained from the same atlas $\mathbb{A}^2_k = \Spec k[a,b]$ by taking quotients by the $\Gm$-action
\[
t\cdot (a,b) = (t^{4}a,\;t^{6}b),\qquad t\in\Gm.
\]
Define
\[
\cM_{\text{cub}} := \bigl[\mathbb{A}^2 / \Gm\bigr],\qquad
\overline{\cM}_{ell}:= \bigl[(\mathbb{A}^2\setminus\{0\}) / \Gm\bigr],\qquad
\cM_{ell} := \bigl[(\mathbb{A}^2\setminus\{\Delta=0\}) / \Gm\bigr].
\]
Here $\Delta = -16(4a^3+27b^2)$ is the discriminant. Because the open subsets are $\Gm$-invariant, the three stacks are open substacks:
\[
\cM_{ell} \subseteq \overline{\cM}_{ell}\subseteq \cM_{\text{cub}}.
\]

\begin{itemize}
\item $\cM_{\text{cub}}$ is the moduli stack of all projective reduced irreducible cubic curves with a smooth rational point (smooth, nodal, cuspidal). It is a smooth Artin stack of dimension $1$ (the cuspidal curve contributes a $\Gm$‑stabilizer, so the stack is not Deligne‑Mumford).
\item $\overline{\cM}_{ell}\simeq \mathbb{P}(4,6)$, the weighted projective line of weights $4$ and $6$. It is the Deligne–Mumford compactification of $\cM_{ell}$; its points correspond to smooth or nodal cubics. The cusp is removed, so the only remaining singular fiber is the nodal cubic, which has automorphism group $C_2$ (of order $2$). Consequently, $\overline{\cM}_{ell}$ is a Deligne‑Mumford stack. More precisely, the universal nodal curve has an automorphism group $C_2$ over the generic point of the boundary.
\item $\cM_{ell}$ is the moduli stack of smooth elliptic curves (with a rational point). It is a Deligne‑Mumford stack of dimension $1$, smooth over $k$.
\end{itemize}

\subsubsection{Universal families}\label{sssec:univFamilies}
The universal cubic is obtained from the tautological family over $\bA^2$:
\[
C^{\text{un}} = \bigl\{ (a,b,x,y) \mid y^2 = x^3+ax+b \bigr\} \subset \bA^2\times\bP^2,
\]
together with the $\Gm$-action
\[
t\cdot(a,b,x,y) = (t^4a,t^6b, t^2x, t^3y)
\]
(where the point at infinity is $[x:y:z]=[0:1:0]$ with $z$ invariant). The projection $C^{\text{un}} \to \bA^2$ is $\Gm$-equivariant, hence descends to a morphism
\[
\cC^{\text{un}} := [C^{\text{un}} / \Gm] \to [\mathbb{A}^2 / \Gm] = \cM_{\text{cub}}.
\]
This is the universal family over $\cM_{\text{cub}}$, its fibers include the smooth elliptic curves ($\Delta = -16(4a^3+27b^2)\neq0$), the nodal cubic ($\Delta=0$, $(a,b)\neq(0,0)$) and the cuspidal cubic ($a=b=0$). Restricting to the open substack $\overline{\cM}_{ell} \subseteq \cM_{cub}$ gives the universal family $\overline{\cE}^{\text{un}} \to\overline{\cM}_{ell}$. We have the following Cartesian diagrams
$$
\xymatrix{
\overline{\cE}^{\text{un}} \ar[r] \ar[d] & \cC^{\text{un}} \ar[d] & C/\Gm \ar[l] \ar[d] & C \ar[l] \ar[d] \\
\overline{\cM}_{ell}\ar[r] & \cM_{cub} & B\Gm \ar[l] & \Spec k, \ar[l]
}
$$
where $C$ is the cuspidal curve. The fiber of $\overline{\cE}^{\text{un}}$ over a generic point is an elliptic curve, and over the boundary point it is the quotient $N/C_2$. Restricting to the open substack $\cM_{ell}\subseteq \overline{\cM}_{ell}$ gives the universal family $\cE^{\text{un}} \to \cM_{ell}$. We have the following Cartesian diagrams
$$
\xymatrix{
\cE^{\text{un}} \ar[r] \ar[d] & \overline{\cE}^{\text{un}} \ar[d] & N/C_2 \ar[l] \ar[d] & N \ar[l] \ar[d] \\
\cM_{ell} \ar[r] & \overline{\cM}_{ell}& BC_2 \ar[l] & \Spec k, \ar[l]
}
$$
where $N$ is the nodal curve.

\begin{proposition}
    The relative Picard of the universal curve of cubics is $\relPico{\cM_{cub}}\cC^{\text{un}} \simeq \cC^{sm} \times B\Gm$, where $\cC^{sm}$ is the smooth locus of the universal curve $\cC^{un}$, and fit into the following Cartesian diagrams
    $$
    \xymatrix{
    \cE^{\text{un}} \ar[r] \ar[d] & \cC^{sm} \ar[d] & \Gm \ar[r] \ar[d] & \cC^{sm}  \ar[d] & \Ga \ar[r] \ar[d] & \cC^{sm}  \ar[d] \\
    \cM_{ell} \ar[r] & \cM_{cub} & \Spec k \ar[r]^{N}  & \cM_{cub} & \Spec k \ar[r]^{C} & \cM_{cub}
    }
    $$
    where in the second diagram $\Spec k \to \cM_{cub}$ is the point corresponding to the nodal curve, and on the third diagram the one corresponding to the cuspidal curve.    
\end{proposition}

\subsection{Basic notions from derived algebraic geometry}
We discuss a few fundamental aspects of derived algebraic geometry that we will use in this paper and fix the notations we will adopt.
We will use cohomological indexing conventions, to follow the style of the HAG series by Toën--Vezzosi \cite{HAGI}\cite{HAGII}.

Fix a field $k$ of characteristic 0.
Let 
\[\CAlgcn_k\]
be the category of connective $\mathbb{E}_\infty$ $k$-algebras. This category is equivalent to category of commutative differential graded $k$-algebras (cdgas) concentrated in negative cohomological degree, or simplicial commutative $k$-algebras.
Discrete algebras embed fully faithfully, with left adjoint to the inclusion being the functor $H^0$. Similarly, one can form higher cohomology groups $ H^i$, and for every connective $\mathbb{E}_{\infty}$ $k$-algebra $A$ the higher homotopy groups $H^{-i}(A)$ are modules over the $k$-algebra $H^0(A)$.
Let \[\dAff = (\CAlgcn)^{\op}\] be the category of \emph{derived affine schemes}. 
The category of \emph{prestacks} is the presheaf category
\[
\mathrm{dPreSt}_k\coloneqq\mathcal{P}(\dAffk)
\]
The notion of étale maps \cite[Definition 2.2.2.3]{HAGII} endows the category $\dAff$ with the structure of a site.
In particular, one can consider the category of sheaves on this site
\[
\mathrm{Sh}(\dAff,\mathrm{et})
\]
which is a full subcategory of the presheaves. In particular, this is a localization: the full inclusion is a right adjoint, and we denote the left adjoint sheafification functor by $(-)^{et}$. For a general topology $\tau$, it will be denoted by $(-)^\tau$.
The category of \emph{derived stacks} over $k$ is the category of hypercomplete sheaves \[\dSt_k\coloneqq\mathrm{Sh}^{\mathrm{hyp}}(\dAff,\mathrm{et})\] 
over derived affine schemes with respect to the étale topology. In other words, we single out the full subcategory of sheaves satisfying the Whitehead theorem, i.e. those for which isomorphisms $\mathcal{F}\to\mathcal{G}$ are detected by the maps of homotopy sheaves $\pi_i\mathcal{F}\to\pi_i\mathcal{G}$ (the sheafification of the functors sending a derived affine $\Spec A$ to $\pi_i(\mathcal{F}(\Spec A))$). Equivalently, those are sheaves that satisfy descent for hypercovers as well as \v{C}ech covers.
For more details, see \cite[6.5.2,6.5.3]{HTT}.

\emph{Classical} (equivalently, \emph{underived} or \emph{discrete}) stacks embed fully faithfully in derived stacks, with the embedding having a right adjoint $t_0$ called \emph{truncation functor}. A derived stack $X$ whose truncation $t_0 X$ is a scheme will be called a \emph{derived scheme}.

\subsubsection{Quasi-coherent sheaves and vector bundles}\label{ssec:qcohVectorBundles}
Given a connective $\mathbb{E}_{\infty}$ $k$-algebra $A$, we let $\Mod_A\coloneqq \Mod_A(\Sp)$ be the category of spectral $A$-modules. For a derived stack $X$, we denote by $\QCoh(X)$ its category of quasi‑coherent sheaves, defined as
\[
\QCoh(X)\coloneqq\lim_{\Spec A\to X}\Mod_A
\]
The category $\QCoh(X)$ comes with a natural $t$-structure, composed of \emph{connective} and \emph{coconnective} objects, and a natural symmetric monoidal structure denoted $\QCoh(X)^\otimes$. Connective objects are characterized, in our conventions, by the vanishing of the cohomology groups in negative cohomological degree. 
We denote commutative algebra objects in $\QCoh(X)$ by $\CAlg(\QCoh(X))$, while  $\CAlg(\QCoh(X))^{\mathrm{cn}}$ denotes those whose underlying object is connective. Global sections are $\Gamma(X,\cF)\in\Mod_k$, the mapping object in $\QCoh(X)$ from the monoidal unit $\cO_X$ to $\cF$, computed over $k$, and $H^i(X,\cF):=H^i\Gamma(X,\cF)$; thus $H^0(X,\cF)=H^0 \underline{\operatorname{Map}}_{\QCoh X}(\cO_X,\cF)$.
Dualizable objects with respect to the tensor product are called \emph{perfect complexes}:
\[
\mathrm{Perf}(X)\coloneqq\QCoh(X)^{\mathrm{dbl}}.
\]
A \emph{vector bundle} of rank $n$ on $S$ is an object $\cE\in\QCoh(S)$ such that $\cE_\eta$
is, for every $\eta\colon\Spec R\to S$, a retract of $R^n$. Equivalently $\cE_\eta$ is flat with $H^0(\cE_\eta)$ finitely generated projective of rank $n$ over $H^0(R)$. Equivalently
$\cE_\eta\simeq H^0(\cE_\eta)\otimes_{H^0(R)}R$ with $H^0(\cE_\eta)$ finitely generated projective of rank $n$. See \cite[\S7.2.2]{HA} for the equivalence of these conditions and \cite[\S1.3.7]{HAGII} for the resulting substack of $\QCoh$. The conditions are stable under base change, and local for the flat topology, so it suffices to verify them on one flat cover. Every vector bundle is dualizable and $\cEnd(\cE) \simeq \cE \otimes \cE^\vee$, and $\tr$ denotes the
categorical trace, so that $\tr(\id_\cE)=\rk(\cE)\cdot\id_{\cO_S}$ and $\tr$ is additive on the diagonal blocks of an endomorphism of a direct sum.

An object $\cF\in\QCoh(S)$ is \emph{flat} if $\cF\otimes(-)$ carries discrete objects to discrete objects. Flatness is
stable under direct sums and retracts. Vector bundles are flat.
\\
For $\cA\in\CAlg(\QCoh(S))^{\mathrm{cn}}$ the \emph{relative spectrum} is the object $\Spec_S\cA\in\dSt_{/S}$ with functor defined by
\[
(\Spec_S\cA)\bigl(T=\Spec R\xrightarrow{\,f\,}S\bigr):=\operatorname{Map}_{\CAlg_R^{\mathrm{cn}}}\bigl(f^*\cA,R\bigr),
\]
It is a hypersheaf because $\operatorname{Map}_{\CAlg_R}(f^*\cA,-)$ preserves limits. Writing $p\colon Y\to S$, it satisfies
\begin{equation*}
    \operatorname{Map}_{\dSt_{/S}}\bigl(Y,\Spec_S\cA\bigr)\ \simeq\ \operatorname{Map}_{\CAlg(\QCoh(S))}\bigl(\cA,p_*\cO_Y\bigr),
\end{equation*}
so $\Spec_S$ is right adjoint to $Y \to \tau^{\leq0} p_* \cO_Y$ and is fully faithful. A morphism $p:Y \to S$ is \emph{$(-1)$-representable} if, for any map $\Spec R \to S$ the pullback $Y\times_S \Spec R$ is affine. Equivalently, $p$ is $(-1)$-representable exactly when the unit $Y\to\Spec_S(p_*\cO_Y)$ is an equivalence, and therefore $(-1)$-representable morphisms to $S$ are the same data as connective commutative algebra objects of $\QCoh(S)$. We use the terminology of \cite[Definition 1.3.3.1]{HAGII}: a stack is $(-1)$-geometric if it is representable, that is if it lies in $\dAff_k$, and a morphism is $(-1)$-representable if its base change along every representable stack is representable. This is the lowest level of the geometric hierarchy and, it is what is classically called an affine morphism, and we reserve the word \emph{affine} for objects, that is for the representable stacks themselves.

For a vector bundle $\cE$ on $S$ we write
\[
\Tot(\cE):=\Spec_S\Sym(\cE^\vee),\qquad
\Tot(\cE)(T\to S)\simeq\operatorname{Map}_{\QCoh(T)}(\cO_T,\cE_T),
\]
for its total space. Its zero section is denoted $0_\cE$, and $\Tot(\cE)$ is a group object of $\dSt_{/S}$ under addition. Torsors under $\Tot(\cL)$, for $\cL$ a line bundle (rank $1$ vector bundle), are classified by $H^1(S,\cL)$.

For a vector bundle $\cE$ and $f\colon T\to S$, let $\bigl(\QCoh(T)_{f^*\cE/}\bigr)^{\simeq}$ be the maximal subgroupoid of the coslice. The \emph{projectivisation} $\bP(\cE)$ is defined by
\[
\bP(\cE)(T\xrightarrow{\,f\,}S)\ \subseteq\ \bigl(\QCoh(T)_{f^*\cE/}\bigr)^{\simeq},
\]
the full subspace spanned by pairs $(\cL, u: f^*E\to \cL)$ with $\cL$ a line bundle, $u$ surjective on $H^0$ and $\fib(u)$ a vector bundle. Being spanned by a condition stable under equivalence, this is a union of connected components, hence a monomorphism of spaces, and specifying it amounts to specifying a condition on the $\pi_0$ of these spaces. Both $\Tot(\cE)$ and $\bP(\cE)$ are representable by derived schemes over $S$ and are compatible with arbitrary base change in $S$ by construction; after pullback to a classical affine, $\bP(\cE)$ is the projective bundle of \cite[4.1.1, 4.2.3]{EGA2}, and the derived functor of points in terms of line bundles is as in \cite[\S 2]{Hek21}. For $\cE$ of rank $n+1$ we call $\bP(\cE)\to S$ a \emph{$\bP^n$-bundle}.

A $(-1)$-representable morphism is a \emph{closed immersion} (respectively an \emph{open immersion}) if its pullback from an affine is a closed immersion of affines (respectively an open immersion of affines). Equivalently, a morphism $\iota\colon Q\to X$ is a closed immersion if it is $(-1)$-representable and $\cO_X\to\iota_*\cO_Q$ is surjective on $H^0$. For a given closed immersion $\iota$ we defined its \emph{ideal} as
\[
\mathcal{J}_\iota:=\fib\bigl(\cO_X\to\iota_*\cO_Q\bigr)\ \in\ \QCoh(X),
\]
which is connective by surjectivity. Closed immersions are stable under base change, and we write $X\smallsetminus\iota(Q)$ for its open complement.

Several definitions of morphisms, like finite, flat, smooth, proper, separated, of finite presentation, are local on the target and are imposed by requiring them after base change along every affine of the target, therefore, for a $(-1)$-representable morphism $\Spec_S\cA\to S$ they translate into conditions on $\cA$.
A morphism $q\colon Z\to S$ is of \emph{degree $n$} if it is
$(-1)$-representable and $q_*\cO_Z$ is a vector bundle of rank $n$. Such a $q$ is automatically finite, because a vector bundle of rank $n$ is a quotient of a rank $n$ free object after a flat cover, and flat, because vector bundles are flat. Properness, separatedness and finite presentation depend only on underlying
classical truncations and are used in that sense.

\subsubsection{Almost perfect complexes and tannakian stacks}

We will need a variant of perfect complexes, namely \emph{almost-perfect} complexes. First, recall that an object $C$ of a stable category $\mathcal{C}$ is is said to be \emph{almost compact} if it is compact as an object of the $n$-truncation $\tau^{\leqslant n}\mathcal{C}$ for all $n\in \mathbb{N}$ (\cite[Definition 7.2.4.8]{HA}).
\begin{definition}[\cite{HA}, Definition 7.2.4.10]
    A module $M$ over a derived ring $R\in\CAlg$ is \emph{almost perfect} if there exists an integer $k$ such that $M\in(\Mod_{R})_{\geqslant k}$ and is almost compact as an object of $(\Mod_{R})_{\geqslant k}$.
\end{definition}

Finally, we will say that an object $\mathcal{F}\in\QCoh(X)$ is \emph{almost perfect} (or \emph{pseudo-coherent}) if its pullback to every affine is almost perfect.

A related definition that we will require is that of tannakian stacks. Those are stacks that allow one to study maps into them in terms of certain functors out of a suitable category of sheaves on them.
\begin{definition}[\cite{BHATT-HL2017}, Definition 3.1]\label{def:tannakain}
    A prestack $X$ is \emph{tannakian} if the natural map of spaces
    \[
    \mathrm{Map}(S,X)\to\mathrm{Fun}_\otimes^L(\QCoh(X)^\otimes,\QCoh(S)^\otimes)
    \]
    sending $f$ to pullback $f^\ast$ along $f$ is fully faithful, with essential image given by those symmetric monoidal functors preserving almost-perfect and connective objects.
\end{definition}
If $T$ is noetherian, \cite{BHATT-HL2017} found a simpler characterization of tannakian stacks, namely their Lemma 3.13 says that $T$ is tannakian if for any prestack $Y$, $\mathrm{Map}(Y,T)$ is equivalent to the space of symmetric monoidal functors from $\APerf(T)^\otimes$ to $\APerf(Y)^\otimes$ that preserve connective objects and finite colimits. This with their identification in Definition 3.1 of $\operatorname{Map}(Y,T)$ with the full subgroupoid of $\Fun^L_\otimes(\QCoh(T),\QCoh(Y))$ of functors preserving connective and almost perfect
complexes, give the following proposition
\begin{proposition}[\cite{BHATT-HL2017}, Lemma 3.13, Definition 3.1]\label{prop:noetheriantannakian}
    Let $T$ be a tannakian noetherian stack and let $S$ be an arbitrary prestack. Then the restriction along $\Aperf(T)^{cn} \subseteq \QCoh(T)$ induces an equivalence
    $$
    \operatorname{Map}(S,T) \to \Fun^c_{\otimes}(\Aperf(T)^{cn}, \Aperf(S)^{cn}),
    $$
    where $\Fun^c_{\otimes}$ denoted the space of symmetric monoidal functors that preserve finite colimits.
\end{proposition}


\subsubsection{Derived h-topology}
In this paper, we will need to consider the \emph{derived h-topology} in the sense of \cite{CHOUGH25}.
\begin{definition}[\cite{CHOUGH25}, 2.1 and Definition 2.2]
Let $f \colon X \to Y$ be a morphism of quasi-compact and quasi-separated schemes. $f$ is said to be a \emph{v-cover} if, for every valuation ring $V$ and
every morphism of schemes $\Spec V \to Y$ , there exist an extension of valuation rings $V \to W$
(that is, an injective local homomorphism) and a morphism of schemes $\Spec W \to X$, which
fit into a commutative diagram
\[
\begin{xymatrix}{
   \Spec W \ar[d]\ar[r]& X\ar[d]^f \\
   \Spec V\ar[r] & Y.}
\end{xymatrix}
\]
A map of derived affine $k$-schemes $f\colon \Spec B\to\Spec A$ is a \emph{v-cover} if the induced map  \[t_0f\colon t_0\Spec B\simeq\Spec H^0(B)\to t_0\Spec A\simeq\Spec H^0(A)\] 
is a v-cover. 
Finally, we say a map $f\colon \Spec B\to\Spec A$ is a \emph{derived h-cover} if it is a v-cover and such that $t_0 f$ is of finite presentation.
\end{definition}
Derived h-covers endow connective $\mathbb{E}_{\infty}$ $k$-algebras with the structure of a site, and thus one has an associated notion of derived h-sheaf and a derived h-sheafification functor. These notions will play a role in this paper.
In particular, we will consider derived stacks $\cF$ (that is, hypercomplete étale sheaves) that are also h-sheaves (that are not hypercomplete). Explicitly, this means that  $\cF$ preserves finite products and $F(A)\xrightarrow{\sim}\Tot F(B^{\otimes_A(\bullet+1)})$ for every h-cover $A\to B$.
We report a few important results about the h-topology that will be relevant to our discussion.
\begin{lemma}\label{lem:covers}
The following hold:
\begin{enumerate}
\item[(a)] h-covers are stable under composition and base change \cite[Lemma 2.5]{CHOUGH25}. Faithfully flat finitely presented maps, in particular étale covers, are h-covers \cite[Remark 2.5]{Ryd10} (see \cite[\S A.1]{ArinkinMundinger}).
\item[(b)] If $A\to B$ is an h-cover, then $\Spec H^0B\to\Spec H^0A$ is surjective.
\item[(c)] Let $R\in\CAlgcn_k$ and let $H^0R\to B_0$ be an h-cover of classical rings. Then there is an h-cover $R\to R'$ with $H^0R'\simeq B_0$ under $H^0R$.
\end{enumerate}
\end{lemma}
\begin{proof}
(b) A point of $\Spec H^0A$ is a map to a field, which is a valuation ring. (c) Since $B_0$ is finitely presented, $B_0= H^0R[x_1,\dots,x_m]/(f_1,\dots,f_r)$. Lift the $f_i$ to points of $R[x]:=R\otimes_kk[x_1,\dots,x_m]$ and put $R'=R[x]\otimes_{k[y_1,\dots,y_r]}k$, where $y_i\mapsto f_i$ and $y_i\mapsto 0$. Then $H^0R'= H^0R[x]/(f)=B_0$.
\end{proof}
This theorem will be relevant in characterizing the class of stacks that we call \emph{strongly cohesive} (Definition \ref{def:stronglycohesive}) and comparing it with the notion of noetherian tannakian stacks of \cite{BHATT-HL2017}.
\begin{theorem}[Theorem 1.11 of \cite{CHOUGH25}]\label{thm:chough}
Let $A\to B$ be a v-cover of connective $\mathbb{E}_\infty$-rings such that $H^0A\to H^0B$ is of finite presentation. Then for every $A\to A'$, with $B'^\bullet$ the \v{C}ech nerve of $A'\to A'\otimes_AB$, the functor $\APerf(A')\to\lim\APerf(B'^\bullet)$ is an equivalence.
\end{theorem}
A relevant consequence of \cite[Theorem 1.11]{CHOUGH25} as reported above is the following:
\begin{proposition}\label{prop:sheaves}
The following hold:
\begin{enumerate}
\item $\Spec R$ is an h-sheaf for every $R\in\CAlgcn_k$. In other words, the derived h-topology is subcanonical, contrary to the non-derived one.
\item $B\bG_m$ is an h-sheaf.
\item If $F$ is an h-sheaf (respectively a stack, i.e. an étale hypersheaf), so is $F^{\Spec A}$ for every $A\in\CAlgcn_k$.
\end{enumerate}
\end{proposition}
\begin{proof}
(1) Let $A\to B$ be an h-cover. By fully faithfulness in Theorem \ref{thm:chough} applied to the unit, the module map underlying the canonical map of $\mathbb{E}_\infty$-algebras $A\to\lim B^\bullet$ is
\[
A\simeq\End_A(A)\xrightarrow{\sim}\lim\End_{B^n}(B^n)\simeq\lim B^n,
\]
an equivalence. The forgetful functor $\mathrm{CAlg}_A\to\Mod_A$ preserves limits and is conservative, so $A\simeq\lim B^\bullet$ in $\CAlg_k$ ($A$ is connective). Now apply $\mathrm{Map}(R,-)$.

(2) $\Perf$ is the full subcategory of dualizable objects of $\APerf$. So Theorem \ref{thm:chough} gives h-descent for $\Perf$ as symmetric monoidal $\infty$-categories. Invertibility is detected componentwise in the limit, and the fiber condition descends by Lemma \ref{lem:covers}(b). Taking maximal subgroupoids commutes with limits.

(3) $T\otimes_k-$ carries h-covers \cite[Lemma 2.5]{CHOUGH25} (respectively étale hypercovers) to h-covers (respectively étale hypercovers), and \v{C}ech nerves to \v{C}ech nerves.
\end{proof}
The very important fact that the derived h-topology is subcanonical plays a major role in the later sections of this paper.
The last important player for our purposes is the following theorem of Ribeiro--Rosengarten:
\begin{theorem}[Theorem C \cite{RibeiroRosengarten}]\label{thm:RibeiroRosengartenC}
Let $T$ be a quasi-compact and quasi-separated scheme over $\mathbb{Q}$. Then the natural
maps
\[\underline{\mathrm{Ext}}^1(\bG_a,\bG_m)(T) \to\underline{\mathrm{Ext}}^1(\bG_a,\bG_m)(T_{red})\leftarrow\mathrm{Ext}^1_{
T_{red}}(\bG_a,\bG_m) \to \mathrm{H}^1
_m(\bG_a,T_{red},\bG_m)\]
are all isomorphisms. These groups vanish if $T_{red}$ is seminormal. Conversely, if $T_{red}$ is affine and
not seminormal,they are nonzero.
\end{theorem}
In their Theorem, $\underline{\mathrm{Ext}}^1$ denotes the extension the extension sheaf while $\mathrm{Ext}^1$ denotes the extension group, all considered over a base qcqs scheme $T$. For more details, see \cite[Definition 2.2]{RibeiroRosengarten}.
\subsubsection{Affinization}
For coconnective $\mathbb{E}_\infty$ $k$-algebras, one can take the co-spectrum \cite{ToenChampsAffines}. For simplicity of notation, we denote it by $\Spec$ as we do with the spectrum of connective $k$-algebras. 
For a derived prestack $X$, its \emph{affinization} is $\Aff{X} := \Spec \Gamma(X;\mathcal{O}_X)$. 
Here we interpret the $\Spec$ functor as in \cite[Section 3.2]{BenZviNadler2012}, for algebras that are not necessarily coconnective or connective. In many situations of interest, the global sections of the structure sheaf will be a coconnective $\mathbb{E}_\infty$ $k$-algebra, equivalently a cosimplicial ring (or, equivalently, a cohomologically positively graded cdga), thus the affinization will be a \emph{coaffine} stack \cite{DAGVIII} (also referred to as affine in \cite{ToenChampsAffines}).
In this paper we will consider stacks that are coaffine relative to some base stack $S$. This notion is analogous to being affine over a base in classical algebraic geometry.

\subsubsection{Shifted tangent bundle and loop space}\label{sssec:shiftedTanLoopSpace}
For a derived stack $X$, the \emph{cotangent complex} $\mathbb{L}_X\in\QCoh(X)$ corepresents the functor of derivations. The \emph{shifted tangent bundle} of $X$ is the relative spectrum
$$
T_X[-1] := \Spec_{\mathcal{O}_X} \Sym\, \mathbb{L}_X[1].
$$
Equivalently, $T_X[-1]\simeq X\times_{T_X}X$ (the self‑intersection of the zero section). Similarly, over a field of characteristic zero, by \cite[Proposition 5.11]{NaefSafronov2025},  the classifying stack of the formal additive group $B\widehat{\bG}_a$ can be described as the pushout of the following diagram
$$
\xymatrix{
\Spec k[\varepsilon]/\varepsilon^2 \ar[r]\ar[d] & \Spec k \ar[d] \\
\Spec k \ar[r] & B\widehat{\mathbb{G}}_a
}
$$
In particular, for any stack $X$ there is an equivalence
$$
T_X[-1] \simeq \Map{B \widehat{\bG}_{a}}{X}
$$
The Betti stack of the circle is denoted $S^1$ is the stackification of the constant stack given by the homotopy type $S^1 \in \cS$ of the circle. The Betti stack of the circle $S^1$ is equivalently the classifying space $B\bZ$. The \emph{derived loop space} of $X$ is the mapping stack
$$
\cL X := \Map{S^1}{X}.
$$
Another presentation of $S^1$ is as the following pushout
$$
\xymatrix{
\Spec k \sqcup \Spec k \ar[r]\ar[d] & \Spec k \ar[d] \\
\Spec k \ar[r] & S^1 .
}
$$
Using this description one obtains that the loop space of a stack $X$ is the self‑intersection of the diagonal,
$$
\cL X \simeq X \times_{X \times X} X.
$$
From the loop space, one defines the \emph{Hochschild homology} of the stack $X$
\[
    \mHH(X)\coloneqq\cO(\cL X)
\]
Its analogue for the shifted tangent bundle is referred to as \emph{Hodge cohomology} or \emph{de Rham complex}\footnote{There is some grading shift in this version of the de Rham complex, thus it is more appropriate to call it Hodge cohomology.} 
\[
DR(X)\coloneqq\cO(T_X[-1])
\]
\subsubsection{Quasi-constant maps}
The notion of quasi-constant maps developed in \cite{SibillaTomasini2023} will play a major role in this paper. We give a short review in this subsection.

Let $k$ be an algebraically closed field of characteristic 0, and consider derived stacks over $k$.
Let $\Map{X}{Y}$ be the mapping stack between $X$ and $Y$, i.e. the internal mapping object in the category of derived stacks. 
Given a map
\[
\alpha:X\to \Spec k/A \to Y
\]
from $X$ to $Y$ factoring through the classifying stack of some product $A=\prod_{i=0}^r\mu_{n_i}$ of some roots of unity, call
\[
\underline{\mathrm{Map}^{(\alpha)}}(X,Y)
\]
the connected component of $\Map{X}{Y}$ of the map $\alpha$ \cite[Definition 2.6]{SibillaTomasini2023}.
\begin{definition}\label{def:mapo}
    The stack of quasi-constant maps from $X$ to $Y$ is the union over the maps $\alpha$
    \[
    \Mapo{X}{Y}\coloneqq\bigcup_{\alpha}\underline{\mathrm{Map}^{(\alpha)}}(X,Y)
    \]
\end{definition}
\begin{example}
    If $X$ and $Y$ are schemes (and $Y$ is connected), $\Mapo{X}{Y}$ reduces to the connected component of the constant maps. This is not uncommon behavior: if $E$ is an elliptic curve, and $X$ is a variety acted on by a torus $T$ so that all stabilizers are connected, $\Mapo{E}{X/T}$ is connected \cite[Proposition 2.24]{SibillaTomasini2023}.
\end{example}
\subsubsection{Tate construction}
The Tate construction is an algebraic construction that allows to define extra invariants starting from Hodge and Hochschild homology. We give a short account, specific to fields $k$ of characteristic zero. First it requires that the starting invariant admits the structure of a \emph{mixed complex}, i.e. a $k$-module $M$ with a circle action, i.e.
\[
    M\in\QCoh(BS^1)\simeq\QCoh(B^2\widehat{\bG}_a)\simeq\QCoh(B^2\bG_a)
\]
which means $M$ is in any of the three equivalent categories above (see \cite[Proof of Lemma 6.2.4 (i)]{preygel2011thomsebastianidualitymatrix}). Moreover, by \cite[Lemma 3.10]{BenZviNadler2012}
\[
\QCoh(BS^1)\simeq\mathrm{coMod}_{\cO(S^1)}(\Mod_k)
\]
so a mixed complex is equivalently a comodule over the coalgebra of singular cochains on $S^1$.
Given a $k$-module $M$ with a $S^1$-action, or equivalently the action of $B\widehat{\bG}_a$ or $B\bG_a$, one forms the Tate construction as
\[
    M^{Tate}=M^{tS^1}\coloneqq M^{S^1}\otimes_{k[\beta]}k[\beta,\beta^{-1}]
\]
where $\beta$ is a variable in cohomological degree $-2$ and $k[\beta]=k^{S^1}$. The Tate construction is thus a procedure that $\bZ/2\bZ$-periodifies the $S^1$-invariants of a $k$-module with an $S^1$-action. 

When applied to Hochschild homology of a stack $X$, the Tate construction gives rise to \emph{periodic cyclic homology}:
\[
    \mHP(X)\coloneqq\mHH(X)^{tS^1}
\]
Periodic cyclic homology of quotient stacks of complex smooth quasi-projective varieties by actions of reductive groups has been computed by \cite[Theorem 2.17]{HalpernLeistnerPomerleano} and by \cite[Theorem 5.5]{Tomasini2023} under slightly different sets of hypotheses. We report the statement as it appears in \cite[Theorem 5.5]{Tomasini2023}:
\begin{theorem}[Theorem 5.5 of \cite{Tomasini2023}]\label{thm:HPKtheory}
Let $X$ be a smooth quasi-projective variety over $\bC$ acted on by a reductive algebraic group $G$. There is an equivalence of $\bZ_2$-periodic coherent sheaves on $G//G=\Spec \cO(G)^G$
$$H^\ast\cHP([X/G])\simeq\cK_{G^{c}}(X^{\an})$$
where $H^\ast$ denotes cohomology sheaves, and $\cHP$ denotes periodic cyclic homology viewed as a sheaf. This equivalence is natural in $X$ with respect to $G$-equivariant maps.
\end{theorem}
The statement appearing in \cite[Theorem 2.17]{HalpernLeistnerPomerleano} allows all algebraic groups $G$ rather than just reductive ones, but requires extra structure on $X$, i.e. the existence of a \emph{semi-complete KN stratification}.

What these theorems suggest is that , after passing to the Tate construction, the completely algebraic invariant $\mHH(X)$ becomes a topological invariant of the topological space of complex points of the quasi-projective complex variety. 

A similar phenomenon happens for Hodge cohomology: passing to the Tate construction recovers equivariant (singular) cohomology of the analytification.
This follows by the work of \cite{PTVV} and \cite{CPTVV} in great generality, but can be found as \cite[Theorem 5.16]{Tomasini2023}:
\begin{theorem}[Theorem 5.16 \cite{Tomasini2023}]\label{thm:HPcohomology}
Let $X$ be a smooth quasi-projective variety over $\bC$ acted on by a reductive algebraic group $G$. There is an equivalence of $\bZ_2$-periodic coherent sheaves on $\mathfrak{g}//G=\Spec \cO(\mathfrak{g})^G$
$$ H^\ast DR([X/G])^{Tate}\simeq\cH_{G^{c}}(X^{\an})$$
which is natural in $X$ with respect to $G$-equivariant maps.
\end{theorem}

\subsubsection{Shifted Cartier duality}
We conclude the preliminaries section with a brief reminder on shifted Cartier duality. Let $G$ be a commutative group stack, i.e. a commutative group object in derived stacks. Let $B\bG_m$ be the classifying stack of principal $\bG_m$-bundles. 
\begin{definition}[\cite{pantevMScartier}, Definition A.2]
   The shifted Cartier dual of $G$ is the mapping stack internally to commutative group stacks 
\[
G^\cd\coloneqq\mathrm{Map}_\bZ(G,B\bG_m)
\]
i.e. the stack of maps \emph{of groups} from $G$ to $B\bG_m$.
We may sometimes refer to one such map as a \emph{multiplicative} line bundle and should be viewed as a categorification of the characters of $G$.
\end{definition}
In section \ref{subsubsection:relativeCD} we will apply these ideas in relative context.
A very important technical result we will need is the following
\begin{proposition}\label{prop:shifteddalHSheaf}
    Let $\bG_a$ denote the additive group over $k$. $\Ga^\cd$ is an h-sheaf and a stack. Moreover, $\bG_a^\vee$ is nilcomplete and infinitesimally cohesive.
\end{proposition}
\begin{proof}
    By Proposition \ref{prop:sheaves}, items (2) and (3), and the fact that $B\bG_m$ is a stack, the group prestack $A\mapsto B\bG_m^{\Spec A}$ satisfies both h-descent and étale hyperdescent conditions. These are limit conditions, and $\mathrm{Map}_{\mathrm{grp}}(\bG_a,-)$ preserves limits. For the second part, notice that $B\bG_m^{\Spec A}$ is nilcomplete and infinitesimally cohesive, and again $\mathrm{Map}_{\mathrm{grp}}(\bG_a,-)$ preserves limits.
\end{proof}



\section{Hochschild homology from singular cubics}\label{section:HHnodal-cusp}

In this section we analyze the structure of the stack of quasi-constant maps out of the projective line and the two degenerate elliptic curves: the nodal and cuspidal curves over a field $k$ of characteristic zero. A fundamental step for this analysis is the presentation of those curves as certain quotients of the projective line $\bP^1_k$: the nodal curve is obtained by identifying two distinct points on $\bP^1$, and the cuspidal cubic is obtained by contracting a first-order neighborhood (a doble point) of a point in $\bP^1$ to a single point.

\subsection{Quasi-constant maps from the projective line}
We now focus on quasi-constant maps from the projective line $\bP^1$. The results in this subsection will be fundamental for the cuspidal and nodal cases.

\begin{proposition}\label{proposition:quasiconstantP1}
Let $Y$ be a normal variety and $X$ be a smooth variety with an action of a torus $T$. Then
$$\Mapo{\bP^1}{Y} \simeq Y$$
$$\Mapo{\bP^1}{X/T} \simeq X/T$$
\end{proposition}
\begin{proof}
Let us first show $\Mapo{\bP^1}{Y}\simeq Y$ for normal varieties $Y$. By the codescent property proved in \cite[Corollary 3.10, item 1]{SibillaTomasini2023} (which adapts to $\bP^1$), we can assume $Y$ to be an affine scheme. Then $\Mapo{\bP^1}{Y}$ is the connected component containing the constant maps in 
$$\Map{\bP^1}{Y}\simeq\Map{\Aff{\bP^1}}{Y}\simeq Y$$
as $\Aff{\bP^1}\simeq pt$. In particular, we also have $\Mapo{\bP^1}{Y}\simeq Y$.
\\
We can now consider the case of quotients $X/T$ of smooth varieties by actions of tori. Consider the following pullback diagram:
$$
\xymatrix{
X \ar[r]\ar[d] & pt \ar[d] \\
X/T \ar[r] & BT 
}
$$
By \cite[Lemma 3.1]{SibillaTomasini2023} $\Mapo{\bP^1}{-}$ preserves this limit, so applying the functor $\Mapo{\bP^1}{-}$ to it, we obtain the pullback diagram
$$
\xymatrix{
\Mapo{\bP^1}{X} \ar[r]\ar[d] & \Mapo{\bP^1}{pt}\ar[d] \\
\Mapo{\bP^1}{X/T} \ar[r] & \Mapo{\bP^1}{BT}
}
$$
By the first part of the proposition $\Mapo{\bP^1}{pt} \simeq pt$ and $\Mapo{\bP^1}{X} \simeq X$. Additionally, observe that $\Mapo{\bP^1}{BT}\simeq BT$ by the classification of line bundles on $\bP^1$, as the only degree zero line bundle on $\bP^1$ is the trivial one. Notice the inclusion of the constant maps in the quasi-constants map makes the following diagram commute.
$$
\xymatrix{
X \ar[d] \ar[r] & \Mapo{\bP^1}{X} \ar[r]\ar[d] & \Mapo{\bP^1}{pt} \simeq pt\ar[d] \\
X/T \ar[r] & \Mapo{\bP^1}{X/T} \ar[r] & \Mapo{\bP^1}{BT} \simeq BT
}
$$
Since the outer square and the right square are pullbacks, the left square is a pullback. Notice that the map $pt \simeq \Mapo{\bP^1}{pt} \to \Mapo{\bP^1}{BT} \simeq BT$ is an effective epimorphism and applying \cite[Lemma 6.2.3.15]{HTT} to right pullback square, we conclude that $\Mapo{\bP^1}{X} \to \Mapo{\bP^1}{X/T}$ is an effective epimorphism. Finally, since the map $X \to \Mapo{\bP^1}{X}$ is an isomorphism applying \cite[Lemma 6.2.3.16]{HTT} $X/T \to \Mapo{\bP^1}{X/T}$ is an isomorphism.
\end{proof}


\subsection{Strongly cohesive stacks and Milnor squares}

Before moving forward with the description of the stacks of quasiconstant map from cuspidal or nodal curves, we need to develop the theory of strongly cohesive stacks that will be the stacks that we will consideer as targets of the mapping stacks. This collection of stacks include affine schemes, tannakian stacks, and quotients of quiasipojective varieties by reductive groups which will be our preferred targets.

\begin{definition}\label{def:milnorSquare}
    A commutative square of connective commutative $k$-algebras
    $$
    \xymatrix{
    A \ar[r] \ar[d] & B \ar[d] \\
    C \ar[r] & D
    }
    $$
    is a \textit{Milnor square} if it is a pullback in $\CAlg_k$ and $H^0 (B) \to H^0 (D)$ is surjective. Equivalently, if $H^0(B)\to H^0(D)$ is surjective and $A\simeq\fib(B\oplus C\to D)$ in $\Mod_k$. Equivalently, setting $Z=\Spec D$, $X=\Spec A$, $P=\Spec B$ and $Q=\Spec C$ a commutative square in $\dAff$
    $$
    \xymatrix{
    Z \ar[r] \ar[d] & P \ar[d] \\
    Q \ar[r] & X
    }
    $$
    is a Milnor square of affines if it is a pushout in $\dAffk$ and $Z\to P$ is a closed immersion.
\end{definition}

Notice that a pushout in $\dAff_k$ is a limit in $\CAlgcn_k$, the inclusion $\CAlgcn_k\subset\CAlg_k$ has right adjoint $\tau^{\leq0}$ and $\CAlg_k\to\Mod_k$ preserves limits, so the pushout is $\tau^{\leq0}\fib(B\oplus C\to D)$. If $H^0(B)\to H^0(D)$ is surjective, the fiber sequence gives $H^1(\fib(B\oplus C\to D))=0$ and $H^j(\fib(B\oplus C\to D))=0$ for $j\geq2$, so $\fib(B\oplus C\to D)$ is connective and the three formulations agree; conversely a closed immersion $i$ is exactly a surjection
$H^0(B)\to H^0(D)$.\\
From this definition it is straightforward to define a category of stacks where a Milnor square of affines is a pushout.

\begin{definition}\label{def:stronglycohesive}
    A stack $Y\in \dStk$ is \emph{strongly cohesive} if for every Milnor square of affines as in Definition \ref{def:milnorSquare}, the induced square of spaces
    $$
    \xymatrix{
    Y(X) \ar[r] \ar[d] & Y(P) \ar[d] \\
    Y(Q) \ar[r] & Y(Z)
    }
    $$
    is Cartesian. We denote by $\mathscr{SC}$ the full subcategory of $\dStk$ whose objects are strongly cohesive stacks.
\end{definition}

\begin{remark}\label{rem:vs-cohesive}
The condition is a strengthening of cohesiveness in the sense of \cite[\S17.3]{SAG}, where both maps of the pullback square of algebras are required to be surjective on $H^0$, instead of only one. An example of a stack that is cohesive but not strongly cohesive is $S^1$. 
\end{remark}

\begin{proposition}\label{prop:closure}
We have that
\begin{enumerate}
    \item[(1)] Every derived affine scheme is strongly cohesive, and $\mathscr{SC}$ is closed under all limits formed in $\dSt_k$.
\end{enumerate}

\begin{enumerate}
    \item[(2)] Let $S$ be a strongly cohesive stack. Let  $Y\to S$ be a $(-1)$-representable morphism, then $Y$ is strongly cohesive. In particular a closed immersion into a strongly cohesive stack is strongly cohesive.
\end{enumerate}

\begin{enumerate}
    \item[(3)] Let $S$ be a strongly cohesive stack and $\cE$  a vector bundle on $S$, then $\Tot(\cE)$ and $\bP(\cE)$ are strongly cohesive.
\end{enumerate}

\end{proposition}

\begin{proof}
(1) For $Y=\Spec A $ one has $Y (R)=\operatorname{Map}_{\CAlg_k}(A,R)$, and $\operatorname{Map}_{\CAlg_k}(A,-)$ preserves the limit of Definition \ref{def:milnorSquare}. If $Y \simeq \lim_\alpha Y_\alpha$ then $Y(R) \simeq \lim_\alpha Y_\alpha(R)$ for all $R$, and limits of Cartesian squares are Cartesian.

(2) Write $Y=\Spec_S\cA$, so that $Y(R)$ is the total space over $S(R)$ of $f\to \operatorname{Map}_{\CAlg_R}(f^*\cA,R)$. The base component patches because $S$ is strongly cohesive. Fixing $f_A$ and writing $f_B,f_C$ for its base changes, the fiber component patches because $A\simeq B\times_DC$ in $\CAlg_A$, because
$\operatorname{Map}_{\CAlg_A}(f_A^*\cA,-)$ preserves limits, and because $\operatorname{Map}_{\CAlg_A}(f_A^*\cA,B) \simeq \operatorname{Map}_{\CAlg_B}(f_B^*\cA,B)$, and so the total spaces agree.

(3) The total space of a vector bundle is defined as the relative spectrum $\Tot(\cE)=\Spec_S\Sym(\cE^\vee)$, so last point implies $\Tot(\cE)$ is strongly cohesive. For $\bP(\cE)$ the base component patches as in (2), so fix $f_A\colon\Spec A\to S$ and put $E:=f_A^*\cE$. We must patch pairs $(\cL,u)$. Given compatible $(\cL_B,u_B)$ and $(\cL_C,u_C)$, the Milnor patching for vector bundles from \cite[\S16.2]{SAG}, produces a line bundle $\cL$ over $A$ and a vector bundle $K$ of rank $\rk(E)-1$ from $\fib(u_B)$ and $\fib(u_C)$. By Theorem \ref{th:chough} (stated below) and Lemma \ref{lem:aperf-Cartesian-connective} produce the morphism $u\colon E\to\cL$ and the identification $\fib(u)\simeq K$. The fiber sequence $K\to E\to\cL$ with all three terms connective then forces $H^0(E)\to H^0(\cL)$ to be surjective, since $H^1(K)=0$. Conversely the components of such a pair are such pairs. So the two spaces agree.
\end{proof}

In Proposition \ref{prop:closure} we found a large collection of stacks that are strongly cohesive, but for our purposes we need a larger class, tannakian stacks. To prove that tannakian stacks are strongly cohesive our main tools will be Proposition \ref{prop:noetheriantannakian} that characterizes the mapping spaces into noetherian tannakian stacks as the space of functors of almost perfect complexes that preserve the monoidal structure, finite colimits, and connective almost perfect complexes. So first we need to understand the categories of almost perfect complexes for Milnor squares, and our starting point is the following Theorem of \cite{CHOUGH25}:

\begin{theorem}[\cite{CHOUGH25}, Theorem 1.3]\label{th:chough}
    For a Milnor square as in definition \ref{def:milnorSquare} the diagram of categories
    $$
    \xymatrix{
    \Aperf(A) \ar[r] \ar[d] & \Aperf(B) \ar[d] \\
    \Aperf(C) \ar[r] & \Aperf(D)
    }
    $$
    determined by extension of scalars is a Cartesian diagram of categories.
\end{theorem}

In order to use Proposition \ref{prop:noetheriantannakian} we need to upgrade Theorem \ref{th:chough} to a Cartesian diagram of symmetric monoidal categories and functor preserving the monoidal structure, finite colimits and connective almost perfect complexes. For a Milnor square as in definition \ref{def:milnorSquare} we set $M_B:=M\otimes_AB$, $M_C:=M\otimes_AC$, $M_D:=M\otimes_AD$ and we denote the functor
\begin{equation}
    \tilde{\phi} : \Mod_A \to \Mod_B \times_{\Mod_D} \Mod_C,
\end{equation}
that associates a module $M\in \Mod_A$ to $M_B\in \Mod_B$, $\Mod_C$ with their canonical isomorphism in $\Mod_D$ after base change to $D$. We  call $\phi$ its restriction $\phi : \Aperf(A) \to \Aperf(B) \times_{\Aperf(D)} \Aperf(C)$, and by \ref{th:chough} $\phi$ is an equivalence. We consider its right adjoint functor
\begin{equation}
    \tilde{\psi} : \Mod_B \times_{\Mod_D} \Mod_C\ \to \Mod_A,
\end{equation}
that associates to modules $F\in \Mod_B$, $G\in \Mod_C$, $H\in \Mod_D$ with the appropriate coherent conditions, the $\Mod_A$ given by $\fib(F\oplus G \to H)$.

\begin{lemma}\label{lem:unit}
    For a Milnor square as in definition \ref{def:milnorSquare}, and for every $M\in \Mod_A$, the canonical map
    $$
    M\to\fib(M_B\oplus M_C\to M_D)
    $$
    is an equivalence. Moreover, $\phi$ is fully faithful.
\end{lemma}

\begin{proof}
Put $\Theta(M):=\fib(M_B\oplus M_C\to M_D)$, the fiber in $\Mod_A$. Both $\id$ and $\Theta$ preserve small colimits and are exact, since base change preserves colimits and finite limits commute with colimits in a stable category. The transformation $\id\to\Theta$ is an equivalence on $M=A$, and the full subcategory where it is an equivalence is closed under small colimits and desuspension. Additionally, $\Mod_A$ is generated under small colimits by the shifts of $A$, therefore the equivalence remains for any $M$. Finally, notice that $\Theta=\tilde{\psi} \tilde{\phi}$, so a unit equivalence makes $\tilde{\phi}$ fully faithful.
\end{proof}

Notice that base change along a map of connective rings is right $t$-exact. Furthermore, inside $\APerf(B)\times_{\APerf(D)}\APerf(C)$ the full subcategory of objects with both components connective is $\APerf(B)^{\mathrm{cn}} \times_{ \APerf(D)^{\mathrm{cn}} } \APerf(C)^{\mathrm{cn}} $, so the functor $\phi$ restricts to a functor
$$
\phi^{cn} : \Aperf(A)^{cn} \to \Aperf(B)^{cn} \times_{\Aperf(D)^{cn}} \Aperf(C)^{cn}.
$$
Moreover, if $F$ and $G$ are connective, so are $F\otimes_B D$ and $G\otimes_C D$. Mapping spaces on both sides are the same pullbacks, so $\psi$ restricts to connective almost perfect onjectes, and therefore the proof of Lemma \ref{lem:unit} applies such that $\phi^{cn}$ is also fully faithful.

\begin{lemma}\label{lem:aperf-Cartesian-connective}
    For a Milnor square as in \ref{def:milnorSquare}, the square
    $$
    \xymatrix{
    \Aperf(A)^{cn} \ar[r] \ar[d] & \Aperf(B)^{cn} \ar[d] \\
    \Aperf(C)^{cn} \ar[r] & \Aperf(D)^{cn}
    }
    $$
    is a Cartesian square of categories.
\end{lemma}

\begin{proof}
It suffices that the equivalence $\phi$ of Theorem \ref{th:chough} restrict to an equivalence onto it. As we discussed before $\phi^{cn}$ is fully faithful, so it only remains to show essential surjectivity. Let $F\in \Aperf(B)^{cn}$, $G\in \Aperf(C)^{cn}$, and  $\alpha:F_D \to G_D$ an equivalence in $\Aperf(D)$. Let $M\in\APerf(A)$ have $M_B\simeq F$, $M_C\simeq G$, such $M$ always exist by Theorem \ref{th:chough}. Lemma \ref{lem:unit} gives
\[
\cdots\to H^{m-1}(M_D)\to H^m(M)\to H^m(M_B)\oplus H^m(M_C)\to H^m(M_D)\to\cdots .
\]
For $m\geq2$ all three outer terms vanish, since $M_B$, $M_C$ and $M_D\simeq M_B\otimes_B D$ are connective and so $H^m(M)=0$. For $m=1$ one gets $H^1(M)\simeq \mathrm{coker} \bigl(H^0(M_B) \oplus H^0(M_C)\to H^0(M_D)\bigr)$, and $H^0(M_D)\simeq H^0(M_B)\otimes_{H^0(B)}H^0(D)$ is a quotient of $H^0(M_B)$ because $M_B$ is connective and $H^0(D)$ is a quotient of $H^0(B)$, thus $H^1(M) = 0$ and $M$ is connective.
\end{proof}

\begin{lemma}\label{lem:monoidalUpgrade}
    The square of Lemma \ref{lem:aperf-Cartesian-connective} is a Cartesian square of symmetric monoidal categories with finite colimits. Therefore, for every small symmetric monoidal category $\cC$ with finite colimits, the square
    $$
    \xymatrix{
    \Fun^c_{\otimes}(\cC, \Aperf(A)^{cn}) \ar[r] \ar[d] & \Fun^c_{\otimes}(\cC, \Aperf(B)^{cn}) \ar[d] \\
    \Fun^c_{\otimes}(\cC, \Aperf(C)^{cn}) \ar[r] & \Fun^c_{\otimes}(\cC, \Aperf(D)^{cn})
    }
    $$
    is a Cartesian square of spaces, where $\Fun^c_{\otimes}$ denotes the space of symmetric monoidal functors that preserve finite colimits.
\end{lemma}
\begin{proof}
    Notice that the categories of the commutative square in Lemma \ref{lem:aperf-Cartesian-connective} are small symmetric monoidal with finite colimits, and notice that all functors in the square are symmetric monoidal and right exact. The forgetful functor $\CAlg(\operatorname{Cat})\to \operatorname{Cat}$ preserves limits and is conservative \cite{HA}[Cor. 3.2.2.5]. Similarly for the forgetful functor from categories with finite colimits. So the pullback of Lemma \ref{lem:aperf-Cartesian-connective} carries a unique such structure for which the projections are symmetric monoidal and right exact, and the comparison from $\APerf(A)^{\mathrm{cn}}$ is an equivalence for it. In order to prove that the commutative square is Cartesian, write $\cG_0$ for the pullback, and notice that mapping spaces preserve limits, so $\Fun(\cC,\cG_0)$ is the corresponding pullback, and the monoidal structure and finite colimits of $\cG_0$ are computed componentwise, so the corresponding subspaces coincide.
\end{proof}

\begin{proposition}\label{th:noetherianTanIsSC}
    Every noetherian tannakian stack is strongly cohesive.
\end{proposition}
\begin{proof}
    Let $T$ be a noetherian tannakian stack and fix a Milnor square of affines as in Definition \ref{def:milnorSquare}. Since $T$ is noetherian by Proposition \ref{prop:noetheriantannakian} it is enough to check that the commutative square of spaces that results from of evaluating $T$ at the Milnor is Cartesian
    $$
    \xymatrix{
    \Fun_{\otimes}(\Aperf(T)^{cn}, \Aperf(A)^{cn}) \ar[r] \ar[d] & \Fun_{\otimes}(\Aperf(T)^{cn}, \Aperf(B)^{cn}) \ar[d] \\
    \Fun_{\otimes}(\Aperf(T)^{cn}, \Aperf(C)^{cn}) \ar[r] & \Fun_{\otimes}(\Aperf(T)^{cn}, \Aperf(D)^{cn})
    }
    $$
    As $T$ is noetherian, $\APerf(T)^{\mathrm{cn}}$ is small symmetric monoidal with finite colimits, so Lemma \ref{lem:monoidalUpgrade} applies with $\cC = \APerf( T )^{\mathrm{cn}}$.
\end{proof}

We now have a large class of stacks that are strongly cohesive; affines, total spaces of vector bundles, their projectivization, more generally noetherian tannakian stacks, and all limits of these stacks, in particular quasi-compact quasi-separed algebraic spaces, quotients $V/G$ for $V$ a quasiprojective variety and $G$ an affine group scheme of finite type.

\begin{remark}\label{rem:remove-noetherian} Proposition \ref{th:noetherianTanIsSC} holds for an arbitrary tannakian $T$, but we chose to use this assumption of noetherianity for simplicity. The noetherian hypothesis enters only through \cite[Lemma 3.13]{BHATT-HL2017}, never through  \cite{CHOUGH25}. We give a brief sketch of the proof in the general case. We can use Definition \ref{def:tannakain} directly: a functor $F\colon\QCoh(T)\to\QCoh(Y)$ in the essential image preserves \emph{all} connective complexes, so Milnor patching for connective modules \cite[\S16.2]{SAG} gives $F(\QCoh(T)^{\mathrm{cn}}) \subset \Phi(\Mod^{cn}_A)$, and right $t$-completeness propagates this to $\QCoh(T)$ through $N\simeq\colim_n\tau^{\leq n}N$. Finally, Theorem \ref{th:chough} then supplies the almost perfect decoration, again with no noetherian hypothesis. The key to this generalization is the analysis of the essential image of $\phi$ in $\Mod_A \times_{\Mod_D} \Mod_C$ as a subcategory closed under colimits and tensor products.
\end{remark}


The following definition is an adaptation of a standard definition for stacks. It appears as \emph{geometric pushout} in \cite[Definition 4.1]{AlperHalpernLeistnerHallRydh2024}, but dates back to original work of Ferrand \cite[Scolie 4.3]{Ferrand2003}.
\begin{definition}\label{def:geometricPushout}
    A commutative square in $\dStk$
    $$
    \xymatrix{
    Z \ar[r]^{i} \ar[d]_{q} & P \ar[d]^{\nu} \\
    Q \ar[r]_{\iota} & X,
    }
    $$
    is a Milnor square of stacks if
    \begin{enumerate}
        \item[(A)] $\nu$ and $\iota$ are $(-1)$-representable,
        \item[(B)] $i$ is a closed immersion,
        \item[(C)] The induced square in $\CAlg(\QCoh X)$,
        $$
        \xymatrix{
        \cO_X \ar[r] \ar[d] & \nu_* \cO_P \ar[d] \\
        \iota_* \cO_Q \ar[r] & (\nu i)_* \cO_Z,
        }
        $$
        is Cartesian.
    \end{enumerate}
\end{definition}
Notice that in the previous definition as soon as $(A)$ and $(B)$ are satisfied, the map $\nu i$ is $(-1)$-representable, therefore, $q$ is also $(-1)$-representable. Additionally, all four pushforwards are defined, and they are commutative algebra objects because each pullback is symmetric monoidal and its respective pushforward is its right adjoint, so accordingly it is also lax symmetric monoidal.

\begin{remark}\label{rem:iota-closed}
Conditions (A) and (B) in Definition \ref{def:geometricPushout} force $\iota$ to be a closed immersion. Indeed, in a stable category a Cartesian square is coCartesian, so the two parallel legs of (A) have equivalent cofibers, and a morphism of connective objects is surjective on $H^0$ exactly when $H^0$ of its cofiber vanishes. Since $i$ is a closed immersion by condition (B), then $\iota$ is a closed immersion.
\end{remark}

\begin{lemma}\label{lem:conductor}
For a Milnor square as in Definition \ref{def:geometricPushout}, put $U:=X\smallsetminus\iota(Q)$. Then $\nu$ restricts to an equivalence $P\times_X U\xrightarrow{\ \sim\ }U$.
\end{lemma}

\begin{proof}
Since the square (C) in Definition \ref{def:geometricPushout} is Cartesian, the induced map
$\cofib(\cO_X\to\nu_*\cO_P)\to\cofib(\iota_*\cO_Q\to(\nu i)_*\cO_Z)$ is an equivalence. As $\nu i=\iota q$ and $\iota$ is $(-1)$-representable, the target is $\iota_*\cofib(\cO_Q\to q_*\cO_Z)$, which vanishes after restriction to $U$, where $\iota$ pulls back to the initial object. Thus $\cofib(\cO_X\to\nu_*\cO_P)|_U$ vanishes and so $\cO_U\xrightarrow{\sim}(\nu_*\cO_P)|_U$. Moreover, as $\nu$ is $(-1)$-representable $P \simeq \Spec_X( \nu_*\cO_P)$,  and
$$
P\times_X U   \simeq \Spec_U(\nu_*\cO_P|_U) \simeq \Spec_U(\cO_U)\simeq U.
$$
\end{proof}

We claim tha our definition \ref{def:geometricPushout} is right generality of squares of stacks, chich are pushouts in the category of strongly cohesive stacks. The key ingredient to show this claim, is that to show that a squares of stacks is Milnor it is sufficient to find an affine such that its pullback with every element of the square, forms a Milnor square of affines. The following lemma makes this intuition precise. 

\begin{lemma}\label{lem:localityMilnorSquares}
    For a commutative square of stack as in Definition \ref{def:geometricPushout} satisfying (A) and (B) of the definition, the condition (C) is local for the flat topology over $X$, i.e. the following are equivalent
    \begin{enumerate}
        \item The square is a Milnor square.
        \item For some affine flat cover $\{U_i \to X\}$ the base change $U_i\times_X-$ of the square is a Milnor square of affines (Definition \ref{def:milnorSquare}).
        \item For every affine $U\to X$, the base change of the square is a Milnor square of affines (Definition \ref{def:milnorSquare}).
    \end{enumerate}
\end{lemma}

\begin{proof}
    Every map in the square is $(-1)$-representable so their formation commutes with flat base change and quasicoherent sheaves have flat base change. A map in $\QCoh X$ is an equivalence if and only if it is after a base change to a flat cover, and the fiber product in $\QCoh X$ is formed flat locally. For an affine $\Spec A\to X$, conditions (A) and (B) make the base change a square of affines whose right vertical arrow is surjective on $H^0$, and condition (C) over $\Spec A$ translates to $A \simeq C\times_D B$ in the notation of Definition \ref{def:milnorSquare}, which identifies with being a Milnor square of affines.
\end{proof}

\begin{proposition}\label{prop:bridge}
    Fix a Milnor square as in Definition \ref{def:geometricPushout}.
    \begin{enumerate}
        \item For every strongly cohesive $T$, there is an equivalence of spaces
        $$
        \operatorname{Map}(X,T) \to \operatorname{Map}(P,T) \times_{\operatorname{Map}(Z, T)} \operatorname{Map}(Q,T).
        $$
        \item If the square is given over a strongly cohesive base $S$, then for every strongly cohesive $T\to S$, there is an equivalence of spaces
        $$
        \operatorname{Map}_{/S}(X,T) \to \operatorname{Map}_{/S}(P,T) \times_{\operatorname{Map}_{/S}(Z, T)} \operatorname{Map}_{/S}(Q,T).
        $$
    \end{enumerate}
\end{proposition}

\begin{proof}
    (1) In the topos $\dSt_k$ one has $X\simeq\colim_{\Spec R\to X}\Spec R$ and colimits are universal, so applying $(-)\times_XP$ gives $P\simeq\colim_{\Spec R\to X}P_R$ with $P_R:=P\times_X\Spec R$, and likewise for $Q$ and $Z$, and these base changes are representable. Hence $\operatorname{Map}(X,T)\simeq\lim_{\Spec R\to X}T(R)$ and $\operatorname{Map}(P,T)\simeq \lim_{\Spec R\to X}T(P_R)$, and similarly for $Q$, $Z$. By the part (3) of Lemma \ref{lem:localityMilnorSquares}, each square after base change is a Milnor square of affines, so strong cohesiveness of $T$ gives $T(R)\simeq T(P_R)\times_{T(Z_R)}T(Q_R)$ for every $\Spec R\to X$. Finally, limits commute with limits so the fiber product is an equivalence.
    
    (2) Notice that for any Prestack $Y$, the fiber of $\operatorname{Map}(Y,T) \to \operatorname{Map}(Y,S)$ is $\operatorname{Map}_S(Y,T)$. So by the first part applied to $T$ and to $S$ both squares of mapping spaces are Cartesian, and the structure morphisms give a compatible point of the second. Finally, taking the fiber is a limit, and again limits commute with limits, hence the desired square is Cartesian.
\end{proof}

\begin{corollary}\label{cor:pushoutMilnorSquaresInSC}
    Every Milnor square of strongly cohesive stacks is a pushout square in the category of strongly cohesive stacks $\mathscr{SC}$. Moreover, if the square is in $\mathscr{SC}_{/S}$ for $S\in \mathscr{SC}$, then it is a pushout square in $\mathscr{SC}_{/S}$.
\end{corollary}

The following lemma will be very useful to find Milnor squares of stacks that are not affine.

\begin{lemma}\label{lem:gluingMilnorSquares}
    Fix a commutative square of stacks as in Definition \ref{def:geometricPushout} satisfying $(A)$ and $(B)$, so that $\iota$ is a closed immersion. Set the open substack $V := X\setminus \iota(S)$ and $U\subseteq X$ an open through which $\iota$ factors. Then the square is a Milnor square if and only if the base change of the square to $U$ is a Milnor square and $\nu$ restricts to an isomorphism $\nu^{-1}(V) \simeq V$.
\end{lemma}

\begin{proof}
    The collection $\{V, U\}$ is a cover of $X$. By lemma \ref{lem:localityMilnorSquares} is suffices to check $(C)$ of Definition \ref{def:geometricPushout} for the base change to each of the opens. For $U$ it is part of the assumption. For $V$, notice that $Z\times_X V$ and $Z\times_S V = Z\times_S(S\times_X V)$ are empty, thus $\iota_*\cO_S\mid_{V}=0=(\nu i)_*\cO_Z \mid_{V}$, so it reduces to the equivalence of $\cO_V \to \nu_* \cO_P\mid_V$, which follows from the assumption since $\nu$ is $(-1)$-representable.
\end{proof}

\subsection{Quasi-constant maps from cuspidal and nodal curves}
Let $C$ and $N$ be the (projective) cuspidal curve and nodal curve respectively. By Propositions \ref{prop:schemesPushoutcuspidal} and \ref{prop:schemesPushoutnodal} the following squares are pushouts in the category of algebraic spaces
\begin{align}\label{diagram:pushoutsCurves}
\xymatrix{
\Spec k[\varepsilon]/(\varepsilon)^2 \ar[r]\ar[d] & \bP^1 \ar[d] & \Spec k \sqcup \Spec k \ar[r]\ar[d] & \bP^1 \ar[d] \\
 \Spec k \ar[r] & C &  \Spec k \ar[r] & N
}
\end{align}
This description will be a key ingredient, and we will need to generalize it to strongly cohesive stacks. In what follows, we carry out this generalization for these two particular cases, using the theory developed in the last section.

\begin{theorem}\label{thm:pushouts_cuspidal_nodal}
    The cuspidal curve $C$ and the nodal curve $N$ are the pushouts of diagram \ref{diagram:pushoutsCurves} in the category of strongly cohesive stacks.
\end{theorem}

\begin{proof}
    Consider the affine opens  $U_N\subseteq N$ and $U_C\subseteq C$, where $U_N$ is an affine nodal curve and $U_C$ is an affine cuspidal curve, and the opens $V_N \subset N$ and $V_C\subseteq C$ defined by removing the singular point for each curve. It is straightforward to see that these opens satisfy the conditions of Lemma \ref{lem:gluingMilnorSquares}, where
    $$
    U_N \simeq \Spec k \ \sqcup_{\Spec k \ \sqcup\ \Spec k}\ \bA^1, \qquad U_C \simeq \Spec k \ \sqcup_{\Spec k[\varepsilon]/(\varepsilon)^2}\ \bA^1.
    $$
    Therefore the commutative squares the diagrams \ref{diagram:pushoutsCurves} are Milnor squares of stacks. Finally, the result follows from Proposition \ref{prop:bridge}.
\end{proof}

We are now ready for the main result of this section:

\begin{theorem}\label{thm:Map0nodeloop}
For any normal variety $X$ and torus $T$ acting on $X$, $\Mapo{\cC}{X/T} \simeq T_{X/T}[-1]$ and $\Mapo{\cN}{X/T} \simeq \cL X/T$.
\end{theorem}
\begin{proof}
$X/T$ is a strongly cohesive stack, and so by Theorem \ref{thm:pushouts_cuspidal_nodal} 
\begin{equation*}
    \Map{C}{X/T} \simeq \Map{\bP^1}{X/T} \times_{\Map{\Spec k[\varepsilon]/(\varepsilon)^2}{X/T}} \Map{\Spec k}{X/T}
\end{equation*}
\begin{equation*}
    \Map{N}{X/T} \simeq \Map{\bP^1}{X/T} \times_{\Map{\Spec k \sqcup \Spec k}{X/T}} \Map{\Spec k}{X/T}
\end{equation*}
For a moment let us focus on the nodal curve. Consider the map
$$
\psi:\Mapo{\bP^1}{X/T} \times_{\Mapo{pt\sqcup pt}{X/T}} \Mapo{pt}{X/T} \to \Map{N}{X/T}
$$
and the map $\phi:\Map{N}{X/T} \to \Map{\bP^1}{X/T}$ induced by the normalization, which is the projection of the fiber product on the right side, to the first component. By Proposition \ref{proposition:quasiconstantP1} all the morphisms from the stacks of quasiconstant maps to the mapping stack are monomorphisms, so $\psi$ is a monomorphism, and $\Mapo{\bP^1}{X/T} \times_{\Mapo{\Spec k \sqcup \Spec k}{X/T}} \Mapo{\Spec k}{X/T} \simeq \phi^{-1}\left( X/T \right)$. By \ref{proposition:quasiconstantP1} $X/T \subseteq \Map{\bP^1}{X/T}$ is a clopen, and clopen subobjects are stable under pullback along $\phi$. Consequently any connected subobject of $\Map{N}{X/T}$ meeting $\Mapo{\bP^1}{X/T} \times_{\Mapo{pt\sqcup pt}{X/T}} \Mapo{pt}{X/T}$ is contain in it, since its intersection with is clopen in it and nonempty. 

Let $F$ be a connected component of $\Map{N}{X/T}$ containing a map $f$ that factors as $N\to BA\to X/T$. Restricting along the normalization, $\phi(f)$ factors as $\bP^1\to BA\to X/T$. Since $A$ is finite and $\bP^1$ has no nontrivial finite étale covers, every $A$-torsor on $\bP^1$ is trivial, so $\bP^1\to BA$ factors through a point and $\phi(f)$ is a constant map. The constants are exactly $\Mapo{\bP^1}{X/T}=Y$, so $f$ lies in $\phi^{-1}(Y)=\Mapo{\bP^1}{X/T} \times_{\Mapo{\Spec k \sqcup \Spec k}{X/T}} \Mapo{\Spec k}{X/T}$, and as we saw before, it is a union of connected components of $\Map{N}{X/T}$, so the whole of $F$ lies inside, and thus
$$
\Mapo{N}{X/T} \subseteq \Mapo{\bP^1}{X/T} \times_{\Mapo{\Spec k \sqcup \Spec k}{X/T}} \Mapo{\Spec k}{X/T} \simeq \cL (X/T).
$$
Moreover, the equality holds if and only if every connected component of of the fiber product $\Mapo{\bP^1}{X/T} \times_{\Mapo{\Spec k \sqcup \Spec k}{X/T}} \Mapo{\Spec k}{X/T}$ contains a map factoring through some $BA$. Notice that the exact same argument works for the cusp, replacing the loops space of $X/T$ by $T_{X/T}[-1]$. To prove this last part we separate the case of the nodal curve and the case of the cuspidal.

For the cuspidal $\Mapo{C}{X/T}\subseteq T_{X/T}[-1]$. The constant maps $C\to X/T$ form the zero section $X/T\hookrightarrow T_{X/T}[-1]$, and each of them factors through $B\{e\}$.

The monoid $\bA^1$ acts on $k[\varepsilon]/(\varepsilon)^2$ by $\epsilon \mapsto t\epsilon$, hence on $\Spec k[\varepsilon]/(\varepsilon)^2$ and therefore on $T_{X/T}$, fixing the zero section pointwise and acting as the identity for $t=1$. Since the two maps $X/T\to T_{X/T}$ defining $T_{X/T}[-1]$ land in the fixed zero section, the action restricts to $T_{X/T}[-1] = X/T \times_{T_{X/T}} X/T$. For $t=0$ it is the retraction of $T_{X/T}[-1]$ onto the zero section, so for every point $x$ of $T_{X/T}[-1]$ the orbit map $\bA^1\to T_{X/T}[-1]$ is a map from a connected object joining $x$ to a point of the zero section. Hence $x$ lies in the same connected component as a constant map, and every connected component of $T_{X/T}[-1]$ contains a map factoring through $BA$ with $A$ trivial. So finally
$$
\Mapo{C}{X/T}\simeq T_{X/T}[-1]
$$

For the nodal $\Mapo{N}{X/T}\subseteq \cL X/T \simeq X/T \times_{X/T \times X/T} X/T$, where the points of the loop space can be interpreted as pairs $(v,t)$ with $v$ a point of $V$ and $t\in T_v:=\operatorname{Stab}_T(v)$, the element $t$ being the automorphism of $v$ along which the two branches of $X_n$ are glued.

A map factoring as $N \to BA\to Y$ with $A$ finite abelian consists of an $A$-torsor on $N$, that is a homomorphism $\operatorname{Hom}(\pi_1^{\mathrm{\acute et}}(X_n),A) =\operatorname{Hom}(\widehat{\bZ},A)=A$ recording the monodromy $a\in A$, together with a map $BA\to Y$, that is a point $v$ of $V$ and a homomorphism $\rho:A\to T_v$. Its image in $\cL Y$ is the pair $(v,\rho(a))$. Conversely, every pair $(v,t)$ with $t$ of finite order arises in this way, from $A=\bZ /\!\operatorname{ord}(t)$, $\rho(1)=t$ and monodromy $a=1$. Thus the maps factoring through some $BA$ are exactly the pairs $(v,t)$ with $t\in T_v$ of finite order.

Each $T_v$ is a closed subgroup of a torus, hence diagonalizable. Since $\operatorname{char} k =0$ it is of the form $\bG_m^{\,s}\times\prod_i\mu_{n_i}$, in which the elements of finite order are dense. Since $\{v\}\times T_v \subseteq \cL X/T$ for every $v$, the pairs $(v,t)$ with $t$ of finite order are dense in $\cL X/T$. The connected components of $\cL X/T$ are open, so each of them meets this dense locus. So finally
$$
\Mapo{N}{X/T}\simeq \cL X/T.
$$
\end{proof}

As a natural consequence of Theorem \ref{thm:Map0nodeloop}, we get a natural action of $B\widehat{\bG}_a$ on $\Mapo{\cC}{X/T}$ and an action of $S^1$ on $\Mapo{\cN}{X/T}$. The immediate consequence is 
\begin{corollary}\label{cor:HKcubics}
Taking global functions, one has
\begin{align*}
    & \cO(\Mapo{C}{X/T})^{\mathrm{Tate}}\simeq H_T^{\bZ/2}(X^\an)    \\
    & \cO(\Mapo{N}{X/T})^{\mathrm{Tate}}\simeq K_T(X^\an)
\end{align*}
where the (derived) global sections are naturally modules over $\cO(\ft)=\cO(\mathrm{Lie}(T))$ and $\cO(T)$ respectively.
\end{corollary}
\begin{proof}
This is an immediate consequence of Theorem \ref{thm:Map0nodeloop}, together with Theorem \ref{thm:HPcohomology} or the work of \cite{PTVV} and \cite{CPTVV} in the cohomology case. In the K-theory case, one uses \ref{thm:HPKtheory} or equivalently \cite[Theorem 2.17]{HalpernLeistnerPomerleano}. 
\end{proof}

Since in characteristic 0 equivariant cohomology and equivariant K-theory for actions of reductive groups are computed by the Weyl-invariants of the equivariant cohomology or K-theory with respect to a maximal torus, one immediately has
\begin{corollary}\label{cor:HKcubicsG}
One has
\begin{align*}
    & \left (\cO(\Mapo{C}{X/T})^{\mathrm{Tate}}\right )^W\simeq H_G^{\bZ/2}(X^\an)    \\
    & \left (\cO(\Mapo{N}{X/T})^{\mathrm{Tate}}\right )^W\simeq K_G(X^\an)
\end{align*}
where the (derived) global sections are naturally modules over $\cO(\mathfrak{g})^G=\cO(\mathrm{Lie}(G))^G$ and $\cO(G)^G$ respectively (where $G$ acts via the adjoint action).
\end{corollary}

\section{Hochschild homology from families of cubics}
\label{section:families}
\subsection{Relative quasi-constant maps and Hochschild homology}
Section \ref{section:HHnodal-cusp} describes the quasi-constant maps from a single nodal or cuspidal cubic. We now allow the source curve to vary. Given a family $\cC \to S$ and a target $X$ with an action of a group $G$, we would like to assemble these mapping stacks into an object over $S$ and take its relative functions. This will give the Hochschild homology sheaf of Definition \ref{def:hochschildFamilies}. For the universal families of Section \ref{section:universalfamilies}, we will identify its restrictions to individual fibers.

First we need to find a suitable generalization of the stack of quasi-constant maps for relative stacks over a fixed stack $S$.

Recall that for a fixed stack $T\in \dStk$ there is a functor $\operatorname{Map}_{/T}(-,-) : \dSt_{/T}^{\op}\times \dSt_{/T} \to \cS$, that for $X,Y \in \dSt_{/T}$ stacks over $S$ associates a space $\operatorname{Map}_{/T}(X, Y)$. To define a full subspace (as $\infty$-groupoids, a full subcategory) it is enough to choose a subset of $\pi_0\left( \operatorname{Map}_{/S}(X, Y) \right)$. Throughout this section we will use $S$ for the base and we think of $T\to S$ for a test affine, even if the definitions might be more general. There are two steps in the definition. We first specify which maps over $T$ are quasi-constant. We then let $T$ be an affine and let it vary to obtain a subfunctor of the relative mapping stack over $S$.

\begin{definition}\label{def:spaceRelMapo}
    Fix a stack $T$. For any stacks $X$ and $Y$ in $\dSt_{/T}$ we define $\operatorname{Map}_{/T}^{0}(X,Y)$ as the full subspace given by the morphisms $f:X\to Y$ in $\dSt_{/T}$ such that for every geometric point $t: \Spec K\to T$, the pullback
    $$
    f_t:=f\times_T \Spec K : X\times_T \Spec K =: X_t \to Y_t := Y \times_T \Spec K \in \pi_0 \left(\operatorname{Map}^0(X_t, Y_t) \right)
    $$
\end{definition}

Notice that by definition the inclusion $\operatorname{Map}_{/T}^0\left(X,Y\right) \xhookrightarrow{} \operatorname{Map}_{/T}\left(X, Y\right)$ is a \textit{monomorphism} in the category of spaces. Now fix a stack $S$, recall that for any stacks $X$ and $Y$ in $\dSt_{/S}$ there is a relative mapping stack $\Maprel{S}{X}{Y}$ whose underlying functor is $$\Maprel{S}{X}{Y} (T) = \operatorname{Map}_{/T}\left(X_T, Y_T \right) \simeq \operatorname{Map}_{/S}(X_T, Y)$$
for any affine scheme $T \to S$, and it satisfies a base change property, namely for any map $S' \to S$
$$
\Maprel{S'}{X\times_S S'}{Y\times_S S'} \simeq S' \times_{S } \Maprel{S}{X}{Y}.
$$
\begin{definition}\label{definition:relativeMap0}
    Let $X$ and $Y$ be stacks in $\dSt_{/S}$. We define $\Maporel{S}{X}{Y}:\dAff_{/S}^{\op}\to \cS$ as the subfunctor of $\Maprel{S}{X}{Y}$ given for each $T \in \dAff_{/S}$ as
    \begin{align*}
        \Maporel{S}{X}{Y} (T) &:= \Maprel{S}{X}{Y}(T) \times_{\pi_0\left( \Maprel{S}{X}{Y}(T) \right)} \operatorname{Map}^0_{/T}\left(X_T, Y_T\right) \\
        &\simeq \operatorname{Map}^0_{/T}(X_T, Y_T) \simeq \operatorname{Map}^0_{/S}(X_T, Y) \subseteq \operatorname{Map}_{/S}(X_T, Y) \in \cS.
    \end{align*}
\end{definition} 
The example to keep in mind is $Y=B\mathbb G_m\times S$. In this case the relative mapping stack parametrizes line bundles, and its quasi-constant part selects those of fiberwise degree zero.
\begin{example}
    Let $B\bG_m$ be the classifying stack of line bundles as a stack over $k$, and $C\to S$ be a Weierstrass cubic over a base $S$. Then, by definition,
    \[
        \Maporel{S}{C}{B\bG_m\times S}\simeq\Pico(C/S)
    \]
    is the relative Jacobian of $C$ over $S$. 
\end{example}
By construction the inclusion of the relative mapping stack of quasiconstant maps in the relative mapping stack is a subfunctor which is a pointwise monomorphism. We will prove that this subfunctor is in general a stack, as in the example above, but first we need the following lemma:
\begin{lemma}\label{lem:limitCosimplicial}
    Let $G^{\bullet}$ be a cosimplicial space and $F^{\bullet} \subseteq G^{\bullet}$ a cosimplicial subobject which is a union of connected components at every level. Then 
    $$
    \lim F^{\bullet} = \lim G^{\bullet} \times_{\lim \pi_0 G^{\bullet}} \lim \pi_0F^{\bullet}.
    $$
\end{lemma}

\begin{proof}
    The proof follows since monomorphism are stable under limits and limits commute with limits.
\end{proof}

\begin{lemma}\label{lem:étaleLifts}
    Let $\{\alpha_i:T_i \to T\}$ an étale cover in $\dAff$, and let $t:\Spec K \to T$ be a geometric point. Then there exists an $i_0$ and a geometric point $t_0:\Spec K \to T_{i_0}$ and an equivalence $\alpha_{i_0}\circ t_0 \simeq t$.
\end{lemma}
\begin{proof}
    The classical statement is \cite{StacksProject}[Lemma 59.29.5, Tag 03PR]. By \cite{HA}[Theorem 7.5.0.6] every étale cover $\{\alpha_i:T_i \to T\}$ in $\dAff$ is the pullback of an étale cover of the truncation $\{\alpha_i:t_0 T_i \to t_0 T\}$, and geometric points of $T$ factor through $t_0T$ since $K$ is discrete.
\end{proof}
Since the ambient relative mapping functor is a stack, it remains to check that membership in the quasi-constant subfunctor can be tested locally. Lemma \ref{lem:limitCosimplicial} reduces the comparison to one of connected components, and Lemma \ref{lem:étaleLifts} allows us to test the defining condition after lifting a geometric point to the cover.

\begin{proposition}
    Let $X$ and $Y$ be stacks in $\dSt_{/S}$. The subfunctor $\Maporel{S}{X}{Y} \subseteq \Maprel{S}{X}{Y}$ is a substack of $\Maprel{S}{X}{Y}$.
\end{proposition}
\begin{proof}
    It is enough to prove that it satisfies étale hyperdescent. Let $\{ T_i \to T\}$ be an étale cover. Consider the commutative square of spaces
    $$
    \xymatrix{
    \Maporel{S}{X}{Y} \left( T \right) \ar[d] \ar[r] & \lim_{\Delta} \Maporel{S}{X}{Y}\left( T_{\bullet} \right) \ar[d] \\
    \Maprel{S}{X}{Y}\left( T \right) \ar[r] & \lim_{\Delta} \Maprel{S}{X}{Y}\left( T_{\bullet} \right)
    }
    $$
    Since $\Maprel{S}{X}{Y}$ is a stack, the bottom arrow is an equivalence. By definition of the relative quasiconstant maps, the left vertical arrow is a monomorphism, and by lemma \ref{lem:limitCosimplicial} the right vertical arrow is a monomorphism, therefore the upper horizontal arrow must be a monomorphism. The map $\Maporel{S}{X}{Y}\left( T \right) \to \lim_{\Delta} \Maporel{S}{X}{Y}\left( T_{\bullet} \right)$ is an equivalence if and only if the vertical monomorphism have the same image in $\pi_0\left(\Maprel{S}{X}{Y}(T) \right)$. The image of the left monomorphism is by definition just $\pi_0\left( \operatorname{Map}^0_{/T}(X_T, Y_T) \right)$, while the image of the right monomorphism is the set of maps $f:X\to Y$ such that $f_{T_i}\in \pi_0\left( \operatorname{Map}^0_{/T_i}(X_{T_i}, Y_{T_i}) \right)$. So we are reduced to compare two sets, the first inclusion is obvious since $\Maporel{S}{X}{Y}$ is a subfunctor.

    
    Now let $f:X\to Y$ be such that $f_{T_i}\in \pi_0\left( \operatorname{Map}^0_{/T_i}(X_{T_i}, Y_{T_i}) \right)$ for all $i$, and let $t:\Spec K \to T$ be a geometric point of $T$, by lemma \ref{lem:étaleLifts} $t$ factors through $t_0:\Spec K \to T_{i_0}$, then
    $$
    t^* f = t_0^* \alpha_{i_0}^* f =t_0^*(f\mid_{T_{i_0}} ) \in \pi_0\left(\operatorname{Map}^0_{/T}(X_T, Y_T) \right),
    $$
    then by Definition \ref{definition:relativeMap0}, $f\in \pi_0\left(\operatorname{Map}^0_{/S}(X, Y) \right)$, and therefore the functor $\Maporel{S}{X}{Y}$ satisfies étale descent.
     
\end{proof}

The definition of the relative quasi-constant maps allows us to define Hochschild homology associated to any curve $C$ over a base stack $S$. The stack of quasi-constant maps relative to $S$ is by definition equipped with a structure map
\[
\pi:\Maporel{S}{C}{X\times S}\to S
\]
If the variety $X$ has an action of a torus $T$, the structure map for the maps from the quotient factors through a map
\[
p:\Maporel{S}{C}{X/T\times S}\to \mathrm{Pic}^0(C/S)_T
\]
to the $\mathrm{rk}(T)$-fold fibered product over $S$ of the relative Jacobian of $C$.
\begin{definition}\label{def:hochschildFamilies}
     Let $C$ be a curve over a base stack $S$, and let $X$ be a variety. The $C$-Hochschild homology of $X$ is the quasi-coherent sheaf on $S$
    \[          
        \cHH_C(X)\coloneqq \pi_\ast\cO_{\Maporel{S}{C}{X\times S}}
    \]
    If $X$ is acted on by a torus $T$, we define the $T$-equivariant $C$-Hochschild homology as the quasi-coherent sheaf on $\mathrm{Pic}^0(C/S)_T$
    \[
        \cHH_C(X/T)\coloneqq p_\ast\cO_{\Maporel{S}{C}{X/T\times S}}
    \]
\end{definition}
We now turn from the definition of the invariant to its computation. For a single singular cubic, the calculation in Section \ref{section:HHnodal-cusp} began with the normalization square. To carry out the same calculation in families, we first need a relative form of that square. Its essential input is the degree-two subscheme lying over the singular section.

\subsection{Singular families as pushouts}\label{ssec:singularFamiliesPushouts}
We will describe some families of singular Weierstrass cubics as pushouts. To do that we first need to understand what would go in each corner of the pushout. Like in last section we will fix a base stack $S$ in $\dStk $.

\begin{definition}
    A map of stacks $q:Z\to S$ is finite flat of degree $n\in \mathbb{N}$ if it is $(-1)$-representable and $q_* \cO_Z$ is a vector bundle rank $n$.
\end{definition}
The normalization of either singular cubic carries a distinguished subscheme of length two as proved in Lemma \ref{lem:propertiesSingularCurves}. The two branches of a node give a reduced subscheme, while the cusp gives a double point. In a family, these subschemes are encoded by a finite flat cover $q:Z\to S$ of degree two. Lemma \ref{lem:trace} describes such a cover by a line bundle $\cL$ and a section $\delta$ of $\cL^{\otimes 2}$. On geometric fibers, the vanishing of $\delta$ distinguishes the double point from the pair of distinct points.

We fix $S\in\dSt_k$ and a finite flat morphism $q\colon Z\to S$ of degree two. We extract $\cL$ and $\delta$ from the trace pairing as follows, define
\[
\cD:=q_*\cO_Z\ \in\ \CAlg(\QCoh(S))^{\mathrm{cn}},
\]
with unit $\eta\colon\cO_S\to\cD$ and multiplication $\mu\colon\cD\otimes\cD\to\cD$. The unit $\eta$ is the lax unit of $q_*$, equivalently the unit of the adjunction $\id\to q_*q^*$ evaluated at $\cO_S$. By hypothesis the underlying object of $\cD$ is a vector bundle of rank two, hence dualizable, and in particular $\cD$ is flat. The map $q:Z\to S$ will play the role of $\Spec k[\varepsilon]/(\varepsilon)^2$ for the cuspidal curve or $\Spec k\times k$ for the nodal curve when we consider families of such curves. Using the internal hom adjuntion in $\QCoh S$, the multiplication $\mu$ induces a map $\rho: \cD \to \cH\!\mathit{om}(\cD, \cD)$. Let
\[
\operatorname{tr} \colon \mathcal{D}\xrightarrow{\ \rho\ } {\cH\!\mathit{om}}(\mathcal{D})\simeq \mathcal{D}\otimes \mathcal{D}^\vee
\xrightarrow{\ \mathrm{ev}\ }\cO_S
\]
be the trace of the regular representation. By definition $\tr$ is compatible with arbitrary base change. Since $\rho$ is unital, $\rho\circ\eta=\id_\cD$, so $\tr\circ\eta=\tr(\id_\cD)=2$, as $\cD$ is a rank $2$ vector bundle. Since $2\in k^\times$, $\tfrac12\tr$ retracts $\eta$, and a retraction splits in a stable category, so
\[
\cD\ \simeq\ \cO_S\oplus\cL^\vee,\qquad \cL^\vee:=\fib(\tr),
\]
with $\cL^\vee$ a line bundle. We write $ j \colon \cL^\vee \to \cD$ and $\mathrm{pr}\colon\cD\to\cL^\vee$ for the inclusion and projection, and $\cL:=(\cL^\vee)^\vee$. There is a unique morphism $\delta\colon\cL^\vee\otimes\cL^\vee\to\cO_S$ with
\[
\mu\circ(j\otimes j)\ =\ \eta\circ\delta ;
\]
that is, the multiplication of $\cD$ restricted to the trace-zero summand factors through the unit. That is because decomposing an endomorphism of $\cO_S \oplus\cL^\vee$ into blocks, the trace is the sum of the traces of the diagonal ones, where the $(1,1)$ block of $\rho\circ j$ is, corresponds to $\mathrm{pr} \circ \mu \circ (j \otimes \eta) = \mathrm{pr} \circ j=0$, and the $(2,2)$ block is corresponds to $\mathrm{pr} \circ \mu \circ (j \otimes j)$, and since $\cL^\vee$ has rank one, $\cEnd(\cL^\vee)\simeq\cO_S$ identifies $\tr_{\cL^\vee}$ with the identity, so that block equals $\tr\circ j=0$. Hence $\mu\circ(j\otimes j)$ factors through the split inclusion $\eta$, uniquely, and the factorization is $\delta$. As $\cL^\vee$ is invertible, $\delta$ is equivalently a class $\delta\in H^0(S,\cL^{\otimes2})$.

\begin{lemma}\label{lem:trace}
Let $q\colon Z\to S$ be a finite flat map of degree $2$ and set $\mathcal{D} \colon= q_*\cO_Z$. Let $\cL$ be the associated line bundle and $\delta$ the associated section of $\cL^{\otimes 2}$.
\begin{enumerate}
\item Call two pairs $(\cL,\delta)$, $(\cL',\delta')$ \emph{isomorphic} if there is an equivalence $\varphi\colon\cL\simeq\cL'$ in $\QCoh(S)$ with $\varphi^{\otimes2}\circ\delta \simeq\delta'$. Then $q\mapsto(\cL,\delta)$ is an equivalence from the spaces of finite flat degree two morphisms to $S$ onto the space of such pairs, which is $\operatorname{}{Map}(S,\fP)$ for
\[
\fP:=\bigl[\bA^1/\bG_m\bigr],\qquad t\cdot x=t^2x .
\]
In particular isomorphic $q$'s have isomorphic pairs, so we may speak of \emph{the} line bundle $\cL$ and \emph{the} section $\delta$ attached to $q$. Under equivalence, the  involution of $Z$ over $S$ becomes $-\id$ on $\cL^\vee$, and the generic stabilizer $\mu_2$
of $\fP$ records it.
\item Set $L:=\Tot(\cL)$. There is a canonical closed immersion $i\colon Z\to L$ identifying $Z$ with the fiber product of the squaring morphism and $\delta$:
\[
Z\ \simeq\ L\times_{\mathrm{sq},\,\Tot(\cL^{\otimes2})}S,\qquad
Z(T)\ \simeq\ \fib\Bigl(\operatorname{}{Map}_{\QCoh(T)}(\cO_T,\cL_T) \xrightarrow{\,a\mapsto a^{\otimes2}\,}\operatorname{Map}_{\QCoh(T)}(\cO_T,\cL^{\otimes2}_T)\Bigr)
\]
over $\delta|_T$. Moreover $q$ is exactly étale over the open substack of $S$ on which $\delta$ is invertible, and over its closed complement $i$ identifies $Z$ with the double zero section of $L$.
\end{enumerate}
\end{lemma}

\begin{proof}
(1) As we showed before, any finite map $q:Z\to S$ corresponds a line bundle $\cL$ and a section $\delta$. Conversely, given $(\cL,\delta)$, the object $\cO_S\oplus\cL^\vee$ with multiplication determined by $\eta$ and $\delta$ is a commutative algebra object whose underlying object is a vector bundle of rank two. The two constructions are mutually inverse and manifestly
compatible with equivalences. A point of $\fP$ over $S$ is a $\bG_m$-torsor together with a $\bG_m$-equivariant morphism to $\bA^1$ of weight two, that is a line bundle together with a class in $H^0(S,\cL^{\otimes2})$.

(2) The morphism $j$ induces, by the universal property of $\Sym$, a morphism $i^*\colon\Sym(\cL^\vee)\to\cD$ in $\CAlg(\QCoh(S))$, surjective on $H^0$ because $\cD$ is
generated by $\cO_S$ and $\cL^\vee$. Its fiber is the fiber of the morphism $\Sym(\cL^\vee)\to\cO_S$ obtained from $(\,\mathrm{incl},-\delta\,)\colon \cL^{\vee}\otimes\cL^\vee\to\Sym^2(\cL^\vee)\oplus\cO_S$, which is the ideal of the stated fiber product. The zero section of a vector bundle is a closed immersion and closed immersions are stable under base change, so $i$ is one. The last two assertions are the
behavior of $\delta$ under base change.
\end{proof}

\begin{lemma}\label{lem:transfer}
Let $q\colon Z\to S$ of degree two and $\cM\in\QCoh(S)$. The composite
\[
\Gamma(S,\cM)\xrightarrow{\ q^*\ }\Gamma(Z,q^*\cM)\simeq\Gamma(S,\cD\otimes\cM)
\xrightarrow{\ \frac12\tr\otimes\,\id\ }\Gamma(S,\cM)
\]
is the identity. Hence $q^*$ is split injective on $H^i(S,\cM)$ for every $i$, and every torsor under $\Tot(\cM)$ over $S$ which acquires a point after base change along $q$ is trivial.
\end{lemma}

\begin{proof}
Under $\Gamma( Z, q^*\cM) \simeq \Gamma( S, q_*q^*\cM ) \simeq \Gamma(S ,\cD \otimes \cM)$ the morphism $q^*$ is induced by $\eta\otimes\id$, and $\tr\circ\eta=2$. For the last assertion, a torsor $W$ under $\Tot(\cM)$ has a class in $H^1(S,\cM)$ which vanishes if and only if $W$ has a point, and $q^*[W]=[W\times_SZ]=0$ by hypothesis.
\end{proof}

We use the degree-two cover in two directions. Starting from $q:Z\to S$, we construct an affine family by pinching $Z$ and then add the section at infinity. Conversely, starting from a family with its singular section and its section at infinity, we recover the cover and identify the original family with the one obtained by this construction. The converse is Theorem \ref{thm:recognition}.

Let $q:Z\to S$ be as in Lemma \ref{lem:trace}. We first construct the affine chart containing the singular section. Its projective completion will supply a second, disjoint section at infinity.  Set $\cL$, $\delta$ and $i\colon Z\to L=\Tot(\cL)$ as in Lemma \ref{lem:trace}. Write $p\colon L\to S$ and
\[
\cB:=p_*\cO_L=\Sym(\cL^\vee)\simeq\bigoplus_{n\geq0}\cL^{\vee n},
\qquad
u\ :=\ \mathrm{pr}\circ i^*\ \colon\ \cB\longrightarrow\cL^\vee .
\]
\[
\cA\ :=\ \cO_S\times_{\cD}\cB\ \simeq\ \fib(u),\qquad X':=\Spec_S\cA ,
\]
the fiber product along $i^*$ and $\eta$, the identification holding because $\eta$ is a split inclusion with complement $\cL^\vee$. Let $\nu'\colon L\to X'$ and $\iota'\colon S\to X'$ be the two projections, giving
\begin{equation}\label{eq:pinch-aff}
\begin{tikzcd}
Z \arrow[r, "i"]\arrow[d, "q"'] & L\arrow[d, "\nu'"]\\
S \arrow[r, "\iota'"'] & X' .
\end{tikzcd}
\end{equation}
The composite $\cO_S\to\cA\to\cO_S$ is the identity, so $\iota'$ is a closed immersion with a retraction.

We now construct the projective family of curves by adding a section at infinity to $X'$. Set
\[
P:=\bP(\cO_S\oplus\cL),\qquad \sigma_P:=\bigl[\cO_S\oplus\cL\to\cO_S\bigr]\in P(S).
\]
The locus where a line bundle quotient restricts to an equivalence on $\cL$ is the open
substack $\Tot(\cL)=L$, on which the quotient is the graph of a morphism $\cO_S\to\cL$. The locus where it restricts to an equivalence on $\cO_S$ is the open substack $\Tot(\cL^\vee)$, and these two cover $P$, their transition is inversion, and
\[
P\smallsetminus\sigma_P(S)=L,
\]
with $\sigma_P$ the zero section of the chart $\Tot( \cL^\vee )$. Finally, set
\begin{equation}\label{eq:X}
X:=X'\ \cup\ \bigl(P\smallsetminus Z\bigr),
\end{equation}
glued along the common open $L\smallsetminus Z$, which is in $X'$ as $X'\smallsetminus\iota'(S)$ by Lemma \ref{lem:conductor} and in $P\smallsetminus Z$ by construction. The two descriptions of $\nu$, namely $\nu'$ on $L$ and the open immersion on $P\smallsetminus Z$, agree on the overlap and define $\nu\colon P\to X$. Set
$\iota\colon S\to X'\subset X$ and $\sigma:=\nu\sigma_P$, giving
\begin{equation}\label{eq:pinch-proj}
\begin{tikzcd}
Z \arrow[r, "i"]\arrow[d, "q"'] & P\arrow[d, "\nu"]\\
S \arrow[r, "\iota"'] & X ,
\end{tikzcd}
\end{equation}
where we write $i$ also for the composite $Z\to L\subset P$.

\begin{lemma}\label{lem:gluing-ok}
The colimit \eqref{eq:X} exists in $\dSt_{/S}$, and its formation commutes with arbitrary base change on $S$. $X'$ and $P\smallsetminus Z$ are open substacks of $X$ with intersection $L\smallsetminus Z$, and for every affine $T\to S$ the base change $X\times_ST$ is the Zariski gluing of the two corresponding $T$-schemes. In particular $X\to S$ is representable by derived schemes and quasi-compact.
\end{lemma}

\begin{proof}
In a topos the join of two subobjects is the pushout over their meet and colimits are universal \cite[\S6.1]{HTT}, which gives existence, the base change statement and the description of the two opens. For the last part let $T\to S$ be affine. By universality of colimits, $X\times_ST$ is the colimit of the base changed diagram, in which the two terms are $T$-schemes glued along a common open. The \v{C}ech nerve of a cover by two monomorphisms is the two-term diagram, so descent \cite[\S6.2]{HTT} identifies that colimit with the glued
$T$-scheme.
\end{proof}

\begin{theorem}\label{thm:affine}
The square \eqref{eq:pinch-aff} is a Milnor square. Consequently, if every element in the square is strongly cohesive, then it is a pushout in $\mathscr{SC}$. Consequently, if $S$ is strongly cohesive it is a pushout square in $\mathscr{SC}_{/S}$.
\end{theorem}

\begin{proof}
The maps $\nu'$ and $\iota$ give condition (A) of Definition \ref{def:geometricPushout}. The closed immersion $i:Z\hookrightarrow\Tot(\cL)$ of Lemma \ref{lem:trace} (2) gives (B). For (C), we may work locally as in Lemma \ref{lem:localityMilnorSquares}, where the required Cartesian square of algebras is the defining square $A=\cO_S\times_D B$.
The remaining assertions are follow from Corollary \ref{cor:pushoutMilnorSquaresInSC}.
\end{proof}

The following Corollary is the version of Theorem \ref{thm:affine} for projective families.

\begin{corollary}\label{thm:projective}
    The square \eqref{eq:pinch-proj} is a Milnor square. Consequently, it is a pushout square in $\mathscr{SC}$, and if $S$ is strongly cohesive it is a pushout square in $\mathscr{SC}{/S}$.
\end{corollary}

\begin{proof}
Apply Lemma \ref{lem:gluingMilnorSquares} with $U=X'$ and $V=X\setminus\iota(S)$. Over $U$, the projective square restricts to the affine square \ref{eq:pinch-aff}. Over $V$, the map $\nu$ is an isomorphism by construction.
\end{proof}

The degree-two cover $q:Z\to S$ determines a projective family $X\to S$ with a singular section $\iota$ and a disjoint smooth section $\sigma$. Its geometric fiber at $s:\Spec K \to S$ is nodal if $\delta(s) \neq 0$ and cuspidal if $\delta(s) = 0$. The construction commutes with base change. More precisely, the following properties hold.

\begin{proposition}\label{prop:geometry}
Let $q\colon Z\to S$ be finite flat of degree two and let $X'$, $X$, $P$, $L$, $\nu$,
$\iota$, $\sigma$ be as in \ref{eq:pinch-aff} and \ref{eq:pinch-proj}.
\begin{enumerate}
\item The formation of $\cL$, $\delta$, $L$, $P$, $X'$ and $X$ commutes with arbitrary base change $S'\to S$.
\item The degree one summand inclusion $\cL^\vee\to\cB$ splits $u$, so that $\cB\simeq\cA\oplus\cL^\vee$ in $\QCoh(S)$. Hence $\cA$ is flat, $X'\to S$ is $(-1)$-representable and flat, and $\nu\colon P\to X$ is finite and surjective.
\item Let $x\colon\cL^{\vee2}\to\cA$ and $y\colon\cL^{\vee3}\to\cA$ be the unique factorizations through $\fib(u)$ of the degree two summand inclusion and of
\[
\text{(degree three inclusion)}\ -\ \text{(degree one inclusion)}\circ(\delta\otimes\id).
\]
They generate $\cA$, and the resulting surjection on $H^0$ from
$\Sym(\cL^{\vee2}\oplus\cL^{\vee3})$ is, a closed immersion
\[
X'\ \hookrightarrow\ \Tot\bigl(\cL^{\otimes2}\oplus\cL^{\otimes3}\bigr).
\]
In particular $X'\to S$ is of finite presentation, and so is $X\to S$.
\item $X\to S$ is flat, proper and of finite presentation, with $X'\subseteq X$ open and $(-1)$-representable over $S$. The ideal $\mathcal{J}_\sigma$ is
invertible, and with $\cO_X(n\sigma):=\mathcal{J}_\sigma^{\otimes-n}$ the object $\cE:=p_*\cO_X(3\sigma)$ is a vector bundle of rank three, filtered by order of pole along $\sigma$ with graded pieces $\cO_S$, $\cL^{\vee2}$, $\cL^{\vee3}$, and the induced morphism
\[
X\ \hookrightarrow\ \bP(\cE)
\]
is a closed immersion; so $X\to S$ is projective.
\item $\iota$ and $\sigma$ are closed immersions with disjoint images, $\nu$ restricts to an equivalence
$P\smallsetminus Z \xrightarrow{\sim} X \smallsetminus \iota(S)$, $\sigma$ factors through the smooth locus of $X\to S$, and $\sigma^*\Omega^1_{X/S}\simeq\cL$.
\item For a geometric point $\bar s\to S$ with residue field $k$, the fiber $X_{\bar s}$ is the pinching of $\bP^1_\kappa$ along the length two closed subscheme $Z_{\bar s}\subset\bA^1_\kappa$: the projective nodal cubic if $\delta(\bar s)\neq0$ and the projective cuspidal cubic if $\delta(\bar s)=0$. Likewise $X'_{\bar s}$ is the affine nodal, resp.\ cuspidal, cubic, with $\iota(\bar s)$ its singular point.
\item If $S$ is strongly cohesive then so are $Z$, $L$, $X'$, $P$ and $X$; hence \eqref{eq:pinch-aff} and \eqref{eq:pinch-proj} are then pushout squares in $\mathscr{SC}$, and in $\mathscr{SC}_{/S}$.
\end{enumerate}
\end{proposition}

\begin{proof}
(2) The morphism $i^*$ restricted to the degree one summand is $j$, so $u$ restricted to it is $\mathrm{pr} \circ j=\id$. Hence $u$ is a split epimorphism and $\cB \simeq \fib(u) \oplus \cL^\vee = \cA \oplus \cL^\vee$. Consequently $\cA$ is a retract of $\cB\simeq\bigoplus_n\cL^{\vee n}$, a direct sum of line bundles, hence flat. For finiteness, the canonical morphism of $\cA$-modules
\[
\varrho\colon\ \cA\otimes\bigl(\cO_S\oplus\cL^\vee\bigr)\longrightarrow\cB
\]
admits a section, namely the inverse of the splitting followed by $\id_\cA\otimes\eta_{\cO_S}$ on the first summand and $\eta_\cA\otimes\id$ on the second; so $\varrho$ is a split epimorphism and $\cB$ is a quotient of the free $\cA$-module on a vector bundle of rank two, which is finiteness of $\nu'$. Since $\nu$ is an equivalence over $X\smallsetminus\iota(S)$ by Lemma \ref{lem:conductor}, $\nu$ is finite; it is surjective because $P=L\cup(P\smallsetminus Z)$ maps onto $X'\cup(X\smallsetminus\iota(S))=X$.

(1) The splitting of (2) is a splitting in $\QCoh(S)$, so $\cA$ is compatible with base change; the remaining objects are so by construction and by Lemma \ref{lem:gluing-ok}, and $\cL$, $\delta$ by Lemma \ref{lem:trace}.

(3) Using $\mu\circ(j\otimes j)=\eta\circ\delta$ and the unit axiom one computes, by induction on $n$,
\[
u\big|_{\cL^{\vee2m}}=0,\qquad u\big|_{\cL^{\vee(2m+1)}}=\delta^{\otimes m}\otimes\id ,
\]
so the two displayed morphisms are annihilated by $u$ and factor uniquely through $\cA=\fib(u)$. For generation put $\cB_{\leq n}:=\bigoplus_{m\leq n}\cL^{\vee m}$ and $F_n:=\fib(\cB_{\leq n}\to\cL^\vee)$; from the formula for $u$ one gets $\mathrm{gr}_0=\cO_S$, $\mathrm{gr}_1=0$ and $\mathrm{gr}_n\simeq\cL^{\vee n}$ for $n\geq2$, and multiplication $\mathrm{gr}_2\otimes\mathrm{gr}_{n-2}\to\mathrm{gr}_n$ is an equivalence of line bundles for $n\geq4$. As the numerical semigroup generated by $2$ and $3$ contains every $n\geq2$, induction on $n$ shows $x$ and $y$ generate, and the filtration is exhaustive.

For finite presentation we may by (1) and Lemma \ref{lem:trace}(1) replace $S$ by $\fP$ and then by its smooth cover $\bA^1$, which is noetherian, there $\cA$ is of finite type by the previous paragraph and flat by (2), hence of finite presentation, and finite presentation descends along $S\to\fP$. For $X$, use the cover of Lemma \ref{lem:gluing-ok}.

(4) By Lemma \ref{lem:gluing-ok}, $X$ is covered by the two quasi-compact opens $X'$ and $P\smallsetminus Z$, both flat and of finite presentation over $S$; so $X\to S$ is flat, quasi-compact and of finite type. For universal closedness let $T\to S$ and let $W \subseteq X_T$ be closed, then $\nu_T^{-1}(W)$ is closed, its image in $T$ is closed because $P_T\to T$ is, and that image is the image of $W$ because $\nu_T$ is surjective. For separatedness, the first projection $P\times_XP\to P$ is finite, hence proper, and $P\times_SP\to P$ is separated, so $P\times_XP\to P\times_SP$ is a proper monomorphism, hence a closed immersion; its image is $(\nu\times\nu)^{-1}(\Delta_{X/S})$ and $\nu\times\nu$
is finite surjective, so $\Delta_{X/S}$ is closed.

For the embedding, $\sigma$ factors through the open locus where $X\to S$ is smooth by (5), where it is a section of a smooth relative curve, so $\mathcal{J}_\sigma$ is invertible there; away from $\sigma(S)$ one has $\mathcal{J}_\sigma\simeq\cO_X$, and these two opens cover $X$, so $\mathcal{J}_\sigma$ is invertible. On each geometric fiber, which is an integral curve of arithmetic genus one, $h^0(\cO(3\sigma))=3$, $h^1(\cO(3\sigma))=0$ and $3\sigma$ is very ample. Hence $\cE$ is a vector bundle of rank three whose formation commutes with base change, and the quotient $p^*\cE\to\cO_X(3\sigma)$ defines a morphism $X\to\bP(\cE)$ which is a closed immersion. The filtration by order of pole has graded pieces $\sigma^*\bigl(\cO(m\sigma)/\cO((m-1)\sigma)\bigr)\simeq\cL^{\vee m}$ by (5), the piece $m=1$ vanishing because $h^0(\cO(\sigma))=1$.

(5) $\iota$ is a closed immersion by definition of the affine family. As $\nu^{-1}(X')=L$ by the proof of Theorem \ref{thm:affine} and $\sigma_P(S)\cap L=\emptyset$, the image of $\sigma$ misses $X'$, which contains $\iota(S)$; so the two images are disjoint. The equivalence $P\smallsetminus Z\simeq X\smallsetminus\iota(S)$ is by definition of the projective family, and $P$ is smooth over $S$, so $\sigma$ lands in the smooth locus and $\sigma^* \Omega^1_{X/S} \simeq\sigma_P^* \Omega^1_{P/S}$. Now $\sigma_P$ is the zero section of the chart $\Tot(\cL^\vee)$ of $P$, and $\Omega^1_{\Tot(\cM)/S}\simeq p^*\cM^\vee$ gives $0_\cM^*\Omega^1\simeq\cM^\vee$; with $\cM=\cL^\vee$ this is $\cL$.

(6) By (1) the fiber at $\bar s$ is the pinching of $P_{\bar s}=\bP^1_\kappa$ along $Z_{\bar s}$, which by Lemma \ref{lem:trace}(2) is a length two closed subscheme of $L_{\bar s}=\bA^1_\kappa$, reduced exactly when $\delta(\bar s)\neq0$. Pinching $\bP^1$ along two distinct points gives the projective nodal cubic, and along a non-reduced length two subscheme the projective cuspidal cubic; these are the standard descriptions of those curves. Deleting $\sigma(\bar s)$ gives the affine statement.

(7) $Z$, $L$ and $X'$ are $(-1)$-representable over $S$, and $P=\bP(\cO_S\oplus\cL)$, so Proposition \ref{prop:closure}(2),(3) applies to them; and $X\hookrightarrow\bP(\cE)$ is a closed immersion by (4) into a stack which is strongly cohesive by Proposition \ref{prop:closure}(3), so $X$ is strongly cohesive by Proposition \ref{prop:closure}(2).
\end{proof}

\begin{remark}\label{rem:normalization}
By Proposition \ref{prop:geometry}(2),(5) the morphism $\nu$ is finite, surjective and an equivalence away from $\iota(S)$, with $P\to S$ a $\bP^1$-bundle; so $P$ is the normalization of $X$ along $\iota(S)$, and fiberwise the blow-up of $X_{\bar s}$ at its singular point. This is not used; what matters is only that $P=\bP(\cO_S\oplus\cL)$, which is built in.
\end{remark}

\begin{remark}\label{rem:blowup-alt}
$P$ is the blow-up of $X$ along $\iota$: for curve singularities the blow-up algebra is $\cEnd(\mathcal{J})$, as in \ref{lem:propertiesSingularCurves}. A reader preferring that description may take $P$ to be the relative projective spectrum of the Rees algebra of $\mathcal{J}$; this is available in the derived setting by \cite{Hek21}.
\end{remark}

Let $(p\colon X\to S,\sigma,\iota)$ be a nodal-or-cuspidal family, $\mathcal{J}:=\mathcal{J}_\iota$ the ideal
of $\iota$ and
\[
\cL:=\sigma^*\Omega^1_{X/S},\qquad
P:=\Spec_X\cEnd(\mathcal{J}),\qquad \nu\colon P\to X,\qquad Z:=P\times_XS ,
\]
the last fiber product taken along $\iota$. Then $\nu$ is $(-1)$-representable by construction, and $Z\to P$ is a closed immersion, being the base change of $\iota$.

The construction above began with the two branches over the singular section. We now recover that datum from the curve itself. Lemma \ref{lem:propertiesSingularCurves} suggests taking the endomorphism algebra of the ideal of the singular section. Its relative spectrum gives the candidate normalization $P$, and the inverse image $Z$ of the singular section gives the candidate degree-two cover. Theorem \ref{thm:recognition} identifies both objects and recovers the original marked cubic by pinching.

\begin{theorem}\label{thm:recognition}
Let $(p\colon X\to S,\sigma,\iota)$ be a family of  (projective) nodal and cuspidal curves, with $\cL$, $P$, $\nu$, $Z$ as before. Then:
\begin{enumerate}
\item $\nu$ is finite and surjective, an equivalence over $X\smallsetminus\iota(S)$, and $q\colon Z\to S$ is finite flat of degree two;
\item $P\simeq\bP(\cO_S\oplus\cL)$, compatibly with the lift $\sigma_P$ of $\sigma$, and under this equivalence $Z$ is a closed substack of $P\smallsetminus\sigma_P(S)=\Tot(\cL)$;
\item the line bundle attached to $q$ by Lemma \ref{lem:trace} is $\cL$; writing $\delta$ for the corresponding section, $(X,\sigma,\iota)$ is canonically equivalent to the family of projective curves attached to $q$ from Proposition \ref{prop:geometry}. Consequently \eqref{eq:pinch-proj} is a Milnor square and all the conclusions of Corollary \ref{thm:projective} and Proposition \ref{prop:geometry} hold for it.
\end{enumerate}
The same statements hold for affine families, with $P$ replaced by $\Tot(\cL)$, by deleting $\sigma(S)$ throughout.
\end{theorem}

\begin{proof}
(1) Away from $\iota(S)$ the ideal $\mathcal{J}$ is $\cO_X$, so $\cEnd(\mathcal{J})\simeq\cO_X$ there and $\nu$ is an equivalence; finiteness and surjectivity hold after base change to geometric points by \ref{lem:propertiesSingularCurves}, hence hold. The morphism $q$ is $(-1)$-representable and finite, being a base change of $\nu$, and $q_*\cO_Z\simeq\iota^*\cEnd(\mathcal{J})$ because pushforward along a $(-1)$-representable morphism commutes with arbitrary base change. By Lemma \ref{lem:propertiesSingularCurves} and flatness this is a vector bundle of rank two.

(2) By Lemma \ref{lem:propertiesSingularCurves} and base change, $P\to S$ is flat, proper and of finite presentation with all geometric fiber $\bP^1$. Since $\nu$ is an equivalence near $\sigma(S)$ it lifts $\sigma$ to a section $\sigma_P$. Such a stack with a section is $\bP(\cE')$ for a vector bundle $\cE'$ of rank two, normalised so that $\sigma_P$ is the quotient $\cE'\to\cO_S$; thus $\cE'$ is an extension of $\cO_S$ by a line bundle $\cL'$, and $\cL' \simeq \sigma_P^* \Omega^1_{P/S} \simeq \sigma^* \Omega^1_{X/S}=\cL$ by the computation in Proposition \ref{prop:geometry}(5). The complement $W:=P\smallsetminus\sigma_P(S)$ is a torsor under $\Tot(\cL)$ whose class in $H^1(S,\cL)$ is the class of that extension. Now $\iota$ and $\sigma$ have disjoint images, so $Z=\nu^{-1}(\iota(S))$ is disjoint from $\sigma_P(S)$ and hence a closed substack of $W$. The inclusion $Z\hookrightarrow W$ gives a section of $W\times_S Z\to Z$. Thus the class of the $\Tot(\mathcal L)$-torsor $W$ vanishes after pullback along $q$. By Lemma \ref{lem:transfer} it already vanishes over $S$, so $W$ admits a trivialization. Therefore $\cE' \simeq \cO_S \oplus \cL$, $P \simeq \bP(\cO_S \oplus \cL)$ and $W\simeq\Tot(\cL)$.

(3) Put $X^\circ:=X\smallsetminus\sigma(S)$. As in Proposition \ref{prop:geometry}(4) the ideal $\mathcal{J}_\sigma$ is invertible and $\sigma$ is relatively ample on the fibers, so $X^\circ\to S$ is $(-1)$-representable, and $\nu^{-1}(X^\circ)=W\simeq\Tot(\cL)$ by (2). The morphisms $\nu$ and $\iota$ induce a canonical morphism in $\CAlg(\QCoh(S))$
\[
p_*\cO_{X^\circ}\longrightarrow\cO_S\times_{\cD}\cB=\cA
\]
with $\cA,\cB,\cD$ as in Proposition \ref{prop:geometry} for $q$. Both sides are flat and of finite presentation over $S$, the target by Proposition \ref{prop:geometry}(2),(3), and the morphism is an equivalence on geometric fiber by \ref{prop:schemesPushoutcuspidal} and \ref{prop:schemesPushoutnodal}, and so it is an equivalence and $X^\circ$ is the affine family described in diagram \ref{eq:pinch-aff}. In particular the line bundle attached to $q$ is $\cL$, by (2). Finally $X=X^\circ\cup(X\smallsetminus\iota(S))$ with $X\smallsetminus\iota(S)\simeq P\smallsetminus Z$ by (1), glued along $\Tot(\cL)\smallsetminus Z$, which is the gluing \eqref{eq:X}; the identification matches $\sigma$ with $\sigma$ and $\iota$ with $\iota$.
\end{proof}

\subsection{The filtered nodal cubic and the filtered circle}\label{ssec:filternodal}

We now specialize the pushout construction of Section \ref{ssec:singularFamiliesPushouts} to the family in which a nodal cubic degenerates to a cusp. The resulting normalization square will allow us to identify quasi-constant maps from this family with filtered loops of a torus quotient.

\begin{definition}\label{def:filternodal}
    Consider the family over $\bA^1$ of projective nodal curves to the  the (projective) cuspidal curves given by the equation $y^2z=x^3+\lambda^2 x^2z$, where $\lambda$ is the parameter of $\bA^1$. We define as the \emph{filtered nodal curve} $\cN_{fil}$ as the quotient by $\bG_m$ on the family given by the weight $1$ action of it in $\bA^1$.
\end{definition}

Applying Theorem \ref{thm:recognition} to the filtered nodal cubic of Definition \ref{def:filternodal} gives the following normalization square over $\bA^1/ \bG_m$

\begin{corollary}\label{cor:Nfilpushout}
    The filtered nodal curve is a pushout
    $$
    \xymatrix{
    S^0_{fil} \ar[r] \ar[d] & \bP_{fil} \ar[d] \\
    \bA^1/\bG_m \ar[r] & \cN_{fil},
    }
    $$
    in the category of strongly cohesive stacks over $\bA^1/\bG_m$, where $S^0_{fil} = [ \Spec ( k[s, \lambda]/(s^2-\lambda^2) ) /\bG_m ]$. 
    Here $\bP_{\mathrm{fil}}$ denotes the projective-line bundle obtained from the relative normalization, and $S^0_{\mathrm{fil}} \subseteq P_{\mathrm{fil}}$ is the inverse image of the singular section which coincides with \cite[Construction 5.4]{Moulinos_2024}.
\end{corollary}

The filtered nodal curve is related to the filtered circle, inspired by the construction of the Hodge filtration due to Simpson \cite{Simpson91}\cite{Simpson97} and constructed by Moulinos--Robalo--Toën \cite{MoulinosRobaloToen2022} and Raksit \cite{RaksitFiltered}, using its description given by Moulinos \cite{Moulinos_2024}. In fact, we can recover the filtered circle in terms of the relative Jacobian of the filtered nodal curve. A similar perspective appears in Mondal--Reinecke's paper \cite[Example 5.4.5]{Mondal_Reinecke}.

The filtered nodal cubic also gives rise to a commutative group stack over $\bA^1/\bG_m$, namely its relative Jacobian. The relative classifying stack of the shifted cartier dual of its relative jacobian carries a commutative group structure and has the same geometric fibers as the filtered suspension $\Sigma_{\bA^1/\bG_m} S^0_{\mathrm{fil}}$ which is by definition the filtered circle $S^1_{\mathrm{fil}}$. 

\begin{corollary}\label{theorem:filteredloops}
Let X be a normal variety over $k$ with an action of a torus $T$.
There is a natural equivalence
    \[
        \cL_{fil}X/T\coloneqq\underline{\mathrm{Map}}_{/[\bA^1/\bG_m]}(S^1_{fil},X/T\times \bA^1/\bG_m)\simeq\underline{\mathrm{Map}}^0_{/[\bA^1/\bG_m]}(\cN_{fil},X/T\times\bA^1/\bG_m)
    \]
In particular,
\[
\mHH_{fil}(X/T)\simeq \cO_{fil}(\underline{\mathrm{Map}}^0_{/[\bA^1/\bG_m]}(\cN_{fil},X/T\times\bA^1/\bG_m))
\]
where $\cO_{fil}$ denotes global sections regarded as a filtered complex.
\end{corollary}
\begin{proof}
    This proof is based on the same ideas and techniques of Theorem \ref{thm:Map0nodeloop}. By Corollary \ref{cor:Nfilpushout}, the filtered nodal curve is a pushout, and by the same arguments that we make in the nonrelative case (see Theorem \ref{thm:Map0nodeloop}), one has that the quasi-constant maps can be written as a fiber product
    \[
    \underline{\mathrm{Map}}^0_{/[\bA^1/\bG_m]}(\cN_{fil},X/T\times\bA^1/\bG_m)\simeq
    \]
    \[
    \simeq\underline{\mathrm{Map}}^0_{/[\bA^1/\bG_m]}(\bP^1_{fil},X/T\times\bA^1/\bG_m)\times_{\underline{\mathrm{Map}}^0_{/[\bA^1/\bG_m]}(S^0_{fil},X/T\times\bA^1/\bG_m)}\left (X/T\times\bA^1/\bG_m\right )
    \]
    so we are left to analyze the quasi-constant maps from $\bP^1_{fil}$ and show they are constant, just like in the nonrelative case (Proposition \ref{proposition:quasiconstantP1}). More generally we claim that quasi-constant maps from any $\bP^1$-bundle over the base is equivalent to constant maps. This is obtained by trivializing the $\bP^1$-bundle étale locally, and then writing the stack of quasi-constant maps as a limit over the local trivialization, thus reducing to the non-relative case \ref{proposition:quasiconstantP1}. After identifying the quasi-constant maps from the projective-line bundle with the constant maps, the remaining pullback is the mapping stack out of the relative suspension of $S^0_{\mathrm{fil}}$. By the defining pushout of $S^1_{\mathrm{fil}}=\Sigma_{\bA^1/\bG_m}S^0_{\mathrm{fil}}$, this is $\cL_{\mathrm{fil}} ([X/T])$. Taking functions relative to $\bA^1/\bG_m$ gives the second assertion.
    \end{proof}

    Moreover, we obtain a model\footnote{That is, an object with the same fibers.} for the filtered circle over $k$ directly from the filtered nodal curve itself. Passing to its relative Jacobian, one obtains a family over $\bA^1/\bG_m$ with generic fiber $\bG_m$ and special fiber $\bG_a$. One gets a model for the filtered circle by taking the relative classifying stack of the relative (0-shifted) Cartier dual
    \[
    B_{\bA^1/\bG_m}\mathrm{Pic}^0(\cN_{fil}/\bA^1/\bG_m)^D=B_{\bA^1/\bG_m}\mathrm{Hom}_{\bZ}(\mathrm{Pic}^0(\cN_{fil}/\bA^1/\bG_m),\bG_{m,\bA^1/\bG_m})
    \]
    Since the Cartier dual of the relative Jacobian of $\cN_{fil}$ is a commutative group, its classifying stack is still a commutative group stack. In particular, this model of the filtered circle has the structure of a commutative group. This is not evident in the canonical model of the filtered circle as the suspension, over $\bA^1/\bG_m$, of $S^0_{fil}$.
\begin{remark}
    There is another model for the filtered circle that is evidently a group: one takes the relative classifying stack of the free strict commutative group stack over $S^0_{fil}$, viewed as a pointed stack over $\bA^1/\bG_m$.
\end{remark}
\begin{remark}\label{rk:filteredCircleGroupStack}
    Since it is very much unclear whether the canonical model for the filtered circle has a group structure\footnote{What is known is that its affinization is a group.}, it is just as unclear whether these models \emph{are} in fact isomorphic to it or not. Under the present circumstances, they should be thought as models for it with extra desirable properties, and the same fibers.
\end{remark}

The two constructions above retain different features of the filtered nodal cubic. The normalization square records how its branches come together and leads to the mapping-stack comparison of Corollary \ref{theorem:filteredloops}. The relative Jacobian records the passage from the multiplicative group to the additive group. Its Cartier dual therefore supplies a classifying stack with a commutative group law. Remark \ref{rk:filteredCircleGroupStack} specifies the sense in which this stack is a model for the filtered circle.

\section{Period cyclic homology for families of cubics}\label{section:cyclicHomologyFamilies}
Section \ref{section:families} associated a Hochschild homology sheaf to a family of cubics $\cC\to S$. To construct its periodic cyclic analogue, we need an action on this sheaf and a Tate construction relative to the base. We first develop the relative Tate construction and then identify the relevant action using the shifted Cartier dual of the relative Jacobian.

\subsection{The relative Tate construction}
\label{subsection:relativeTateConstruction}
We will formulate the Tate construction in the setting relative to a general base stack $S$, for a relative action of a $B\bG_a$-torsor $\cG$ coming from a line bundle on $S$. In particular, given a line bundle $\cL$ on $S$, its total space $L\coloneqq\mathrm{Tot}(\cL)$ can be equipped with its zero section. The relative classifying stack  $\cG=B_{/S}L$ is a $B\bG_a$-torsor on the base stack $S$.
In the following discussion, we fix a line bundle $\cL$ on $S$ and $\cG=B_{/S}L$.

Let $f:B_{/S}\cG\to S$ be the relative classifying stack of $\cG$, equipped with its natural map $f$ to the base $S$.
\begin{definition}
    We call the category of quasi-coherent sheaves on $S$ equipped with a relative action of $\cG$,
\[
\mathrm{MixCpl}_{\cG}\coloneq\QCoh(B_{/S}\cG)
\]
the category of \emph{$\cG$-twisted mixed complexes} over $S$.
\end{definition}
\begin{warning}
    We make no explicit reference to $S$ in the notation, since this should be unambiguous every time $\cG$ appears. 
\end{warning}
We are interested in the Tate construction of $\cG$-twisted mixed complexes.
The $\cG$-invariants functor, i.e. the functor $f_\ast=:(-)^\cG$ taking (enhanced) global sections relative to $S$, lands in 
\[
\QCoh(B_{/S}\cG)\xrightarrow{(-)^{\cG}}\Mod_{f_\ast\cO_{B_{/S}\cG}}(\QCoh(S))
\]
The structure map $f$ is flat as $\cG$ is a torsor, hence étale locally over $S$ the pushforward $f_\ast\cO_{B_{/S}\cG}$ is given by the structure sheaf of $BB\bG_a$.
Using the identification $\cG\simeq B_{/S}L$, we obtain 
\[
f_\ast\cO_{B_{/S}\cG}\simeq \mathrm{Sym}\,\cL^\vee[2]=\oplus_{n\geq 0}\,\cL^\vee[2]^{\otimes n}
\]
Collecting this together, we can rewrite the $\cG$-fixed points functor as 
\[
\QCoh(B_{/S}\cG)\xrightarrow{(-)^{\cG}}\Mod_{\oplus_{n\geq 0}\,\cL^\vee[2]^{\otimes n}}(\QCoh(S))
\]
\begin{definition}
    Let $\cF$ be an object of $\QCoh(B_{/S}\cG)$. We define the \emph{Tate construction} of $\cF$ with respect to the relative $\cG$-action as 
    \[
    \cF^{t\cG}\coloneq\cF^{\cG}\otimes_{\oplus_{n\geq 0}\,\cL^\vee[2]^{\otimes n}}\left(\oplus_{n\in\bZ}\,\cL^\vee[2]^{\otimes n}\right)
    \]
\end{definition}

We are mostly interested in objects of $\QCoh(B_{/S}\cG)$ coming from geometry. The following ones are the most relevant examples for this paper.
\begin{definition}
    Let $\widehat{\cG}\coloneq B_{/S}\widehat{L}$ be a $B\widehat{\bG}_a$-torsor over $S$, and let $X$ be a stack over $S$. The \emph{$\widehat{\cG}$-twisted shifted tangent bundle} of $X$ is the relative mapping stack
    \[
    T_{\widehat{\cG},X}[-1]\coloneq\underline{\mathrm{Map}}_{/S}(\widehat{\cG},X)\in\dSt_{/S}
    \]
    Let $\cG\coloneq B_{/S}L$ be a $B\bG_a$-torsor over $S$, and let $X$ be a stack over $S$. The \emph{$\cG$-twisted unipotent loop space} of $X$ is the relative mapping stack
    \[
    \cL^u_\cG X\coloneq\underline{\mathrm{Map}}_{/S}(\cG,X)\in\dSt_{/S}
    \]
\end{definition}
\begin{warning}
    The notation $\widehat{\cG}$ is just meant to stress that $\widehat{\cG}$ is a torsor for the group $B\widehat{\bG}_a$. 
\end{warning}


\begin{example}
    Let $\cM_{fg}$ be the moduli stack of (one-dimensional, smooth, abelian) formal groups and $\omega$ be the sheaf of dual Lie algebras, whose fiber over a formal group $\bG$ is $\mathrm{Lie}(\bG)^\vee$. We can consider the $B\widehat{\bG}_a$-torsor 
    \[\widehat{\cG}\coloneq B_{/\cM_{fg}}\widehat{\mathrm{Tot}(\omega^\vee)}
    \]
    where the completion happens at the zero section. We have then, for a stack $X$ over $\cM_{fg}$,
    \[T_{\widehat{\cG}}X[-1]\coloneq\underline{\mathrm{Map}}_{/\cM_{fg}}(B_{/\cM_{fg}}\widehat{\mathrm{Tot}(\omega^\vee)},X)
    \]
\end{example}
Given a line bundle $\cL$ on $S$ with total space $L$, we an form a $B\widehat{\bG}_a$-torsor $\widehat{\cG}\coloneq B_{/S}\widehat{L}$ and a $B\bG_a$-torsor $\cG\coloneq B_{/S}L$ over $S$. The $\widehat{\cG}$-twisted shifted tangent bundle of $X$ naturally carries an action of $\widehat{\cG}$ relative to $S$, while the $\cG$-twisted unipotent loop space of $X$ has a relative action of $\cG$. The relative global sections of both stacks will naturally be twisted mixed complexes on the base, as a consequence of the discussion in \cite[Section 3.3]{BenZviNadler2012}.

Passing from Hochschild homology to periodic cyclic homology requires on to take a Tate construction, which in turn requires an action relative to a base of a group whose affinization is the classifying stack of a line bundle. In our setting, our approach to constructing the action and the group itself requires considering shifted Cartier duality: the group in question, for Hochschild homology associated to a curve $C$ over a base $S$, will be the shifted Cartier dual of its relative Jacobian.

\subsection{Shifted Cartier duality and the additive group}\label{subsection:hTopology}
\begin{warning}
The additive group $\bG_a$ has some pathological behavior: over a general base $S$, and in particular over fields of characteristic 0, one has that the Ext sheaf $\underline{\mathrm{Ext}}^1_{S}(\bG_a,\bG_m)$ need not vanish, which implies that the 1-shifted Cartier dual of $\bG_a$ need not be $B\widehat{\bG}_a$ \cite[Corollary 4.1.6, Example 4.3.1]{ArinkinMundinger}. 
A solution to this problem comes from considering the h-topology: by \cite[Theorem 4.3.10]{ArinkinMundinger}, $\bG_a^\cd\simeq B^h\widehat{\bG}_a$, where $B^h\widehat{\bG}_a$ is the sheafification of $B\widehat{\bG}_a$ with respect to the h-topology. Since the h-topology is not subcanonical, we will actually work with the \emph{derived} h-topology, which is subcanonical (Proposition \ref{prop:sheaves}, item (1)). This option was suggested to us by Gabriel Ribeiro and Andy Jiang. In this paper we focus on shifted Cartier duality for $\bG_a$.
\end{warning}
Our goal is to identify the shifted Cartier dual of $\bG_a$ with the sheafification of $B\widehat{\bG}_a$ with respect to the derived h-topology. This requires a few steps, and rests on results of Arinkin--Mundinger \cite{ArinkinMundinger}, who prove the aforementioned identification in the non-derived h-topology context, and Theorem \ref{thm:RibeiroRosengartenC}. 

First we need to prove that the shifted Cartier dual of $\bG_a$ is a classifying stack in the derived h-topology. This requires some relatively standard arguments that we report for completeness.
The first step is identifying that in an topos of sheaves with respect to a topology $\tau$ an object carrying a locally surjective map from the terminal object is a classifying sheaf.
\begin{proposition}\label{prop:key}
Let $X$ be a pointed $\tau$-sheaf whose base point $u$ is $\tau$-locally surjective. Then $u$ is an effective epimorphism in $\Shv_\tau$, and the canonical map
$$
(\Bpre\Omega X)^\tau=(\colim_{\Delta^{\mathrm{op}}}\Cech_\bullet(u))^\tau\longrightarrow X
$$
is an equivalence. Here $\Omega X$ carries the group structure given by the \v{C}ech nerve $\Cech_\bullet(u)$, which is a group object of $\PSt$ with underlying object $\Omega X$ \cite[Proposition 6.1.2.11, Definition 7.2.2.1]{HTT}.
\end{proposition}

\begin{proof}
The \v{C}ech nerve $\Cech_\bullet(u)$ is a limit diagram, so it is the same whether computed in $\Shv_\tau$ or in $\PSt$. Colimits in $\Shv_\tau$ are $\tau$-sheafifications $(-)^\tau$ of colimits in $\PSt$.

In the topos $\Shv_\tau$, factor $u$ as an effective epimorphism $\ast\to X'$ followed by a monomorphism $j\colon X'\to X$ \cite[Example 5.2.8.16]{HTT}. Since $j$ is a monomorphism, $\Cech_\bullet(\ast\to X')\simeq\Cech_\bullet(u)$. By definition of effective epimorphism \cite[Definition 6.2.3.1]{HTT} (groupoids are effective in an topos, \cite[Theorem 6.1.0.6]{HTT}),
\[
X'\simeq\colim\Cech_\bullet(u)=(\Bpre\Omega X)^\tau \in \Shv_\tau.
\]
It remains to show that $j$ is an equivalence. The inclusion $\Shv_\tau\subseteq\PSt$ preserves limits, hence monomorphisms. So for each $A$, $X'(A)\to X(A)$ is a monomorphism of spaces, i.e.\ the inclusion of a union of path components. Let $x\in X(A)$, and choose a $\tau$-cover $f\colon A\to B$ with $x|_B\coloneqq f^\ast x\simeq u_B$. Then $x|_B\in X'(B)$, so all components of the image of $x$ in $\Tot X(B^\bullet)$ lie in $X'$, being restrictions of $x|_B$. Since $X'$ and $X$ are $\tau$-sheaves, $x\in\Tot X'(B^\bullet)=X'(A)$. Hence $j$ is an equivalence, and $u$ is an effective epimorphism.
\end{proof}
Before showing that $\bG_a^\cd$ has a locally surjective map from the terminal object in the derived h-topology, we identify its based loop space. Let $\bG_A^\mathrm{D}\coloneqq\mathrm{Hom}_{\bZ}(\bG_a,\bG_m)$ be the (unshifted) Cartier dual of $\bG_a$. We also denote by $\cG$ the category of commutative group stacks, and by $U\colon\cG\to \PSt$ the forgetful functor to prestacks.
\begin{proposition}\label{prop:loops}
There is an equivalence of group prestacks $\Omega^{\cG}\bG_a^\cd\simeq\bG_a^\mathrm{D}$, where $\Omega^\cG X=0\times_X0$ is computed in the category $\cG$. Moreover, the simplicial group object $\Cech_\bullet(0\to U\bG_a^\cd)$ of $\PSt$ is $U$ applied to the bar construction of $\bG_a^\mathrm{D}$ with its given group structure, i.e. $\Cech_\bullet(0\to U\bG_a^\cd)\simeq\Barc_\bullet(\hGa)$.
\end{proposition}

\begin{proof}
\emph{Underlying objects.} $\uHom_{\mathrm{grp}}(\Ga,-)\colon\cG\to\cG$ is a right adjoint, so it preserves limits:
\[
\Gav=\uHom_{\mathrm{grp}}(\Ga,0\times_{B\bG_m}0)\simeq0\times_{\GaD}0=\Omega^\cG\GaD.
\]
\emph{Group structures.} Form the \v{C}ech nerve of $0\to\GaD$ in $\cG$. It is a group object of $\cG$ with underlying object $\Omega^\cG\GaD$. Since $U$ preserves limits and $U(0)=\ast$, applying $U$ gives $\Cech_\bullet(0\to U\GaD)$. Group objects in $\cG$ are unique:
\[
\mathrm{Grp}(\cG)=\Fun\bigl(\CAlg_k,\mathrm{Grp}_{\mathbb{E}_1}(\mathrm{Grp}_{\mathbb{E}_\infty}(\mathcal S))\bigr)\simeq\Fun\bigl(\CAlg_k,\mathrm{Grp}_{\mathbb{E}_\infty}(\mathcal{S})\bigr)=\cG,
\]
by Dunn additivity $\mathbb{E}_1\otimes\mathbb{E}_\infty\simeq\mathbb{E}_\infty$ \cite[Thm. 5.1.2.2]{HA}. Under this equivalence an object of $\cG$ corresponds to the group object whose multiplication is its own $\mathbb{E}_\infty$-multiplication. Therefore the \v{C}ech group structure on $\Omega^\cG\GaD$ is the one of $\Gav$, and applying $U$ gives the claim.
\end{proof}

The next step is observing that the unit $0\to\bG_a^\cd$ of $\bG_a^\cd$ is locally surjective with respect to the derived h-topology. Showing that it is locally surjective in the standard h-topology is \cite[Theorem 4.3.10]{ArinkinMundinger}.
This requires a few steps.
The first item in the next lemma is \cite[Proposition 4.1.5]{ArinkinMundinger}.

\begin{lemma}\label{lem:ext}
Let $A$ be an underived $k$-algebra.
\begin{enumerate}
    \item $\pi_0\GaD(A)\simeq\mathrm{Ext}^1(\Ga,\Gm)(A)$, the group of isomorphism classes of extensions $0\to\Gm\to E\to\Ga\to0$ of commutative affine group schemes\footnote{A priori, this is an extension of sheaves of abelian groups. They are always representable.} over $A$. The class of $x$ is $E_x:=\fib(x\colon\Ga\to B\bG_m^{\Spec A})$, to be viewed as a $\Gm$-torsor.
    \item If $A\to B$ is a map of classical rings and $E_x\otimes_AB$ splits, then $x|_B\simeq0$.
\end{enumerate}
\end{lemma}
\begin{proof}
As the first item of this Lemma is \cite[Proposition 4.1.5]{ArinkinMundinger}, we prove just the second item.
A splitting is a group map $\sigma\colon\Ga\to E_x\otimes_AB$ with $p\sigma\simeq\mathrm{id}$, where $p\colon E_x\to\Ga$. Since $x\circ p$ is canonically null, $x|_B\simeq x|_B\circ p\circ\sigma\simeq0$.
\end{proof}
The following proposition is an intermediate step where one works at the underived level. The first part of the proof (called Step 1 below) also follows from work of Arinkin--Mundinger \cite[Theorem 4.3.10]{ArinkinMundinger} in the case of the additive group in characteristic 0. We give an alternative proof based on work of Ribeiro--Rosengarten \cite[Theorem C]{RibeiroRosengarten}.
\begin{proposition}\label{prop:classical}
For every classical $k$-algebra $A$ and every $x\in\GaD(A)$ there is an h-cover $f\colon A\to B$ of classical rings such that $x|_B\coloneqq f^\ast x\simeq0$.
\end{proposition}
\begin{proof}
\emph{Step 1:} We will first prove that there is a map $A\to B$ such that $x|_B\simeq 0$.
Consider the map
$$
A\to A_{red} \to (A_{red})^{sn},
$$
from $A$ to the seminormalization of its reduction, factoring through the reduction itself. 
Our goal is to show that we can take $B=(A_{red})^{sn}$. 
Applying \cite[Theorem C]{RibeiroRosengarten}, one has
\[
\underline{\operatorname{Ext}}^1(\bG_a, \bG_m) ((A_{red})^{sn}) \simeq 0,
\]
thus $x|_B\simeq 0$. 

\emph{Step 2:} 
The next step is proving that the vanishing of the extension sheaf holds over a smaller ring than the seminormalization as well.
Write the seminormalization
\[
(A_{red})^{sn}\simeq\colim A_i
\]
as a filtered colimit of finitely presented $A$-algebras. There is a natural factorizations 
\[
A\to A_j\to (A_{red})^{sn}
\]
We want to show that the extension $E_x$ splits over some $A_j$ as well.
To do so, observe that the extension $E_x$ associated to the point $x\in\bG_a^\cd(A)$ splits over $(A_{red})^{sn}$, and call $\sigma$ the splitting section. By \cite[Tag 01ZM]{StacksProject}, the splitting section descends to some $A_j$. 

\emph{Step 3:} We need to prove that the map $A\to A_j$ is a h-cover. 
As $A_j$ is a finitely presented $A$-algebra, it is enough to show it is a v-cover. First, consider
\[
A\to A_{red}
\]
This map is a v-cover by definition because maps to valuation rings factor through the reduction since every valuation ring is an integral domain by definition, and in particular they are reduced.

We now consider 
\[
A_{red}\to (A_{red})^{sn}
\]
The map from a ring to its seminormalization is always a v-cover. Indeed, it is a universal homeomorphism on Zariski spectra (\cite[Tag 0EUS]{StacksProject}), so it is integral, universally injective and universally surjective (\cite[Tag 04DF]{StacksProject}). By \cite[Tag 0ETN]{StacksProject}, this implies that is is a v-cover if and only if for any other scheme $Z$ mapping to $\Spec A$ and a specialization of points on $Z$, there exists a lift of this specialization to the fiber product $Z\times_{\Spec A}\Spec (A_{red}^{sn})$. But integral implies universally closed (\cite[Tag 01WM]{StacksProject}), thus the base change to $Z$ is a surjective closed map. To conclude, use \cite[Tag 0066]{StacksProject} to lift specializations of points along closed maps (surjectivity implies we can lift any specialization).
\end{proof}

The following proposition upgrades Proposition \ref{prop:classical} to derived rings.

\begin{proposition}\label{prop:derived}
For every $R\in\CAlg^{cn}_k$ and $x\in\GaD(R)$ there is an h-cover $R\to R'$ with $x|_{R'}\simeq0$.
\end{proposition}

\begin{proof}
By Proposition \ref{prop:classical} applied to $x|_{H^0R}$, there is a classical h-cover $H^0 R\to B_0$ with $x|_{B_0}\simeq0$. By Lemma \ref{lem:covers}(c), it lifts to an h-cover $R\to R'$ with $H^0R'=B_0$. Our goal is to show that for every $R\in\CAlg^{cn}_k$, the map $\pi_0\GaD(R)\to \pi_0\GaD(H^0R)$ is injective, therefore, $(x|_{R'})|_{H^0R'}=x|_{B_0}\simeq0$ implies $x|_{R'}\simeq0$. 
This is done in a few steps. By Proposition \ref{prop:shifteddalHSheaf}, $\bG_a^\cd$ is nilcomplete, so we are reduced to work with Postnikov truncations of $R$. 
We have natural maps
\[
\bG_a^\cd(\tau^{\geqslant -n}R)\to\bG_a^\cd(H^0(R))
\]
for various values of $n$, whose limit over $n$ is the natural map
\begin{equation}\label{eq:gadualnilcompleteness}
    \bG_a^\cd(R)\to\bG_a^\cd(H^0(R))
\end{equation}
we are interested in proving is an injection on $\pi_0$. Since a limit of injections is an injection, we prove injectivity for the truncated maps.
We consider
\[
\bG_a^\cd(\tau^{\geqslant -n}R)\to\bG_a^\cd(H^0(R))
\]
\[
\bG_a^\cd(\tau^{\geqslant -n+1}R)\to\bG_a^\cd(H^0(R))
\]
There is a natural map between the fibers of the two maps above, induced by the map $\tau^{\geqslant -n}R\to\tau^{\geqslant -n+1}R$. We consider its fiber:
\[
F\to\mathrm{fib}\left (\bG_a^\cd(\tau^{\geqslant -n}R)\to\bG_a^\cd(H^0(R))\right )
\to\mathrm{fib}\left (\bG_a^\cd(\tau^{\geqslant -n+1}R)\to\bG_a^\cd(H^0(R))\right )
 \]
Using the long exact sequence induced in cohomology by the above fiber sequence, if we are able to prove that the cohomology of $F$ vanishes in degree 1, this will allow us to prove that the maps \ref{eq:gadualnilcompleteness} are injective by induction, starting from $n=0$. But the fiber $F$ is just the fiber of the map 
\[
\bG_a^\cd(\tau^{\geqslant -n}R)\to\bG_a^\cd(\tau^{\geqslant -n+1}R)
\]
By \cite[Remark 7.4.1.29]{HA}, using that $\bG_a^\vee$ is infinitesimally cohesive by Proposition \ref{prop:shifteddalHSheaf}, this fiber is a cohomological shift of $H^n(R)[n+1]$. This follows from computing the fiber of 
\[
\widehat{\bG}_a(\tau^{\geqslant -n}R)\to\widehat{\bG}_a(\tau^{\geqslant -n+1} R)
\]
and applying Proposition \ref{prop:loops}, after recalling that, over $k$, $\bG_a^\mathrm{D}\simeq\widehat{\bG}_a$.
\end{proof}
This implies that the unit $0\to\bG_a^\cd$ is an effective epimorphism in the category of sheaves with respect to the derived h-topology, thus 
\[
\bG_a^\cd\simeq B^h\widehat{\bG}_a
\]
and the global functions are identified: $\cO(\bG_a^\cd)\simeq\cO(B^h\widehat{\bG}_a)$.
This has important consequences, as it allows us to corepresent the shifted tangent bundle of a locally noetherian derived stack as a mapping stack from $\bG_a^\cd$.
\begin{lemma}
    Let $B\widehat{\bG}_a$ be the classifying stack of $\widehat{\bG}_a$ (relative to the étale topology), and let $B^h\widehat{\bG}_a$ be its sheafification with respect to the derived h-topology. For a locally noetherian derived stack $\cX$ with affine diagonal over $k$, there is an equivalence of mapping stacks
    \[
    \underline{\mathrm{Map}}_{Sh(\dAff,h)}(B^h\widehat{\bG}_a,\cX)\to\underline{\mathrm{Map}}_{Sh(\dAff,et)}(B\widehat{\bG}_a,\cX)
    \]    
\end{lemma}
\begin{proof}
    By \cite[Proposition 3.3.6]{Halpern-Leistner_Preygel_2023}, $\cX$ is a sheaf with respect to the derived h-topology. In particular, by Proposition \ref{prop:sheaves} item (3), one has that $\cX^{\Spec R}$ is still a h-sheaf for any $R\in\CAlg_k$. 
    The natural map induced by the unit of the h-sheafification functor
    \[
    B\widehat{\bG}_a\to B^h\widehat{\bG}_a
    \]
    induces a comparison map of mapping stacks
    \[
    \underline{\mathrm{Map}}_{Sh(\dAff,h)}(B^h\widehat{\bG}_a,\cX)\to\underline{\mathrm{Map}}_{Sh(\dAff,et)}(B\widehat{\bG}_a,\cX)
    \]
    Checking this map is an equivalence amounts to checking it induces an equivalence sections-wise. Let $R\in\CAlg_k$, taking sections on $R$ gives the map of spaces
    \[\mathrm{Map}_{Sh(\dAff,h)}(B^h\widehat{\bG}_a\times\Spec R,\cX)\to\mathrm{Map}_{Sh(\dAff,et)}(B\widehat{\bG}_a\times \Spec R,\cX)
    \]
    By adjunction, these correspond to
    \[
    \mathrm{Map}_{Sh(\dAff,h)}(B^h\widehat{\bG}_a,\cX^{\Spec R})\to\mathrm{Map}_{Sh(\dAff,et)}(B\widehat{\bG}_a,\cX^{\Spec R})
    \]
    Since $\cX^{\Spec R}$ is a h-sheaf, the adjunction induced by h-sheafification implies that this map is an equivalence.
\end{proof}
In particular, for a quotient stack $X/T$ of a variety over $k$ by a torus, we have 
\[
T_{X/T}[-1]\simeq\underline{\mathrm{Map}}(B\widehat{\bG}_a,X/T)\simeq\underline{\mathrm{Map}}_{Sh(\dAff,h)}(\bG_a^\cd,X/T)
\]
thus the shifted tangent bundle (of a locally noetherian stack with affine diagonal) can be expressed as a mapping stack from the shifted Cartier dual of $\bG_a$.

\subsubsection{Relative shifted Cartier duality}
\label{subsubsection:relativeCD}
In order to construct an action of the group relevant for the Tate construction, we will need to replace a curve by the shifted Cartier dual of its relative Jacobian if the curve is not smooth. This will make the action evident. We will first define shifted Cartier duality in the context relevant to us. For the rest of this section we work relative to a field $k$ of characteristic 0.
\begin{definition}
    Let $G$ be a commutative group stack over a base stack $S$ over a field of characteristic zero.
    The \emph{shifted Cartier dual} of $G$ is the internal hom in the category of group stacks over $S$ from $G$ to $B\bG_m\times S$, i.e.
    \[
        G^{\cd} \coloneqq \underline{\mathrm{Hom}}_{\bZ /S}(G,B\bG_m\times S)
    \]
\end{definition}
    We only need to consider commutative group 1-stacks in this paper. In particular, we can view any such object as a two-term complex of sheaves of abelian groups over $S$ through the Dold-Kan correspondence \cite[Section 4.1]{ArinkinMundinger}. 

\begin{example}\label{example:mapptoPico}
    Let $E$ be an elliptic curve over $S$. Then there is a natural isomorphism
    \[
    E\simeq\mathrm{Pic}^0(E/S)^\cd
    \]
    induced by the Poincaré bundle
    \[
    E\times_S\mathrm{Pic}^0(E/S)\to B\bG_m\times S
    \]
    If we replace $E$ by a Weierstrass cubic $C$, there is still a natural map
    \[
    C\to\mathrm{Pic}^0(C/S)^\cd
    \]    
    induced by the Poincaré bundle, but it will not be an isomorphism if $C$ has nodal or cuspidal fibers. 
\end{example}

\subsection{Periodic cyclic homology theories from cubic curves}\label{subsection:HPC}
Passing from the non relative setting to the relative setting is straightforward after definition \ref{def:spaceRelMapo} and a lot of the properties that we are interested on relying on checking fiberwise the property. The main tool we will use to reduced some relative constructions to their fibers is Theorem \ref{thm:TTT+}.

An obvious consequence of faithfully flat descent is
\begin{lemma}\label{lem:faithfulflat}
    Let $A\to B$ be a faithfully flat map 
    (\cite[Definition 7.2.2.11]{HA}) of connective $k$-algebras and $M\in \Mod_A$, then tensoring $C \otimes_A -$ is conservative.
\end{lemma}

\begin{proposition}\label{pro:derivedNakajama}
    Let $A$ be a connective and eventually coconnective $k$-algebra with $\pi^0(A)$ noetherian. If $M\in \Mod_A$ satisfies $M\otimes_A \kappa(\mathfrak{p}) \simeq 0$ for every prime $\mathfrak{p} \subseteq H^0(A)$, then $M\simeq 0$.
\end{proposition}

\begin{proof}
    Set $M^0 := M \otimes_A  H^0(A) \in \Mod_{H^0(A)}$. Notice that for every prime $\mathfrak{p}\subseteq  H^0(A)$ we have
    $$
    M^0  \otimes_{ H^0(A)} \kappa(\mathfrak{p}) \simeq M \otimes_A \kappa(\mathfrak{p}) \simeq 0,
    $$
    then $M^0 \simeq 0$ by \cite[Lemma 2.12]{NEEMAN92}. By \cite[Lemma 7.1.1.13]{HA} every discrete $A$-module $N$ is restricted from an $ H^0(A)$-modules, therefore $M\otimes_A N \simeq M^0 \otimes_{ H^0(A)} N \simeq 0$. Since $A$ is eventually coconnective, take $l$ such that $ H^{-l'}(A)=0$ for any $l' > l$. The Postnikov fiber sequences
    $$
    \tau^{\leq-m-1}A \to \tau^{\leq -m} A \to  H^{-m}(A)[m]
    $$
    exibit $A$ as a finite iterated extension of discrete modules $H^{-m}(A)$ for $0\leq m \leq l$. Finally, tensoring with $M$ is t-exact. 
\end{proof}

\begin{theorem}\label{thm:TTT+}
    Let $\cX$ be a geometric stack that admits an smooth atlas $\bigsqcup_{\alpha} \Spec A_{\alpha} \to \cX$ such that for each $A_{\alpha}$, $ H^0(A_{\alpha})$ is noetherian and $ H^m(A_{\alpha})= 0$ for $m<<0$. Let $\cF \in \QCoh(\cX)$. Then $\cF \simeq 0$ if and only if $x^*\cF \simeq 0$ for any geometric point $x: \Spec K \to \cX$.
\end{theorem}
\begin{proof}
    The first implication is obvious. Assume that for any geometric point $x: \Spec K \to \cX$ we have $x^* \cF \simeq 0$. Choose an atlas $u: \bigsqcup_{\alpha} \Spec A_{\alpha} \to \cX$ with $ H^0(A_{\alpha})$ noetherian and $ H^m(A_{\alpha})= 0$ for $m<<0$.
    For each prime $\mathfrak p\subset R_\alpha$, the composite $x\colon\Spec\kappa(\mathfrak p)\to\Spec A_\alpha\to\cX$ is a field-valued point, and
    $$
    M_\alpha\otimes_{A_\alpha}\kappa(\mathfrak p)\simeq x^*\mathcal{F} \simeq 0 .
    $$
    By Proposition \ref{pro:derivedNakajama}, $M_\alpha\simeq0$ for all $\alpha$, and $\mathcal{F} \simeq0$.
    This proves the version with only the atlas points. For algebraically closed fields, note that if $K\subseteq\bar K$ then $x^*\mathcal{F} \otimes_K\bar K$ is the pullback to $\Spec\bar K$, and $-\otimes_K\bar K$ is conservative (Lemma \ref{lem:faithfulflat}).
\end{proof}

The stack 
\[
\underline{\mathrm{Map}}^0_{S}(\mathrm{Pic}^0(C/S)^\cd,\cX)
\]
has an action over $S$ of the group 
\[\pi:\mathrm{Pic}^0(C/S)^\cd\to S\] 
Our goal is to show that this induces the structure of a twisted mixed complex on the functions of the mapping stack relatively over $S$. This is done in two steps. The first of the two is a proof of Conjecture 3.11 of \cite{ScherotzkeSibillaTomasini2025} in the characteristic 0 setting.
\begin{lemma}\label{lemma:Picdualaff}
Let $\pi:C\to S$ be a curve over a stack $S$ satisfying the assumptions of Theorem \ref{thm:TTT+}. The natural map
\[
C\to \mathrm{Pic}^0(C/S)^\cd
\]
induces an equivalence of functions relative to $S$
\[
    \pi_\ast\cO_{\mathrm{Pic}^0(C/S)^\cd}\simeq\pi_\ast\cO_{C}
    \]
    (we call all structure maps $\pi$ for simplicity of notation).
\end{lemma}
\begin{proof}
    Let us define 
    \[
    S_{ell}\coloneqq S\times_{\cM_{cub}}\cM_{ell}
    \]
    \[
    S_\Delta\coloneqq S\times_{\cM_{cub}}\left(\{\Delta=0\}/\bG_m\right)
    \]
    and the open and respectively closed immersions 
    \[
    i:S_{ell}\to S
    \]
    \[
    j:S_\Delta\to S
    \]
    The natural map $C\to \mathrm{Pic}^0(C/S)^\cd$ induces a comparison morphism
    \[
    \alpha:\pi_\ast\cO_{\mathrm{Pic}^0(C/S)^\cd}\to\pi_\ast\cO_{C}
    \]
    in $\QCoh(S)$. By Theorem \ref{thm:TTT+}, checking that $\alpha$ is an equivalence amounts to checking that both $i^\ast\alpha$ and $j^\ast\alpha$ are equivalences after restricting to all geometric points of $S_{ell}$ and $S_\Delta$ respectively. Over $S_{ell}$, the curve $C_{ell}\coloneqq C\times_{S}S_{ell}$ is smooth and the dual of the Picard is isomorphic to $C_{ell}$ itself. 
    It still remains to be proven that $x^\ast j^\ast \alpha$ is an equivalence for all geometric points $x$ of $S_\Delta$. 
    Every such point $x$ will correspond to a curve $C_x$ which is either nodal or cuspidal. Say $C_x$ is nodal first. In that case the map $\alpha$ restricted to $x$ becomes
    \[
        x^\ast\alpha:x^\ast\pi_\ast\cO_{\mathrm{Pic}^0(C/S)^\cd}\to x^\ast \pi_\ast\cO_{C}
    \]
    which after base-change becomes
    \[
    x^\ast\alpha:\cO(S^1)\to\cO(C_x)
    \]
    which is an equivalence (see for example \cite[Proposition 2.13]{ScherotzkeSibillaTomasini2025}).
    Similarly, if $C_x$ is cuspidal, after base-change the map becomes
    \[
    x^\ast\alpha:\cO(B\widehat{\bG}_a)\simeq\cO(B\bG_a)\to\cO(C_x)
    \]
    which is equivalence (see again for example \cite[Proposition 2.13]{ScherotzkeSibillaTomasini2025}).
\end{proof}

\begin{lemma}\label{lemma:relativeBBL}
    Let $S$ be a perfect stack and $C$ be a curve over $S$. Then 
    \[
    \QCoh(B_{/S}\mathrm{Pic}^0(C/S)^\cd)\simeq\mathrm{coMod}_{\pi_\ast\cO_{\mathrm{Pic}^0(C/S)^\cd}}(\QCoh(S))
    \]
\end{lemma}
\begin{proof}
    By adapting the discussion in \cite[Section 3.3]{BenZviNadler2012} to the relative setting, we need to show that the group 
    \[
    \pi:\mathrm{Pic}^0(C/S)^\cd\to S
    \]
    is relatively functionally compact over $S$: in other words, that the pushforward $\pi_\ast\cO_{\mathrm{Pic}^0(C/S)^\cd}$ is a compact object in $\QCoh(S)$, i.e.
    \[
    \pi_\ast\cO_{\mathrm{Pic}^0(C/S)^\cd}\in\QCoh(S)^{\mathrm{cpt}}
    \]
    This is the requirement needed to run the comonadic incarnation of the Barr--Beck--Lurie theorem. 

    Our assumption that $S$ is perfect implies that 
    \[
    \QCoh(S)^{\mathrm{cpt}}\simeq\Perf(S)
    \]
    and thus we are reduced to proving that $\pi_\ast\cO_{\mathrm{Pic}^0(C/S)^\cd}\in\Perf(S)$. To do so, we apply Lemma \ref{lemma:Picdualaff}: the natural map $C\to\mathrm{Pic}^0(C/S)^\cd$ induces an equivalence at the level of functions relative to $S$
    \[
    \pi_\ast\cO_{\mathrm{Pic}^0(C/S)^\cd}\simeq\pi_\ast\cO_{C}\simeq\pi_\ast\cO_{\mathrm{Aff}_{/S}(C)}
    \]
    where we abuse notation and call $\pi$ all structure maps over $S$.
    Finally, recall that $C\to S$ is projective, as it is a curve. In particular, pushforward along the structure map $\pi :C\to S$ preserves perfect complexes, and thus $\pi_\ast\cO_{\mathrm{Pic}^0(C/S)^\cd}$ is perfect.
\end{proof}

The statement of Lemma \ref{lemma:Picdualaff} directly implies that 
\[
\mathrm{Aff}_{/S}(C)\simeq\mathrm{Aff}_{/S}(\mathrm{Pic}^0(C/S)^\cd)
\]
In particular, this induces a group structure on $\mathrm{Aff}_{/S}(C)$ by transporting the group structure from the affinization of the dual of the Picard of $C$. This is a group as the affinization functor is monoidal on relatively functionally compact stacks (proving $\mathrm{Pic}^0(C/S)^\cd$ is relatively functionally compact is a key step in the proof of Lemma \ref{lemma:relativeBBL}).
The same proof of Lemma \ref{lemma:relativeBBL} applies to the relative affinization $\mathrm{Aff}_{/S}(C)$, yielding an equivalence
    \[
    \QCoh(B_{/S}\mathrm{Aff}_{/S}(C))\simeq\mathrm{coMod}_{\pi_\ast\cO_{\mathrm{Aff}_{/S}(C)}}(\QCoh(S))\simeq\QCoh(B_{/S}\mathrm{Pic}^0(C/S)^\cd)
    \]
Finally, Serre duality implies an isomorphism of stacks coaffine over $S$
\[
\mathrm{Aff}_{/S}(C)\simeq B_{/S}\mathrm{Tot}\,\omega_C^\vee
\]
for the dualizing line bundle $\omega_C$ over $S$. Moreover, the isomorphism above respects the group structures, as the space of group structures on $B_{/S}\mathrm{Tot}\,\omega_C^\vee$ is contractible (see \cite{FPSS_2}).

Hence, for a stack over $S$ with an action of $\mathrm{Pic}^0(C/S)^\cd$, the structure sheaf pushed-forward to $S$ will be an object of 
\[
\QCoh(B_{/S}\mathrm{Pic}^0(C/S)^\cd)\simeq\QCoh(B_{/S}B_{/S}\mathrm{Tot}\,\omega_C^\vee)
\]
and thus it will be possible to apply the Tate construction to it as explained in Section \ref{subsection:relativeTateConstruction}.

For a torus $T$ of rank $n$, the coarse moduli space of $T$-bundles on $C$ is called $\mathrm{Pic}^0(C/S)_T$ and is (noncanonically, up to a choice of isomorphism $T\simeq \bG_m^n$) isomorphic to the $n$-fold fiber product over $S$ of the Jacobian $\mathrm{Pic}^0(C/S)$ of $C$ with itself. 
For a variety $X$ with an action of $T$, there are natural maps
\[
    \underline{\mathrm{Map}}^0_{/S}(C,X/T\times S)\xrightarrow{p} \mathrm{Pic}^0(C/S)_T\simeq \mathrm{Pic}^0(C/S)\times_{S}\dots\times_{S}\mathrm{Pic}^0(C/S)\xrightarrow{\pi} S
\]
Moreover, the natural map of Example \ref{example:mapptoPico} provides a comparison morphism
\[
\underline{\mathrm{Map}}^0_{/S}(\mathrm{Pic}^0(C/S)^\cd,X/T\times S)\to\underline{\mathrm{Map}}^0_{/S}(C,X/T\times S)
\]
\begin{corollary}\label{cor:equivalenceof Os}
    Let $X$ be a smooth quasi-projective variety and $T$ a torus acting on it.
    The comparison morphism 
    \[
        \underline{\mathrm{Map}}^0_{/S}(\mathrm{Pic}^0(C/S)^\cd,X/T\times S)\to\underline{\mathrm{Map}}^0_{/S}(C,X/T\times S)
    \]
    induces an equivalence of quasi-coherent sheaves on $\mathrm{Pic}^0_T(C/S)$
\[
\cHH_{C}(X/T)\simeq p_\ast\cO_{\underline{\mathrm{Map}}^0_{/S}(\mathrm{Pic}^0(C/S)^\cd,X/T\times S)}
\]
\end{corollary}
\begin{proof}
    This is an immediate corollary of Theorem \ref{thm:TTT+}. 
    The comparison morphism at the level of stacks induces a map 
    \[
    \cHH_{C}(X/T)\to p_\ast\cO_{\underline{\mathrm{Map}}^0_{/S}(\mathrm{Pic}^0(C/S)^\cd,X/T\times S)}
    \]
    and all we are required to do is check that it induces an isomorphism on all geometric fibers. This is a consequence of base-change formulas of \cite[Proposition 3.21]{BZFN} for quasi-projective $X$.  Let $\overline{x}:\Spec k\to \mathrm{Pic}^0(C/S)_T$ be a geometric point of $\mathrm{Pic}^0(C/S)_T$. This point is given equivalently by this procedure: pick a geometric point $x:\Spec k\to S$ in the base, corresponding to a curve $C_x$ over $k$, and then choose a lift to $\mathrm{Pic}^0(C_x)_T$. 
    Computing the geometric fibers of the map
    \[
    \cHH_{C}(X/T)\to p_\ast\cO_{\underline{\mathrm{Map}}^0_{/S}(\mathrm{Pic}^0(C/S)^\cd,X/T\times S)}
    \]
    can be done in two steps: first, one pulls back to $\mathrm{Pic}^0(C_x)_T$, and then to the point $\overline{x}$. Those pullbacks can be computed via \cite[Proposition 3.21]{BZFN}.
    
    Assume first that $C_x$ is an elliptic curve. In this case, the pullback to $\mathrm{Pic}^0(C_x)_T$ gives, after base-change, an equivalence
    \[
    \cHH_{C_x}(X/T)\xrightarrow{\simeq} p_\ast\cO_{\underline{\mathrm{Map}}^0(\mathrm{Pic}^0(C_x)^\cd,X/T)}\simeq p_\ast\cO_{\underline{\mathrm{Map}}^0(C_x,X/T)}
    \]
    of sheaves on $\mathrm{Pic}^0(C_x)_T$, which in particular will yield an equivalence on all geometric points. 
    Assume now that that $C_x$ is nodal. In this case, base-changing to $\mathrm{Pic}^0(C_x)_T$ will give the natural map
    \[
    \cHH_{C_x}(X/T)\to p_\ast\cO_{\underline{\mathrm{Map}}^0(\mathrm{Pic}^0(C_x)^\cd,X/T)}\simeq p_\ast\cO_{\cL(X/T)}
    \]
    This map is also an equivalence, thanks to Theorem \ref{thm:Map0nodeloop}, and thus induces equivalences on all geometric points. Finally, if $C_x$ is cuspidal, the argument is identical to the nodal case, except that one replaces the loop space $\cL(X/T)$ with the shifted tangent bundle $T_{X/T}[-1]$.
\end{proof}
The most relevant consequence of Corollary \ref{cor:equivalenceof Os} is that the $C$-Hochschild homology of $X/T$ receives an action of $\mathrm{Pic}^0(C/S)^\cd$. 
Moreover, the natural compatible action of the same group $\mathrm{Pic}^0(C/S)^\cd$ on $\mathrm{Pic}(\mathrm{Pic}^0(C/S)^\cd/S)\simeq\mathrm{Pic}^0(C/S)$
is trivial, as degree 0 bundles are invariant under translation (a simple generalization of \cite[Lemma 6.2]{SibillaTomasini2023}). In particular, we view the action of $\mathrm{Pic}^0(C/S)^\cd$ relative to $S$ as an action of the pullback group \[\mathrm{Pic}^0(C/S)^\cd\times_{S}\mathrm{Pic}^0(C/S)_T\]
relative to $\mathrm{Pic}^0(C/S)_T$. Applying Lemma \ref{lemma:relativeBBL} to the new base $\mathrm{Pic}^0(C/S)_T$, we have an induced action of the group $\cG_{C}\coloneqq B_{/\mathrm{Pic}^0(C/S)_T}\pi^\ast\mathrm{Tot}\,\omega_C^\vee$.
\begin{definition}\label{definition:cHP}
    Let $C$ be a curve over a base stack $S$ satisfying the assumptions of Theorem \ref{thm:TTT+}, and let $X$ be a smooth quasi-projective variety acted on by a torus $T$. The \emph{$T$-equivariant $C$-periodic cyclic homology} of $X$ is the quasi-coherent sheaf on $\mathrm{Pic}^0(C/S)_T$
    \[
    \cHP_C(X/T)\coloneqq\cHH_C(X/T)^{t\cG_{C}}=\cHH_C(X/T)^{\cG_{C}}\otimes_{\left (\oplus_{n\geq 0}\pi^\ast\omega_{C}[2]^{\otimes n}\right )} \oplus_{n\in\bZ}\pi^\ast\omega_{C}[2]^{\otimes n}.
    \]
    Let $X$ be a smooth quasi-projective variety acted on by a reductive group $G$, and let $T$ be a maximal torus of $G$ and $W$ be the Weyl group. We define \emph{$G$-equivariant $C$-periodic cyclic homology} of $X$ as 
    \[
    \cHP_C(X/G)\coloneqq\cHP_C(X/T)^W.
    \]
    as a sheaf over $\mathrm{Pic}^0(C/S)_G\coloneqq\left (\mathrm{Pic}^0(C/S)_T\right )/W$.
\end{definition}

\section{Universal families}
\label{section:universalfamilies}
In this section we apply the theory developed in Section \ref{section:families} to the case of universal families. There are three main cases that we will analyze separately: the universal family of elliptic curves, the universal family over the compactified moduli of elliptic curves, and the universal Weierstrass cubic.

\subsection{The moduli stack of elliptic curves}
In this section we consider the Deligne--Mumford stack of complex elliptic curves $\cM_{ell}$, and the universal complex elliptic curve $\cE^{un}$. We denote by $\Aff{\cE^{un}}$ the affinization of the universal elliptic curve $\cE^{un}$ relative to the base $\cM_{ell}$. In this section we work relatively to this stack.

We apply the Tate construction developed in Subsection \ref{subsection:relativeTateConstruction} to the case of the moduli stack of complex elliptic curves. Our goal is to reconstruct complexified elliptic cohomology with respect to the universal curve and complexified TMF, in the equivariant and non-equivariant settings, by specializing the constructions developed in this section.

\subsubsection{\texorpdfstring{$\mathrm{TMF}$}{TMF}-Hochschild homology}
Let $X$ be a scheme over $k$ with an action of an algebraic torus $T$. Consider the mapping stack 
$$\pi:\underline{\mathrm{Map}}^0_{/\cM_{ell}}(\cE^{un},X/T\times\cM_{ell})\to\cM_{ell}$$
relative to $\cM_{ell}$. Composition with $X/T\to BT$ induces a map
$$p:\underline{\mathrm{Map}}^0_{/\cM_{ell}}(\cE^{un},X/T\times\cM_{ell})\to\underline{\mathrm{Map}}^0_{/\cM_{ell}}(\cE^{un},BT\times\cM_{ell})\to\cE^{un}_T$$
In the above, $\cE^{un}_T$ denotes the group of homomorphisms of groups over $\cM_{ell}$ from the character lattice of $T$ to the universal curve
$$\cE^{un}_T:=\mathrm{Hom}_\bZ(X^\ast(T)\times\cM_{ell},\cE^{un})$$
which we interpret as the \emph{relative} coarse moduli space of principal $T$-bundles on the universal elliptic curve. In particular, choosing an isomorphism $T\simeq\bG_m^r$, we have an induced isomorphism between $\cE^{un}_T$ and the fiber product of $r$ copies of $\cE^{un}$ over $\cM_{ell}$.
\begin{definition}\label{definition:TMFHH}
The $\cE^{un}$-Hochschild homology of $X/T$ over $k$ is defined as the relative global sections
$$\cHH_{\cE^{un}}(X/T)=p_\ast\cO_{\underline{\mathrm{Map}}^0_{/\cM_{ell}}(\cE^{un},X\times\cM_{ell})}\in\QCoh(\cE^{un}_T)$$
If the torus $T$ is the trivial group, this reduces to
$$\cHH_{\cE^{un}}(X)=p_\ast\cO_{\underline{\mathrm{Map}}^0_{/\cM_{ell}}(\cE^{un},X\times\cM_{ell})}\in\QCoh(\cM_{ell})$$
We call
$$\mHH_{\mathrm{TMF}}(X/T)=\Gamma(\cE^{un}_T;\cHH_{\cE^{un}}(X/T))\in\Mod_k$$
the TMF-Hochschild homology of $X/T$.
\end{definition}

\subsubsection{\texorpdfstring{$\mathrm{TMF}$}{TMF}-periodic cyclic homology: the non-equivariant case}

Let $X$ be a scheme over $k$. The relative mapping stack
\[\pi:\underline{\mathrm{Map}}^0_{/\cM_{ell}}(\cE^{un},X\times\cM_{ell})\to\cM_{ell}
\]
carries an action of the universal elliptic curve $\cE^{un}$ relative to the base $\cM_{ell}$. 
In particular, 
\[
\pi_\ast\cO_{\underline{\mathrm{Map}}^0_{/\cM_{ell}}(\cE^{un},X\times\cM_{ell})}\in\QCoh(B_{\cM_{ell}}\cE^{un})\simeq\QCoh(B_{\cM_{ell}}\mathrm{Aff}_{\cM_{ell}}(\cE^{un}))
\]
The relative affinization of the universal elliptic curve is a $B\bG_a$-torsor coming from the dualizing line bundle 
\[
\mathrm{Aff}_{\cM_{ell}}(\cE^{un})\simeq\cG_{ell}\coloneqq B_{/\cM_{ell}}\omega^\vee
\]
as explained in subsection \ref{subsection:HPC}.

\begin{definition}\label{definition:TMFHP}
The $\cE^{un}$-periodic cyclic homology of $X$ is the $\bZ/2\bZ$-periodic quasi-coherent sheaf on $\cM_{ell}$ given by the Tate construction of $\cHH_{\cE^{un}}(X)$ with respect to the $\cG_{ell}$-action:
\[\cHP_{\cE^{un}}(X)\simeq\cHH_{\cE^{un}}(X)^{\cG_{ell}}\otimes_{\oplus_{n\geq 0}\omega[2]^{\otimes n}}(\oplus_{n\in\bZ}\omega[2]^{\otimes n})\]
The TMF-periodic cyclic homology of $X$ is the $k$-module given by its global sections
$$\mHP_{\mathrm{TMF}}(X)\coloneqq\Gamma(\cM_{ell},\cHP_{\cE^{un}}(X))$$
\end{definition}
Even if the name seems to imply it, $\mHP_{\mathrm{TMF}}(X)$ is not necessarily 2-periodic. On the other hand, the sheafified version is locally 2-periodic.

An immediate consequence of the definition is the following 
\begin{proposition}\label{prop:modularforms}
The $\cE^{un}$-Hochschild homology of the point is $$\cHP_{\cE^{un}}(\Spec k)=\oplus_{n\in\bZ}\omega[2]^{\otimes n}$$
In particular,
$$\mHP_{\mathrm{TMF}}(\Spec k)=\mathrm{MF}_\ast$$
where $\mathrm{MF}_\ast$ denotes the ring of weakly-homolorphic modular forms with coefficients in $k$, where those of weight $k$ sit in degree $2k$, i.e. the ring $\mathrm{TMF}\otimes k$.
\end{proposition}
\begin{proof}
By definition, 
$$\cHH_{\cE^{un}}(\Spec k)=\cO_{\cM_{ell}}$$
hence the homotopy-fixed points by the action of the $B\bG_a$-torsor $\cG=\mathrm{Aff}(\cE^{un})$ is
$$\oplus_{n\geq 0}\omega[2]^{\otimes n}$$
To show this we can observe that, as the fixed points functor commutes with all limits, we can choose an étale cover of $\cM_{ell}$ trivializing $\omega$, and then we can identify
$$\oplus_{n\geq 0}\omega[2]^{\otimes n}\simeq \lim_{f_A:\Spec A\to \cM_{ell}} \oplus_{n \geq 0}A[2]^{\otimes n}$$
with étale local trivializations $A\simeq f_A^\ast \omega$. In particular, after passing to the Tate construction, we find
$$\cHP_{\cE^{un}}(\Spec k)=\oplus_{n\in\bZ}\omega[2]^{\otimes n}$$
For the second statement, recall that by definition the global sections 
$$\Gamma(\cM_{ell},\omega^k)=\mathrm{MF}_k$$
where $\mathrm{MF}_k$ denotes weakly holomorphic modular forms of weight $k$ with complex coefficients. Then the second statement follows because $\omega^k$ sits in degree $2k$.
\end{proof}

\begin{remark}
Observe that
$$\cHP_{\cE^{un}}(\Spec k)=\oplus_{n\in\bZ}\omega[2]^{\otimes n}$$
corresponds to the collection of the homotopy sheaves of $\cO_{\cM_{ell}}^{top}$, base-changed to $k$: 
$$
 H^{n}\cO^{top}=
\begin{cases}
\omega^k\mbox{ if }n=2k\\
0 \mbox{ else}
\end{cases}
$$
\end{remark}

\subsubsection{TMF-periodic cyclic homology: the equivariant case}\label{sssec:equivariantTate}
We now consider the scheme $X$ to be acted on by an algebraic torus $T$. We have a natural map
$$p:\underline{\mathrm{Map}}^0_{/\cM_{ell}}(\cE^{un},X/T\times\cM_{ell})\to\underline{\mathrm{Map}}^0_{/\cM_{ell}}(\cE^{un},BT\times\cM_{ell})\to\cE^{un}_T$$
induced by composition along $X/T\to BT$. There is an analogue of \cite[Lemma 6.2]{SibillaTomasini2023} for the universal curve:
\begin{lemma}\label{prop:trivaction}
    The natural $\cE^{un}$-action on $\underline{\mathrm{Map}}^0_{/\cM_{ell}}(\cE^{un},BT\times\cM_{ell})$ induces the trivial action on its coarse moduli space $\cE^{un}_T$.
\end{lemma}
\begin{proof}
    The proof of this lemma is identical to that of \cite[Lemma 6.2]{SibillaTomasini2023}, which is the non-universal counterpart to the present statement. The action is relative to $\cM_{ell}$, thus one is reduced to proving that it is trivial on $(E_A)_T$ each elliptic curve $E_A$ over a $k$-algebra $A$. But this is a consequence of the fact that $E_A$ acts by translation of principal $T$-bundles on $(E_A)_T$, and as $(E_A)_T$ parametrizes degree zero such bundles, those are exactly the ones invariant under translation.
\end{proof}
Lemma \ref{prop:trivaction} allows us to consider the natural action of $\cE^{un}$ on the mapping stack 
\[
\underline{\mathrm{Map}}^0_{/\cM_{ell}}(\cE^{un},X/T\times\cM_{ell})
\]
relatively to $\cE^{un}_T$ rather than relatively to $\cM_{ell}$, where it is naturally defined. Since the map $p$ is $\cE^{un}$-equivariant, the pushforward of the structure sheaf along $p$ is a quasi-coherent sheaf on $\cE^{un}_T$ equivariant with respect to the trivial $\cE^{un}$-action on the base $\cE^{un}_T$:
\[
\cHH_{\cE^{un}}(X/T):=p_\ast\cO_{\underline{\mathrm{Map}}^0_{/\cM_{ell}}(\cE^{un},X/T\times\cM_{ell})}\in\QCoh(B_{/\cE^{un}_T}(\cE^{un}\times_{\cM_{ell}}\cE^{un}_T))
\]
where the universal curve is regarded as a group over $\cE^{un}_T$ trivially, i.e. via pullback.
Let 
\[
\pi:\cE^{un}_T\to\cM_{ell}
\]
be the natural projection map exhibiting $\cE^{un}_T$ as a scheme over $\cM_{ell}$. Moreover, denote by $f$ the natural projection
\[
f:\cE^{un}\times_{\cM_{ell}}\cE^{un}_T\to\cE^{un}_T
\]
The relative affinization of $\cE^{un}\times_{\cM_{ell}}\cE^{un}_T$ over $\cE^{un}_T$ is equivalent to the pullback \[\pi^\ast\cG_{ell}\simeq B_{/\cE^{un}_T}\pi^\ast\mathrm{Tot}\,\omega^\vee\] as in the non-equivariant situation. One consequence of this observation is the following
\begin{lemma}
    There is an equivalence 
    \[
    \QCoh(B_{/\cE^{un}_T}(\cE^{un}\times_{\cM_{ell}}\cE^{un}_T))\simeq\QCoh(B_{/\cE^{un}_T}\pi^\ast\cG_{ell})\simeq\mathrm{coMod}_{f_\ast\cO_{(\cE^{un}\times_{\cM_{ell}}\cE^{un}_T)}}(\QCoh(\cE^{un}_T))
    \]
\end{lemma}
\begin{proof}
    The first equivalence depends exclusively on the natural map of groups over $\cE^{un}_T$ 
    \[
    \cE^{un}\times_{\cM_{ell}}\cE^{un}_T
    \to\mathrm{Aff}_{/\cE^{un}_T}(\cE^{un}\times_{\cM_{ell}}\cE^{un}_T)\simeq
    \pi^\ast\cG_{ell}
    \]
    where the equivalence 
    \[
    \mathrm{Aff}_{/\cE^{un}_T}(\cE^{un}\times_{\cM_{ell}}\cE^{un}_T)\simeq
    \pi^\ast\cG_{ell}
    \]
    is just the pullback of the equivalence in the non-equivariant setting, i.e. over $\cM_{ell}$
    \[
    \mathrm{Aff}_{/\cM_{ell}}(\cE^{un})\simeq
    \cG_{ell}
    \]
    The equivalence of categories is analogous to Lemma  \ref{lemma:relativeBBL}.
\end{proof}
Observing that \[f_\ast\cO_{(\cE^{un}\times_{\cM_{ell}}\cE^{un}_T)}\simeq\oplus_{n\geq 0}\pi^\ast\omega[2]^{\otimes n}\]
we can make the following
\begin{definition}
    The $\cE^{un}$-periodic cyclic homology of $X/T$ is the $\bZ/2\bZ$-periodic quasi-coherent sheaf on $\cE^{un}_T$ given by the Tate construction of $\cHH_{\cE^{un}}(X/T)$ with respect to the $\pi^\ast\cG_{ell}$-action:
    \[\cHP_{\cE^{un}}(X/T)\simeq\cHH_{\cE^{un}}(X/T)^{\cG_{ell}}\otimes_{\oplus_{n\geq 0}\pi^\ast\omega[2]^{\otimes n}}(\oplus_{n\in\bZ}\pi^\ast\omega[2]^{\otimes n})\]
    If $X$ is acted on by a reductive group $G$ with maximal torus $T$ and Weyl group $W$,
    \[
    \cHP_{\cE^{un}}(X/G)\coloneqq\cHP_{\cE^{un}}(X/T)^W
    \]
    that is viewed as a sheaf over $\cE^{un}_G\coloneqq\cE^{un}_T/W$.
    The TMF-periodic cyclic homology of $X/T$ is the $k$-module given by its global sections
    \[\mHP_{\mathrm{TMF}}(X/T)\coloneqq\Gamma(\cE^{un}_T,\cHP_{\cE^{un}}(X/T))\]
    and similarly,
    \[
    \mHP_{\mathrm{TMF}}(X/G)\coloneqq\Gamma(\cE^{un}_G,\cHP_{\cE^{un}}(X/T)^W)
    \]
\end{definition}

\begin{theorem}\label{prop:basechangeTMF}
Let $X$ be a quasi-projective smooth variety acted on by $T$. For any elliptic curve $E:\Spec k\to\cM_{ell}$, the natural pullback diagram
$$
\xymatrix{
\Mapo{E}{X/T}\ar[r]_-{p_E}\ar[d]^-{\phi_E} & E_T \ar[r]\ar[d]_{\phi}& \Spec k\ar[d]_{E} \\
\underline{\mathrm{Map}}^0_{/\cM_{ell}}(\cE^{un},X/T\times\cM_{ell}) \ar[r]^-{p} & \cE^{un}_T\ar[r] & \cM_{ell}
}
$$
induces equivalences
$$\phi^\ast\cHH_{\cE^{un}}(X/T)\simeq\cHH_E(X/T)$$
$$\phi^\ast\cHP_{\cE^{un}_T}(X/T)\simeq\cHP_E(X/T)\simeq\El_T(X^\an)$$
\end{theorem}
\begin{proof}
The natural pullback diagram comes from the properties of the relative mapping stack. 
For the statement at the level of Hochschild homology, we are required to prove that the Beck--Chevalley map
$$\phi^\ast p_\ast\to (p_E)_\ast (\phi_e)^\ast$$
is an isomorphism. This follows from \cite[Proposition 3.21]{BZFN}, after we prove that the map $p$ exhibits the source as a relative quasi-projective derived scheme over the target. This can be done easily: take a map 
$$e_A:\Spec A\to \cE^{un}_T$$
Composing with the structure map $\cE^{un}_T\to\cM_{ell}$, we get an elliptic curve $E_A$ over $\Spec A$, and the map $e_A$ is then easily showed to factor as
$$e_A:\Spec A\to (E_A)_T\to\cE^{un}_T$$
Computing the fiber of $p$ along the map $e_A$ can be done in two steps: first one pulls back to $(E_A)_T$, then to $\Spec A$. The pullback to $(E_A)_T$ is 
$$\underline{\mathrm{Map}}^0(E_A,X/T\times \Spec A)$$
by the properties of relative mapping stacks, so we reduced the problem to the case of a fixed elliptic curve $E_A$. The fact that the pullback to $\Spec A$ is a scheme is a consequence of \cite[p.42]{SibillaTomasini2023}.
We now focus on the periodic cyclic homology statement. By construction, the identification at the level of Hochschild homology is compatible with the natural actions of $E$ on the two sides, since the action of the universal curve is relative to the base. This also means that the Tate construction will commute with $\phi^\ast$, because it is done relative to $\cM_{ell}$.
\end{proof}
\subsection{The compactified moduli stack of elliptic curves}
Consider the compactified moduli of elliptic curves $\overline{\cM}_{ell}$, together with its universal curve $\overline{\cE}^{un}$. 
\begin{definition}
For a smooth quasi-projective variety $X$ with an action of a torus $T$, we define the sheafified Tmf-Hochschild homology of $X/T$ to be 
$$\cHH_{\mathrm{Tmf}}(X/T)=p_\ast\cO_{\underline{\mathrm{Map}}^0_{/\overline{\cM}_{ell}}(\overline{\cE}^{un},X/T\times/\overline{\cM}_{ell})}\in\QCoh(\overline{\cE}^{un}_T)$$
\end{definition}
As in the case of elliptic curves we are interested in a periodic cyclic theory. To enable the construction, we apply the arguments of Section \ref{section:families}. By Corollary \ref{cor:equivalenceof Os}, the natural comparison of mapping stacks over $\overline{\cE}^{un}_T$
\[
\underline{\mathrm{Map}}^0_{/\overline{\cM}_{ell}}(\mathrm{Pic}^0(\overline{\cE}^{un}/\overline{\cM}_{ell}),X/T\times\overline{\cM}_{ell})\to \mathrm{Map}^0_{/\overline{\cM}_{ell}}(\overline{\cE}^{un},X/T\times\overline{\cM}_{ell})
\]
induces an equivalence at the level of pushforwards of structure sheaves
\[
p_\ast\cO_{\underline{\mathrm{Map}}^0_{/\overline{\cM}_{ell}}(\mathrm{Pic}^0(\overline{\cE}^{un}/\overline{\cM}_{ell}),X/T\times\overline{\cM}_{ell})}\simeq p_\ast\cO_{\underline{\mathrm{Map}}^0_{/\overline{\cM}_{ell}}(\overline{\cE}^{un},X/T\times/\overline{\cM}_{ell})}
\]
Thus, there is a natural action of $\mathrm{Pic}^0(\overline{\cE}^{un}/\overline{\cM}_{ell})^\vee$ on $\cHH_{\overline{\cE}^{un}}(X/T)$, relative to the base $\overline{\cM}_{ell}$. Analogously to the elliptic case, the action on the coarse quotient $\overline{\cE}^{un}_T$ is trivial, thus this action lifts to an action of the group 
\[\mathrm{Pic}^0(\overline{\cE}^{un}/\overline{\cM}_{ell})^\cd\times_{\overline{\cM}_{ell}}\overline{\cE}^{un}_T
\]
relative to $\overline{\cE}^{un}_T$. By the same arguments given in the elliptic case, we get an induced action of the group
\[
\pi^\ast\cG_{\overline{ell}}\coloneqq\mathrm{Aff}_{/\overline{\cE}^{un}_T}(\mathrm{Pic}^0(\overline{\cE}^{un}/\overline{\cM}_{ell})^\cd\times_{\overline{\cM}_{ell}}\overline{\cE}^{un}_T)\simeq B_{/\overline{\cE}^{un}_T}\pi^\ast\mathrm{Tot}\,\omega^\vee
\]
where $\omega$ is the line bundle of dual Lie algebras to the completion of the universal curve at the zero section.
\begin{definition}
The $\overline{\cE}^{un}$-periodic cyclic homology of $X/T$ is the $\bZ/2\bZ$-periodic quasi-coherent sheaf on $\overline{\cE}^{un}_T$ given by the Tate construction of $\cHH_{\overline{\cE}^{un}}(X/T)$ with respect to the $\pi^\ast\cG_{\overline{ell}}$-action:
    \[\cHP_{\overline{\cE}^{un}}(X/T)\coloneqq\cHH_{\overline{\cE}^{un}}(X/T)^{\cG_{\overline{ell}}}\otimes_{\oplus_{n\geq 0}\pi^\ast\omega[2]^{\otimes n}}(\oplus_{n\in\bZ}\pi^\ast\omega[2]^{\otimes n})\]
    If $X$ is acted on by a reductive group $G$ with maximal torus $T$ and Weyl group $W$,
    \[
    \cHP_{\overline{\cE}^{un}}(X/G)\coloneqq\cHP_{\overline{\cE}^{un}}(X/T)^W
    \]
    The Tmf-periodic cyclic homology of $X/T$ is the $k$-module given by its global sections
    \[\mHP_{\mathrm{Tmf}}(X/T):=\Gamma(\overline{\cE}^{un}_T,\cHP_{\overline{\cE}^{un}}(X/T))\]
    and similarly
    \[\mHP_{\mathrm{Tmf}}(X/G):=\Gamma(\overline{\cE}^{un}_G,\cHP_{\overline{\cE}^{un}}(X/T)^W)\]
\end{definition}
This variant of the theory has degenerations to all sheafified elliptic periodic cyclic homologies, which compute equivariant elliptic cohomology of the analytification, as well as to standard periodic cyclic homology, which computes equivariant K-theory of the analytification. The degeneration to equivariant elliptic cohomology is identical to the TMF case (see Theorem \ref{prop:basechangeTMF}), while the degeneration to equivariant K-theory is obtained by taking the fiber over the nodal curve:
\begin{theorem}\label{prop:basechangeTmf}
The natural pullback diagram
$$
\xymatrix{
\Mapo{\cN}{X/T}\ar[r]\ar[d] & T \ar[r]\ar[d]_{\phi_{\cN}}& \Spec k\ar[d]_{\cN} \\
\underline{\mathrm{Map}}^0_{/\overline{\cM}_{ell}}(\overline{\cE}^{un},X/T\times\overline{\cM}_{ell}) \ar[r]^-{p} & \overline{\cE}^{un}_T\ar[r] & \overline{\cM}_{ell}
}
$$
induces equivalences
$$\phi_{\cN}^\ast\cHH_{\mathrm{Tmf}}(X/T)\simeq\cHH(X/T)$$
$$\phi_{\cN}^\ast\cHP_{\mathrm{Tmf}}(X/T)\simeq\cHP(X/T)\simeq\cK_T(X^\an)$$
\end{theorem}
\begin{proof}
The natural pullback diagram comes from the properties of relative mapping stacks. For the statement on Hochschild homology, what needs to be proved is that the Beck--Chevalley map is an equivalence, which can be done just as in  Theorem \ref{prop:basechangeTMF}.
For the periodic cyclic homology statement, we observe that all the maps are compatible with the relevant actions by definition, hence the statement follows from the Hochschild homology one, combined with Theorem \ref{thm:Map0nodeloop}.
\end{proof}

\subsection{The moduli stack of Weierstrass cubics}
Finally, we work relative to the moduli stack of Weierstrass cubics $\cM_{cub}$. Let $\cC^{un}$ be the univeresal cubic curve.
\begin{definition}
For a smooth quasi-projective variety $X$ with an action of a torus $T$, we define the $\cC^{un}$-Hochschild homology of $X/T$ to be 
$$\cHH_{\cC^{un}}(X/T)=p_\ast\cO_{\underline{\mathrm{Map}}^0_{/\cM_{cub}}(\cC^{un},X/T\times\cM_{cub})}\in\QCoh(\mathrm{Pic}^0(\cC^{un}_T)$$
and the tmf-Hochschild homology $\mHH_{tmf}(X/T)$ to be its global sections.
\end{definition}
By applying the theory developed in Section \ref{subsection:HPC} to the universal cubic curve $\cC^{un}$, we obtain the definition of tmf-periodic cyclic homology, where the relevant group $\cG_{\cC^{un}}$ is the relative classifying stack of the pullback of the dualizing sheaf for the universal cubic to the coarse moduli space of degree zero $T$-bundles on the universal cubic itself.
\begin{definition}
The $\cC^{un}$-periodic cyclic homology of $X/T$ is the locally 2-periodic quasi-coherent sheaf on $\mathrm{Pic}^0(\cC^{un})_T$
\[
\cHP_{\cC^{un}}(X/T)\coloneqq \cHH_{\cC^{un}}(X/T)^{t\cG_{\cC^{un}}}
\]
and if $X$ is acted on by a reductive group $G$ with maximal torus $T$ and Weyl group $W$
\[
\cHP_{\cC^{un}}(X/G)\coloneqq \cHP_{\cC^{un}}(X/T)^W
\]
and the tmf-periodic cyclic homology $\mHP_{tmf}(X/T)$ is the global sections of $\cHP_{\cC^{un}}(X/T)$, and similarly for $G$.
\end{definition}
By working over the moduli of cubics, we gain an extra 
copy of $B\widehat{\bG}_a$ lying over the cuspidal curve, which will produce singular cohomology after the Tate construction as in Corollary \ref{cor:HKcubics}. In particular, this variant of the construction degenerates to both topological K-theory and singular cohomology as its fibers over the nodal and cuspidal curves respectively.
\begin{theorem}\label{prop:basechangetmf}
The natural pullback diagrams
$$
\xymatrix{
\Mapo{\cC}{X/T}\ar[r]\ar[d] & \mathfrak{t} \ar[r]\ar[d]_{\phi_{\cC}}& \Spec k\ar[d]_{\cC} \\
\underline{\mathrm{Map}}^0_{/\cM_{cub}}(\cC^{un},X/T\times\cM_{cub}) \ar[r]^-{p} & \cC^{un}_T\ar[r] & \cM_{cub}
}
$$
$$
\xymatrix{
\Mapo{\cN}{X/T}\ar[r]\ar[d] & T \ar[r]\ar[d]_{\phi_{\cN}}& \Spec k\ar[d]_{\cN} \\
\underline{\mathrm{Map}}^0_{/\cM_{cub}}(\cC^{un},X/T\times\cM_{cub}) \ar[r]^-{p} & \cC^{un}_T\ar[r] & \cM_{cub}
}
$$
induces equivalences
$$\phi_{\cC}^\ast\cHH_{\cC^{un}}(X/T)\simeq\cHH_{cusp}(X/T)\simeq DR(X/T)$$
$$\phi_{\cC}^\ast\cHP_{\cC^{un}}(X/T)\simeq\cHP_{cusp}(X/T)\simeq\cH^{\bZ/2}_T(X^\an)$$
and
$$\phi_{\cN}^\ast\cHH_{\cC^{un}}(X/T)\simeq\cHH(X/T)$$
$$\phi_{\cN}^\ast\cHP_{\cC^{un}}(X/T)\simeq\cHP(X/T)\simeq\cK_T(X^\an)$$
\end{theorem}
This proposition is proved by the same arguments as Theorem \ref{prop:basechangeTMF} and \ref{prop:basechangeTmf}, together with Theorem \ref{thm:Map0nodeloop}. 

\nocite{*} 
\bibliographystyle{alpha} 
\bibliography{Bibliography} 

\end{document}